\documentclass[11pt,a4paper,twoside]{article}
\usepackage[margin=29mm]{geometry}
\usepackage{fancyhdr}
\usepackage{amsmath,amssymb,amsthm,mathtools}
\usepackage{tikz}
\usepackage{float}
\usepackage[colorlinks=true,linkcolor=blue,citecolor=blue,urlcolor=blue]{hyperref}
\newtheorem{theorem}{Theorem}[section]
\newtheorem{proposition}[theorem]{Proposition}
\newtheorem{lemma}[theorem]{Lemma}
\newtheorem{corollary}[theorem]{Corollary}
\theoremstyle{definition}\newtheorem{definition}[theorem]{Definition}
\theoremstyle{remark}\newtheorem{remark}[theorem]{Remark}
\newcommand{\R}{\mathbb R}
\newcommand{\C}{\mathbb C}
\newcommand{\B}{\mathcal B}
\newcommand{\sa}{\ast_\alpha}
\newcommand{\dd}{\,\mathrm d}
\title{Mittag-Leffler Convolution Algebras\\ and Fractional Resolvent Families}
\author{Luciano Abadias \and Pedro J. Miana\thanks{Both authors have been partially supported by Grant PID2025-169474NB-C22 funded by MICIU/AEI/10.13039/501100011033 and ERDF/EU, and by Project E48-26R, Gobierno de Arag\'on, Spain.}\thanks{Corresponding author: \href{mailto:pjmiana@unizar.es}{pjmiana@unizar.es}.}}
\date{}
\begin{document}
\maketitle
\begin{abstract}
We construct a convolution product associated with Mittag-Leffler functions of order $0<\alpha\leq2$, extending usual and cosine convolution on the positive half-line. The product is determined by compactly supported signed measures of unit mass, which, for strictly positive arguments, are positive precisely for $1\leq\alpha\leq2$. On exponentially weighted spaces of measures and integrable functions, it yields commutative semisimple Banach algebras with optimal product and translation bounds, which we call Mittag-Leffler convolution algebras. We identify the character spaces and multiplier algebras of the function algebras, and describe the corresponding measure algebra quotients. The product formula characterizes strongly continuous $\alpha$-resolvent families without an a priori growth or commutativity assumption. In particular, we prove their automatic exponential boundedness, answering a question posed in the literature for $(\alpha,1)$-resolvent families in this range. The fractional product formula also yields refined exponential estimates, with optimal growth rates for $0<\alpha\leq1$ and $\alpha=2$. We establish a norm-preserving correspondence between these families and bounded nondegenerate algebra homomorphisms at each admissible weight. We also obtain sharp estimates for the dependence of the product on the order and realize Wright subordination by positive injective homomorphisms between algebras of different orders, determining the admissible weights and exact operator norms. Finally, we study the generators of the regular representations and give examples of fractional resolvent families that cannot be obtained by subordination from families of higher order.
\end{abstract}

\section{Introduction}\label{sec:introduction}
The usual convolution (the additive convolution) and the cosine convolution on the positive half-line $\R_+=[0,\infty)$ provide the algebraic setting for strongly continuous semigroups and cosine families, respectively; see \cite{EN,Miana05,Miana08,KLM}. On $L^1(\R_+)$ these products are given, for almost every $r>0$, by
\begin{align*}
 (f\ast g)(r)&=\int_0^r f(r-s)g(s)\dd s,\\
 (f\ast_c g)(r)&=\frac12\left[(f\ast g)(r)+(f\circ g)(r)+(g\circ f)(r)\right],
\end{align*}
where $(f\circ g)(r)=\int_0^\infty f(s)g(r+s)\dd s$. Both $(L^1(\R_+),\ast)$ and $(L^1(\R_+),\ast_c)$ are commutative Banach algebras with the usual $L^1$ norm. The connection with operator theory follows from the semigroup and cosine functional equations,
\[
 T(t)T(s)=T(t+s),\qquad
 C(t)C(s)=\frac12\bigl(C(t+s)+C(|t-s|)\bigr),\qquad t,s\geq0.
\]
For bounded $C_0$-semigroups $T$ and bounded strongly continuous cosine families $C$ on a Banach space $X$, the maps
\[
 f\longmapsto\int_0^\infty f(t)T(t)\dd t,\qquad
 f\longmapsto\int_0^\infty f(t)C(t)\dd t
\]
are bounded algebra homomorphisms from $(L^1(\R_+),\ast)$ and $(L^1(\R_+),\ast_c)$, respectively, into $\B(X)$, the algebra of bounded linear operators on $X$. For exponentially bounded families, the analogous representations hold on suitable weighted spaces. This algebraic approach, extended to convoluted semigroups and cosine functions in \cite{KLM}, has important applications beyond generation theorems. In particular, convolution algebra homomorphisms were used in \cite{GMS} to generalize the extension problem for fractional powers, originally studied for the Laplacian in \cite{CS} and then for a class of nonnegative selfadjoint operators in \cite{ST}, to generators of tempered integrated semigroups on Banach spaces (including all bounded $C_0$-semigroups); that work also derives representations in terms of integrated cosine families.

The theory of fractional evolution equations provides a natural link between these two classes of operator families. Following \cite[Section 2.1]{Baz}, given a closed densely defined operator $A$ on a Banach space $X$, $0<\alpha\leq2$ and $n=\lceil\alpha\rceil$, we consider the abstract fractional Cauchy problem
\[
 {}^C D_t^\alpha u(t)=Au(t),\quad t>0,\qquad
 u(0)=x,\quad u^{(k)}(0)=0\quad (1\leq k<n).
\]
Here $ {}^C D_t^\alpha$ denotes the Caputo fractional derivative, which for sufficiently smooth functions is given by $J_t^{n-\alpha}u^{(n)}$, where
\[
 (J_t^\beta v)(t)=\frac{1}{\Gamma(\beta)}\int_0^t (t-s)^{\beta-1}v(s)\dd s,
 \quad \beta>0,\qquad J_t^0v=v.
\]
For $\alpha=1$ the problem is the first-order Cauchy problem $u'(t)=Au(t)$, $u(0)=x$, and for $\alpha=2$ it is the second-order Cauchy problem $u''(t)=Au(t)$, $u(0)=x$, $u'(0)=0$. Their solution operators, when the problems are well posed, are precisely $C_0$-semigroups and strongly continuous cosine families, respectively.

For general $x\in X$, the corresponding Volterra equation is understood in the mild sense: a continuous function $u$ satisfies
\[
 (J_t^\alpha u)(t)\in D(A),\qquad u(t)=x+A(J_t^\alpha u)(t),\qquad t\geq0.
\]
When the problem is well posed and $x\in D(A)$, the solution is continuous with respect to the graph norm of $A$ and the equation takes the form
\[
 u(t)=x+\frac{1}{\Gamma(\alpha)}\int_0^t(t-s)^{\alpha-1}Au(s)\dd s.
\]
In particular, $J_t^{n-\alpha}(u-x)=J_t^n(Au)$, so that $\frac{\dd^n}{\dd t^n}J_t^{n-\alpha}(u-x)=Au$ and the fractional differential equation holds in the regularized Caputo sense. The initial conditions follow from $u(t)-x=O(t^\alpha)$ as $t\downarrow0$; at the integer orders the equation is classical. As in \cite[Definition 2.3 and equation (2.3)]{Baz}, well-posedness is characterized by the existence of a strongly continuous solution family $S_\alpha(t)$, with $u(t)=S_\alpha(t)x$ for all $x\in X$ (in the mild sense for general $x$). Such families are called fractional resolvent families, or $\alpha$-resolvent families.

Our aim is to construct, for each $0<\alpha\leq2$, a convolution $\ast_\alpha$ on $L^1(\R_+)$ (and on suitable weighted spaces), which recovers $\ast$ at $\alpha=1$ and $\ast_c$ at $\alpha=2$, and for which the map\[
 f\longmapsto\int_0^\infty f(t)S_\alpha(t)\dd t
\]
defines an algebra homomorphism (with an appropriate weight whenever $S_\alpha$ is not bounded), in analogy with the two classical cases.

When $A=zI$ with $z\in\C$, the solution operator is $S_\alpha(t)=E_\alpha(zt^\alpha)I$, where
\[
 E_\alpha(z)=\sum_{n=0}^\infty\frac{z^n}{\Gamma(\alpha n+1)},\qquad \alpha>0,\quad z\in\C.
\]
In particular, $E_1(z)=e^z$ and $E_2(z^2)=\cosh z$. This scalar solution formula motivates the search for a convolution product adapted to Mittag-Leffler functions, an open problem posed in \cite{Miana} in 2016/2017. Its scalar formulation is to find measures $\nu_{t,s}^{\alpha}$ on $\R_+$, for $t,s\geq0$, such that
\begin{equation}\label{prod}
 E_\alpha(zt^\alpha)E_\alpha(zs^\alpha)=\int_{\R_+} E_\alpha(zr^\alpha)\dd \nu_{t,s}^{\alpha}(r),\qquad z\in\C.
\end{equation}
The two classical functional equations suggest the endpoint measures
\[
 \nu_{t,s}^1=\delta_{t+s},\qquad
 \nu_{t,s}^2=\frac12\bigl(\delta_{t+s}+\delta_{|t-s|}\bigr),
\]
where $\delta_r$ denotes the Dirac measure at $r$. These are exactly the measures for the usual and cosine convolutions on Dirac masses, respectively. Thus the scalar problem \eqref{prod} is the measure-theoretic counterpart of the desired interpolation.

For $0<\alpha\leq2$, we construct the measures explicitly and prove that they have mass one and support in $[0,t+s]$. For $t,s>0$, their total variation is $C_\alpha=\alpha^{-1}+|1-\alpha^{-1}|$, and the measures are positive exactly when $1\leq\alpha\leq2$. The scalar product formula can be deduced from the fractional binomial identity in \cite[Theorem 1.3]{HH}; here we give an independent derivation using Stieltjes and Laplace transforms. The exponential representation underlying our kernel also appears in \cite{Simon15}. Our approach recovers the integral identity in \cite{PL} for orders below one and provides a measure-theoretic interpretation of the neo-classical inequalities and the sub- and super-additivity properties of $\log E_\alpha(t^\alpha)$ studied in \cite{HN}.

A decisive step from the scalar identity to the algebraic theory is the injectivity of the Mittag-Leffler transform on finite complex measures, already on the negative real axis. It yields uniqueness of the measures in \eqref{prod}, even without a compact-support assumption when the identity is required on that axis, and associativity of the product determined by $\delta_t\sa\delta_s=\nu_{t,s}^{\alpha}$. The support and variation estimates give a sharp bound for this product on the exponentially weighted spaces $M_\omega(\R_+)$ and $L^1_\omega(\R_+)$, with weight $e^{\omega t}$, $\omega\geq0$. In particular, each fixed underlying space $L^1(\R_+)$, or more generally $L^1_\omega(\R_+)$, carries an entire family of commutative semisimple Banach algebra structures $(L^1_\omega(\R_+),\ast_\alpha)$ indexed by $0<\alpha\leq2$, under equivalent norms, with the two classical algebras at $\alpha=1$ and $\alpha=2$. We call these the \emph{Mittag-Leffler convolution algebras}. For each order, the function algebra is a closed ideal in the corresponding unital semisimple measure algebra $(M_\omega(\R_+),\ast_\alpha)$. We identify the characters and the multiplier algebra of each function algebra and the corresponding measure algebra quotient.

The operator-theoretic framework is rooted in the theory of resolvent families for abstract Volterra equations, initiated in \cite{DI} and developed in \cite{Pruss}, and was extended to the two-kernel $(a,k)$-regularized resolvent setting in \cite{Lizama00}. A functional equation for regularized resolvent families was established in \cite[equation (3.32)]{LP}. For $1<\alpha<2$, a different integral characterization was given in \cite[Definition 3.1 and Remark 4.4]{MPJ} under the name of fractional cosine functions. More general integral functional equations for $(a,k)$-regularized resolvent families, including both the subdiffusive and the superdiffusive cases, were obtained in \cite[Section 6]{ALM}, using double Laplace transforms. Related integral identities for scaled Wright functions were established in \cite[Proposition 7]{AM}. Rather than an integral relation involving the operator product, the present approach gives the product itself as an integral against an explicit measure.

Our principal operator-theoretic result is that, for $0<\alpha\leq2$, a strongly continuous family $S_\alpha$ with $S_\alpha(0)=I$ is an $\alpha$-resolvent family if and only if
\[
 S_\alpha(t)S_\alpha(s)=\int_{[0,t+s]}S_\alpha(r)\dd\nu_{t,s}^{\alpha}(r),
 \qquad t,s\geq0.
\]
No growth or commutativity assumption is imposed. The product formula thus gives an intrinsic definition of these families, with the generator recovered from their behaviour at the origin (Remark~\ref{intrinsicgenerator}). This characterization is equivalent to the regularized-resolvent functional equation in \cite{LP}, and for $1<\alpha<2$ also to the fractional cosine equation in \cite{MPJ}. The support and total variation estimates imply automatic exponential boundedness, with an explicit bound in terms of $M=\sup_{0\leq t\leq1}\|S_\alpha(t)\|$:
\[
 \|S_\alpha(t)\|\leq M(\alpha M+|\alpha-1|)^t,\qquad t\geq0.
\]
This answers affirmatively the question raised at the end of \cite{MCL} and in \cite[Section 3.4]{Lizama19} for $(\alpha,1)$-resolvent families with $0<\alpha\leq2$. In recent work, Mei and Li \cite{ML26} establish exponential boundedness in the Riemann--Liouville setting for $0<\alpha<1$ and for Caputo resolvent families under an analyticity assumption. In contrast, our result applies to all strongly continuous $(\alpha,1)$-resolvent families for $0<\alpha\leq2$, without any analyticity assumption. We also recover the one-parameter functional equation of \cite[equation (3.2)]{MCL} and establish its converse under exponential boundedness, without requiring commutativity.

The fractional product formula also yields sharper exponential estimates through the sign and integral representation of the kernel (Theorem~\ref{optimalgrowth}). For $0<\alpha\leq1$, the optimal exponential rate is characterized by $E_\alpha(r^\alpha)=M$, and for $\alpha=2$ it is $\log(M+\sqrt{M^2+1})$. For $1<\alpha<2$, a refined uniform exponential estimate is obtained with the rate determined by $2e^r/\alpha-E_\alpha(r^\alpha)=M$. These estimates illustrate how the convolution theory gives quantitative information on the growth of operator families.

As a consequence, all $\alpha$-resolvent families in this range admit an algebraic representation on a suitable weighted Mittag-Leffler convolution algebra. At a fixed weight, exponentially bounded families with the corresponding growth bound are in bijective correspondence with bounded nondegenerate homomorphisms from $L^1_\omega(\R_+)$; the homomorphisms extend uniquely to $M_\omega(\R_+)$ and the representation norms agree with the weighted bound of the family. This extends the familiar representation theory of usual and cosine convolution to intermediate fractional orders. Moreover, beyond the operator-theoretic subordination results of \cite{Baz00,AM} (see also \cite{LCL} for subordination involving fractional powers of generators), we interpret Wright subordination at the level of the Mittag-Leffler convolution algebras: the subordination maps are positive injective homomorphisms, with dense proper range on the function spaces. We determine their compatible exponential weights and exact norms. The representation theorem is not restricted to families obtained by subordination: using the rotated Dirichlet Laplacian in \cite[Example 2.20]{Baz}, we exhibit in Section~\ref{sec:beyondsubordination} bounded $\alpha$-resolvent families whose generators do not generate any $\gamma$-resolvent family for $\alpha<\gamma\leq2$. Their associated algebra homomorphisms are described explicitly in terms of the Mittag-Leffler transform.

The paper is organized as follows. Sections~\ref{sec:kernel} and \ref{fractionalproduct} develop the kernel and the scalar product measures, including their limiting behaviour and integral identities. Section~\ref{sec:algebras} establishes the structure of the Mittag-Leffler convolution algebras, identifies the character spaces and multipliers, and describes the measure algebra quotients. In Section~\ref{sec:subordination} we study continuity with respect to the order, including the sharp distances to usual and cosine convolution, and construct the subordination homomorphisms. Section~\ref{sec:representations} contains the characterization, exponential boundedness, refined exponential estimates and representation of $\alpha$-resolvent families. Finally, Section~\ref{sec:examples} examines the regular representation and its spectral properties, provides examples beyond subordination, considers more general weights, and discusses further research.

\subsection*{Notation}
Throughout, $\R_+=[0,\infty)$. All complex powers are taken on the principal branch unless otherwise stated. We denote by $M(\R_+)$ the space of finite complex Radon measures with the total variation norm $\|\cdot\|$. Let $X$ be a complex Banach space, $\B(X)$ the Banach algebra of bounded linear operators on $X$, and $X'$ its continuous complex-linear dual. We write $L^1(\R_+)$ for the space of integrable functions with norm $\|f\|_1=\int_{\R_+}|f(t)|\dd t$. For $\omega\geq0$, we consider the Banach spaces
\[
 M_\omega(\R_+)=\{\mu\in M(\R_+):\|\mu\|_\omega<\infty\},\qquad
 L^1_\omega(\R_+)=L^1(\R_+,e^{\omega t}\dd t),
\]
where
\[
 \|\mu\|_\omega=\int_{\R_+} e^{\omega t}\dd|\mu|(t),\qquad
 \|f\|_{1,\omega}=\int_{\R_+} e^{\omega t}|f(t)|\dd t.
\]
Thus $M_0(\R_+)=M(\R_+)$ and $L^1_0(\R_+)=L^1(\R_+)$. We omit the underlying space $\R_+$ from this notation when it is clear from the context. Integrals of strongly continuous operator families are understood in the strong sense, that is, on each vector of $X$. Scalar multiples of the identity in operator expressions are written as scalars.

For a Borel set $I\subseteq\R_+$, $\chi_I$ denotes its characteristic function. We write $m$ for Lebesgue measure on $\R_+$ and $\delta_t$ for the Dirac measure at $t\in\R_+$, i.e., $\delta_t(B)=\chi_B(t)$ for every Borel set $B\subseteq\R_+$. For $f\in L^1(\R_+)$, we identify $f$ with the absolutely continuous measure $f\dd m$ whenever no confusion can arise.

For $f,g\in L^1_\omega(\R_+)$, we use $\ast$, $\ast_c$ and $\circ$ as defined in the introduction. By Fubini's theorem and $e^{\omega|t-s|}\leq e^{\omega(t+s)}$ for $t,s\geq0$, the products $f\ast g$ and $f\circ g$ belong to $L^1_\omega(\R_+)$ and satisfy $\|f\ast g\|_{1,\omega},\|f\circ g\|_{1,\omega}\leq\|f\|_{1,\omega}\|g\|_{1,\omega}$.

We denote the Laplace transform of a function $f$ and of a measure $\mu$ by $\mathcal L$:
\[
 \mathcal L(f)(z):=\int_{\R_+} e^{-zt}f(t)\dd t,
 \qquad
 \mathcal L(\mu)(z):=\int_{\R_+}e^{-zt}\dd\mu(t).
\]
We use the same notation for the double Laplace transform of a function $F$ of two variables,
\[
 \mathcal L(F)(\lambda,\mu):=\int_{\R_+}\!\int_{\R_+}e^{-\lambda t-\mu s}F(t,s)\dd t\dd s,
\]
whenever the corresponding integrals converge absolutely.

For $\alpha>0$, the Mittag-Leffler transform of a measure $\mu$ is denoted by $\mathcal E_\alpha$ and defined by
\[
 \mathcal E_\alpha(\mu)(z):=\int_{\R_+}E_\alpha(zt^\alpha)\dd\mu(t),
\]
whenever the integral converges absolutely. In particular, if $\mu$ is compactly supported, the transform is defined for all $z\in\C$. For $f\in L^1(\R_+)$, we write $\mathcal E_\alpha(f)=\mathcal E_\alpha(f\dd m)$.

\section{The fractional convolution kernel}\label{sec:kernel}
Fix $0<\alpha<2$ and put
\begin{equation}\label{h}
 h_\alpha(u,v)=-\frac{\sin(\pi\alpha)}{\pi}
 \frac{v^\alpha u^{\alpha-1}}{u^{2\alpha}-2u^\alpha v^\alpha\cos(\pi\alpha)+v^{2\alpha}},\quad u,v>0.
\end{equation}
We write $h_\alpha(x):=h_\alpha(x,1)$ for $x>0$. This kernel satisfies $h_\alpha(u,v)=v^{-1}h_\alpha(u/v)$.

The condition $0<\alpha<2$ ensures that $z=1$ is the only solution of $z^\alpha=1$ on the principal slit plane. The kernel is strictly positive for $1<\alpha<2$, strictly negative for $0<\alpha<1$ and identically zero for $\alpha=1$. For $\alpha>2$, additional poles arise.

In particular, for $x>0$, direct substitution gives
\begin{align*}
 h_{1/4}(x)&=-\frac{x^{-3/4}}{\sqrt{2}\pi(1-\sqrt{2}x^{1/4}+x^{1/2})},&
 h_{7/4}(x)&=\frac{x^{3/4}}{\sqrt{2}\pi(1-\sqrt{2}x^{7/4}+x^{7/2})},\\
 h_{1/2}(x)&=-\frac{1}{\pi\sqrt{x}(1+x)},&
 h_{3/2}(x)&=\frac{\sqrt{x}}{\pi(1+x^3)},\\
 h_{3/4}(x)&=-\frac{x^{-1/4}}{\sqrt{2}\pi(1+\sqrt{2}x^{3/4}+x^{3/2})},&
 h_{5/4}(x)&=\frac{x^{1/4}}{\sqrt{2}\pi(1+\sqrt{2}x^{5/4}+x^{5/2})}.
\end{align*}
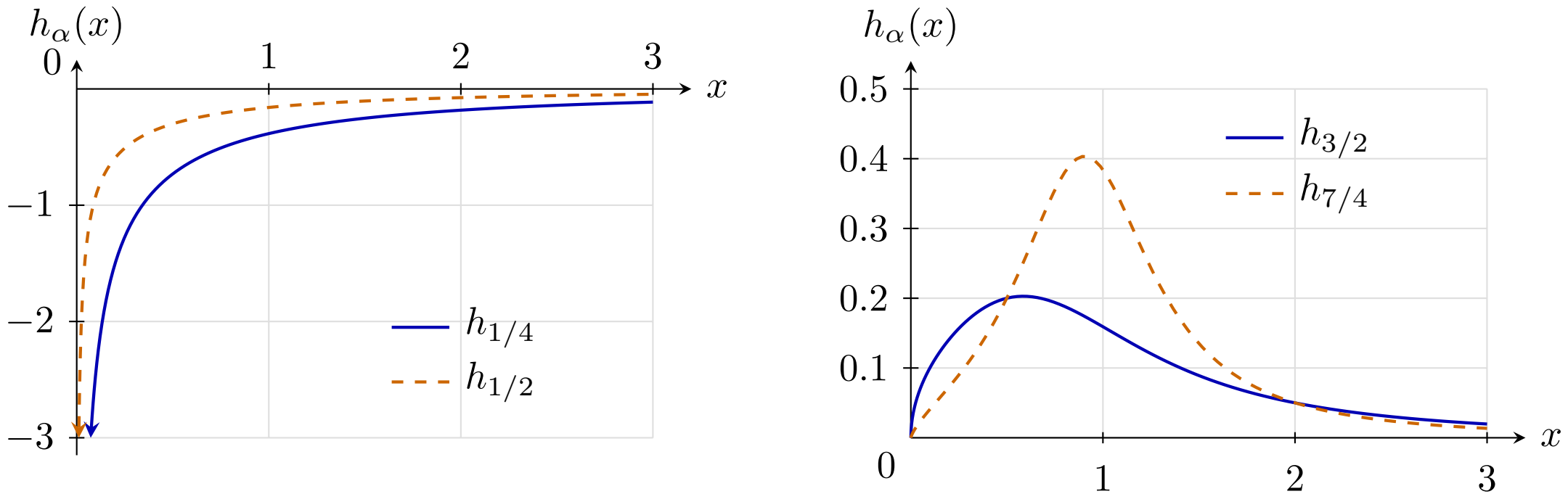
\begin{figure}[H]
\centering
\begin{tikzpicture}[font=\small,>=stealth]
\begin{scope}[x=1.75cm,y=1.06cm]
\draw[gray!25] (0,-3) grid[xstep=1,ystep=1] (3,0);
\draw[->] (0,-3.15)--(0,0.25) node[above] {$h_\alpha(x)$};
\draw[->] (0,0)--(3.2,0) node[right] {$x$};
\foreach \x in {1,2,3} {\draw (\x,0.05)--(\x,-0.05) node[above=3pt] {$\x$};}
\foreach \y in {-3,-2,-1} {\draw (0.04,\y)--(-0.04,\y) node[left] {$\y$};}
\node[above left] at (0,0) {$0$};
\draw[blue!70!black,thick,<-] plot coordinates {(0.07282,-3.00000) (0.07399,-2.96877) (0.07661,-2.90133) (0.08036,-2.81089) (0.08512,-2.70564) (0.09080,-2.59182) (0.09733,-2.47414) (0.10467,-2.35607) (0.11279,-2.24002) (0.12165,-2.12764) (0.13123,-2.01993) (0.14150,-1.91746) (0.15245,-1.82049) (0.16405,-1.72905) (0.17630,-1.64302) (0.18918,-1.56222) (0.20267,-1.48639) (0.21677,-1.41524) (0.23146,-1.34849) (0.24673,-1.28585) (0.26258,-1.22703) (0.27899,-1.17176) (0.29596,-1.11980) (0.31347,-1.07090) (0.33153,-1.02485) (0.35012,-0.98144) (0.36924,-0.94049) (0.38888,-0.90182) (0.40904,-0.86528) (0.42970,-0.83071) (0.45088,-0.79799) (0.47255,-0.76699) (0.49472,-0.73760) (0.51737,-0.70970) (0.54052,-0.68322) (0.56414,-0.65805) (0.58824,-0.63411) (0.61282,-0.61133) (0.63786,-0.58964) (0.66337,-0.56898) (0.68935,-0.54927) (0.71578,-0.53047) (0.74266,-0.51253) (0.77000,-0.49539) (0.79779,-0.47901) (0.82602,-0.46336) (0.85470,-0.44838) (0.88381,-0.43404) (0.91336,-0.42031) (0.94335,-0.40716) (0.97377,-0.39456) (1.00461,-0.38247) (1.03588,-0.37087) (1.06758,-0.35975) (1.09970,-0.34906) (1.13224,-0.33880) (1.16519,-0.32894) (1.19856,-0.31946) (1.23234,-0.31035) (1.26653,-0.30158) (1.30113,-0.29314) (1.33613,-0.28502) (1.37154,-0.27719) (1.40735,-0.26966) (1.44356,-0.26240) (1.48017,-0.25539) (1.51718,-0.24864) (1.55458,-0.24213) (1.59237,-0.23584) (1.63055,-0.22978) (1.66913,-0.22392) (1.70809,-0.21827) (1.74743,-0.21280) (1.78717,-0.20752) (1.82728,-0.20241) (1.86778,-0.19748) (1.90865,-0.19270) (1.94990,-0.18808) (1.99153,-0.18361) (2.03354,-0.17929) (2.07592,-0.17510) (2.11867,-0.17104) (2.16179,-0.16711) (2.20529,-0.16330) (2.24915,-0.15961) (2.29338,-0.15603) (2.33797,-0.15256) (2.38293,-0.14920) (2.42825,-0.14593) (2.47393,-0.14276) (2.51998,-0.13969) (2.56638,-0.13670) (2.61314,-0.13380) (2.66026,-0.13099) (2.70774,-0.12825) (2.75557,-0.12560) (2.80375,-0.12302) (2.85229,-0.12051) (2.90117,-0.11807) (2.95041,-0.11569) (3.00000,-0.11338)};
\draw[orange!80!black,thick,dashed,<-] plot coordinates {(0.01101,-3.00000) (0.01220,-2.84664) (0.01488,-2.57118) (0.01872,-2.28394) (0.02358,-2.02537) (0.02937,-1.80438) (0.03604,-1.61840) (0.04354,-1.46189) (0.05182,-1.32934) (0.06087,-1.21612) (0.07065,-1.11851) (0.08114,-1.03358) (0.09232,-0.95906) (0.10417,-0.89317) (0.11668,-0.83449) (0.12983,-0.78189) (0.14361,-0.73448) (0.15800,-0.69152) (0.17300,-0.65241) (0.18860,-0.61666) (0.20478,-0.58385) (0.22154,-0.55363) (0.23886,-0.52572) (0.25675,-0.49986) (0.27518,-0.47585) (0.29417,-0.45348) (0.31369,-0.43262) (0.33375,-0.41311) (0.35433,-0.39484) (0.37543,-0.37770) (0.39705,-0.36159) (0.41918,-0.34643) (0.44182,-0.33214) (0.46495,-0.31866) (0.48859,-0.30592) (0.51271,-0.29387) (0.53732,-0.28247) (0.56241,-0.27166) (0.58799,-0.26141) (0.61404,-0.25167) (0.64056,-0.24243) (0.66755,-0.23363) (0.69500,-0.22526) (0.72292,-0.21729) (0.75129,-0.20970) (0.78012,-0.20245) (0.80940,-0.19554) (0.83913,-0.18894) (0.86930,-0.18264) (0.89992,-0.17661) (0.93098,-0.17084) (0.96248,-0.16533) (0.99441,-0.16005) (1.02678,-0.15499) (1.05957,-0.15014) (1.09280,-0.14550) (1.12645,-0.14104) (1.16052,-0.13676) (1.19501,-0.13266) (1.22993,-0.12871) (1.26526,-0.12492) (1.30100,-0.12128) (1.33716,-0.11778) (1.37372,-0.11441) (1.41070,-0.11117) (1.44808,-0.10805) (1.48587,-0.10505) (1.52406,-0.10215) (1.56265,-0.09936) (1.60164,-0.09668) (1.64103,-0.09408) (1.68081,-0.09159) (1.72099,-0.08917) (1.76156,-0.08685) (1.80252,-0.08460) (1.84387,-0.08243) (1.88561,-0.08033) (1.92773,-0.07831) (1.97024,-0.07635) (2.01313,-0.07446) (2.05641,-0.07262) (2.10006,-0.07085) (2.14410,-0.06914) (2.18851,-0.06748) (2.23329,-0.06588) (2.27846,-0.06432) (2.32399,-0.06282) (2.36990,-0.06136) (2.41618,-0.05994) (2.46282,-0.05857) (2.50984,-0.05725) (2.55722,-0.05596) (2.60497,-0.05471) (2.65309,-0.05350) (2.70157,-0.05232) (2.75040,-0.05118) (2.79961,-0.05007) (2.84917,-0.04899) (2.89909,-0.04795) (2.94937,-0.04693) (3.00000,-0.04594)};
\draw[blue!70!black,thick] (1.64,-2.05)--(1.94,-2.05) node[right,black] {$h_{1/4}$};
\draw[orange!80!black,thick,dashed] (1.64,-2.52)--(1.94,-2.52) node[right,black] {$h_{1/2}$};
\end{scope}
\begin{scope}[xshift=7.6cm,yshift=-3.18cm,x=1.75cm,y=6.36cm]
\draw[gray!25] (0,0) grid[xstep=1,ystep=0.1] (3,0.5);
\draw[->] (0,0)--(0,0.54) node[above] {$h_\alpha(x)$};
\draw[->] (0,0)--(3.2,0) node[right] {$x$};
\foreach \x in {1,2,3} {\draw (\x,0.008)--(\x,-0.008) node[below=2pt] {$\x$};}
\foreach \y in {0.1,0.2,0.3,0.4,0.5} {\draw (0.04,\y)--(-0.04,\y) node[left] {$\y$};}
\node[below left] at (0,0) {$0$};
\draw[blue!70!black,thick] plot coordinates {(0.00000,0.00000) (0.00119,0.01100) (0.00388,0.01983) (0.00773,0.02799) (0.01261,0.03574) (0.01842,0.04320) (0.02512,0.05045) (0.03264,0.05751) (0.04096,0.06442) (0.05004,0.07120) (0.05986,0.07786) (0.07039,0.08442) (0.08161,0.09088) (0.09350,0.09725) (0.10606,0.10354) (0.11925,0.10974) (0.13308,0.11585) (0.14753,0.12187) (0.16259,0.12780) (0.17824,0.13363) (0.19448,0.13935) (0.21130,0.14495) (0.22869,0.15042) (0.24664,0.15574) (0.26514,0.16091) (0.28420,0.16588) (0.30379,0.17066) (0.32392,0.17521) (0.34458,0.17951) (0.36576,0.18353) (0.38746,0.18724) (0.40967,0.19063) (0.43239,0.19365) (0.45561,0.19629) (0.47933,0.19852) (0.50354,0.20030) (0.52825,0.20163) (0.55343,0.20248) (0.57910,0.20284) (0.60524,0.20270) (0.63186,0.20205) (0.65895,0.20091) (0.68651,0.19927) (0.71453,0.19715) (0.74300,0.19457) (0.77194,0.19155) (0.80133,0.18814) (0.83117,0.18435) (0.86145,0.18022) (0.89218,0.17581) (0.92336,0.17114) (0.95497,0.16626) (0.98702,0.16122) (1.01951,0.15604) (1.05242,0.15078) (1.08577,0.14547) (1.11954,0.14015) (1.15374,0.13483) (1.18836,0.12956) (1.22340,0.12436) (1.25886,0.11925) (1.29474,0.11424) (1.33103,0.10936) (1.36773,0.10461) (1.40484,0.10001) (1.44236,0.09555) (1.48029,0.09126) (1.51862,0.08713) (1.55735,0.08315) (1.59648,0.07934) (1.63602,0.07569) (1.67595,0.07220) (1.71627,0.06886) (1.75699,0.06568) (1.79811,0.06264) (1.83961,0.05975) (1.88150,0.05700) (1.92378,0.05437) (1.96645,0.05188) (2.00950,0.04951) (2.05293,0.04725) (2.09675,0.04511) (2.14094,0.04307) (2.18552,0.04114) (2.23047,0.03930) (2.27580,0.03755) (2.32150,0.03590) (2.36758,0.03432) (2.41403,0.03282) (2.46085,0.03140) (2.50803,0.03005) (2.55559,0.02876) (2.60352,0.02754) (2.65181,0.02638) (2.70047,0.02528) (2.74949,0.02423) (2.79887,0.02323) (2.84861,0.02228) (2.89872,0.02137) (2.94918,0.02051) (3.00000,0.01969)};
\draw[orange!80!black,thick,dashed] plot coordinates {(0.00000,0.00000) (0.00119,0.00145) (0.00388,0.00350) (0.00773,0.00587) (0.01261,0.00847) (0.01842,0.01127) (0.02512,0.01423) (0.03264,0.01735) (0.04096,0.02060) (0.05004,0.02399) (0.05986,0.02752) (0.07039,0.03118) (0.08161,0.03498) (0.09350,0.03892) (0.10606,0.04301) (0.11925,0.04727) (0.13308,0.05169) (0.14753,0.05631) (0.16259,0.06112) (0.17824,0.06616) (0.19448,0.07144) (0.21130,0.07698) (0.22869,0.08282) (0.24664,0.08897) (0.26514,0.09548) (0.28420,0.10237) (0.30379,0.10969) (0.32392,0.11748) (0.34458,0.12577) (0.36576,0.13463) (0.38746,0.14410) (0.40967,0.15422) (0.43239,0.16506) (0.45561,0.17667) (0.47933,0.18908) (0.50354,0.20234) (0.52825,0.21648) (0.55343,0.23148) (0.57910,0.24733) (0.60524,0.26395) (0.63186,0.28121) (0.65895,0.29892) (0.68651,0.31679) (0.71453,0.33443) (0.74300,0.35136) (0.77194,0.36699) (0.80133,0.38065) (0.83117,0.39165) (0.86145,0.39933) (0.89218,0.40314) (0.92336,0.40272) (0.95497,0.39793) (0.98702,0.38894) (1.01951,0.37615) (1.05242,0.36018) (1.08577,0.34176) (1.11954,0.32169) (1.15374,0.30071) (1.18836,0.27948) (1.22340,0.25854) (1.25886,0.23830) (1.29474,0.21905) (1.33103,0.20096) (1.36773,0.18414) (1.40484,0.16861) (1.44236,0.15436) (1.48029,0.14135) (1.51862,0.12949) (1.55735,0.11871) (1.59648,0.10893) (1.63602,0.10006) (1.67595,0.09202) (1.71627,0.08473) (1.75699,0.07811) (1.79811,0.07211) (1.83961,0.06665) (1.88150,0.06169) (1.92378,0.05717) (1.96645,0.05305) (2.00950,0.04929) (2.05293,0.04586) (2.09675,0.04272) (2.14094,0.03984) (2.18552,0.03720) (2.23047,0.03477) (2.27580,0.03254) (2.32150,0.03048) (2.36758,0.02858) (2.41403,0.02683) (2.46085,0.02521) (2.50803,0.02371) (2.55559,0.02233) (2.60352,0.02104) (2.65181,0.01984) (2.70047,0.01873) (2.74949,0.01769) (2.79887,0.01673) (2.84861,0.01583) (2.89872,0.01499) (2.94918,0.01420) (3.00000,0.01347)};
\draw[blue!70!black,thick] (1.64,0.43)--(1.94,0.43) node[right,black] {$h_{3/2}$};
\draw[orange!80!black,thick,dashed] (1.64,0.35)--(1.94,0.35) node[right,black] {$h_{7/4}$};
\end{scope}
\end{tikzpicture}
\caption{The kernels $h_{1/4}$, $h_{1/2}$, $h_{3/2}$ and $h_{7/4}$. The negative kernels diverge to $-\infty$ as $x\downarrow0$, while the positive kernels tend to zero.}
\label{fig:kernel-examples}
\end{figure}
Figure~\ref{fig:kernel-examples} illustrates the change of sign at $\alpha=1$ and motivates the following result.

\begin{proposition}\label{hsymmetries}
For $0<\alpha<2$ and $x>0$, the following symmetry identities hold:
\begin{align*}
 h_{2-\alpha}(x)&=-x^{2(1-\alpha)/\alpha}h_\alpha\left(x^{(2-\alpha)/\alpha}\right),\\
 h_\alpha(1/x)&=x^2h_\alpha(x).
\end{align*}
\end{proposition}
\begin{proof}
The first identity follows from \eqref{h} with $v=1$, using
$\sin(\pi(2-\alpha))=-\sin(\pi\alpha)$ and
$\cos(\pi(2-\alpha))=\cos(\pi\alpha)$, and substituting
$x^{(2-\alpha)/\alpha}$ for the argument of $h_\alpha$.
The second identity follows by replacing $x$ by $1/x$ in \eqref{h} with $v=1$ and multiplying the numerator and denominator by $x^{2\alpha}$. Both identities are immediate for $\alpha=1$.
\end{proof}

The one-variable kernel $h_\alpha$ occurs in the classical Hankel-contour representation of the Mittag-Leffler function (see \cite{GKMR,Simon15,HN}). It is also related, through a power substitution, to the spectral density of fractional relaxation (see \cite{Mainardi14,MG07,Mainardi20}) and to the Lamperti density \cite{Lamperti,James}. More precisely, for $0<\beta<1$, we write the Lamperti density as $L_\beta$, where
\[
 L_\beta(y)=\frac{\sin(\pi\beta)}{\pi}
 \frac{y^{\beta-1}}{y^{2\beta}+2y^\beta\cos(\pi\beta)+1}.
\]
For $1<\alpha<2$, direct substitution gives
\[
 h_\alpha(x)=x^{\frac{1}{\alpha-1}}L_{\alpha-1}\left(x^{\frac{\alpha}{\alpha-1}}\right),\qquad x>0.
\]
We use only analytic properties of these kernels in what follows.

The following lemma computes the Stieltjes transform of the one-variable kernel and the double Laplace transform of the two-variable kernel on their natural complex domains and gives the corresponding exponential representation of the Mittag-Leffler function.
\begin{lemma}\label{stieltjes}
For $q\in\C\setminus(-\infty,0]$, with the removable value at $q=1$,
\begin{equation}\label{st}
 \int_0^\infty\frac{h_\alpha(x)}{q+x}\dd x
 =\frac{q^{\alpha-1}}{q^\alpha-1}-\frac{1}{\alpha(q-1)}.
\end{equation}
Consequently, for $v>0$,
\begin{equation}\label{hmass}
 \int_0^\infty h_\alpha(u,v)\dd u=1-\frac1\alpha,\qquad
 \|h_\alpha(\cdot,v)\|_1=\left|1-\frac1\alpha\right|.
\end{equation}
For $\lambda,\mu\in\C$ with $\operatorname{Re}\lambda>0$ and $\operatorname{Re}\mu>0$, with the removable value on $\lambda=\mu$,
\begin{equation}\label{H}
 \mathcal L(h_\alpha)(\lambda,\mu)=\int_0^\infty\!\int_0^\infty e^{-\lambda u-\mu v}h_\alpha(u,v)\dd u\dd v
 =\frac{\mu^{\alpha-1}}{\mu^\alpha-\lambda^\alpha}-\frac{1}{\alpha(\mu-\lambda)}.
\end{equation}
Finally, for $t\geq0$,
\[
 E_\alpha(t^\alpha)=\frac{e^t}{\alpha}+\int_0^\infty e^{-tx}h_\alpha(x)\dd x.
\]
The integral term multiplied by $\operatorname{sgn}(\alpha-1)$ is completely monotone on $(0,\infty)$.
\end{lemma}
\begin{proof}
Use the principal branch on $\C\setminus(-\infty,0]$ and set $G(z)=z^{\alpha-1}/(z^\alpha-1)-1/(\alpha(z-1))$. The only zero of $z^\alpha-1$ on this slit plane is $1$, and the singularity at that point is removable. The function is $O(1+|z|^{\alpha-1})$ near zero and is $O(|z|^{-1})$ at infinity. The boundary value from above satisfies
\[
 -\pi^{-1}\operatorname{Im}G(-x+i0)=h_\alpha(x),\qquad x>0.
\]
Cauchy's formula on a keyhole contour around the negative real axis gives \eqref{st}; the inner and outer circular contributions vanish by these estimates. Multiplying by $q$ and letting $q\to\infty$, dominated convergence and homogeneity give the mass formula; the norm formula follows from the constant sign of the kernel. Finally, for $\operatorname{Re}\lambda,\operatorname{Re}\mu>0$, the substitution $u=vx$ gives absolute convergence, since the integral of the modulus is bounded by $\|h_\alpha\|_1/\operatorname{Re}\mu$. Fubini's theorem then gives $\mathcal L(h_\alpha)(\lambda,\mu)=\lambda^{-1}G(\mu/\lambda)$. The ratio $\mu/\lambda$ lies in the slit plane, and the principal arguments satisfy $\arg(\mu/\lambda)=\arg\mu-\arg\lambda$. The principal powers therefore satisfy $(\mu/\lambda)^\alpha=\mu^\alpha/\lambda^\alpha$, giving \eqref{H} with the diagonal value understood by continuity.

The exponential representation follows by taking Laplace transforms in $t$ for $q>1$: the Stieltjes identity \eqref{st} gives the transform $q^{\alpha-1}/(q^\alpha-1)$, which, by the defining series, is also the transform of $E_\alpha(t^\alpha)$. Uniqueness of the Laplace transform and continuity give the equality. Differentiation under the integral for $t>0$ proves the asserted complete monotonicity after multiplication by the sign.
\end{proof}

\begin{lemma}\label{hproperties}
For $0<\alpha<2$, $\alpha\ne1$, the following assertions hold.
\begin{enumerate}
\item With $c_\alpha=-\sin(\pi\alpha)/\pi$,
\[
 h_\alpha(x)\sim c_\alpha x^{\alpha-1}\ (x\downarrow0),\qquad
 h_\alpha(x)\sim c_\alpha x^{-\alpha-1}\ (x\to\infty).
\]
\item For $1-\alpha<\operatorname{Re}s<1+\alpha$,
\[
 \int_0^\infty x^{s-1}h_\alpha(x)\dd x
 =\frac1\alpha\frac{\sin(\pi(\alpha-1)(s-1)/\alpha)}
 {\sin(\pi(s-1)/\alpha)},
\]
with the removable value $(\alpha-1)/\alpha$ at $s=1$.
\item The logarithmic moments satisfy
\[
 \int_0^\infty \log(x)h_\alpha(x)\dd x=0,\qquad
 \int_0^\infty (\log x)^2h_\alpha(x)\dd x
 =\frac{\pi^2(\alpha-1)(2-\alpha)}{3\alpha^2}.
\]
\end{enumerate}
\end{lemma}
\begin{proof}
The first assertion follows directly from the defining formula. For the second, set $\theta=\pi(\alpha-1)$ and $p=1+(s-1)/\alpha$. Substitution $y=x^\alpha$ reduces the integral to
\[
 \frac{\sin\theta}{\pi\alpha}\int_0^\infty
 \frac{y^{p-1}}{y^2+2y\cos\theta+1}\dd y.
\]
For $0<\operatorname{Re}p<1$, partial fractions and the Euler beta integral give the value of the last integral as $\pi\sin((1-p)\theta)/(\sin\theta\sin(\pi p))$. Analytic continuation extends this identity to $0<\operatorname{Re}p<2$, with the removable value at $p=1$. This proves the Mellin formula. Finally, differentiating the Mellin formula at $s=1$ is justified by the first assertion. The sine quotient is even in $s-1$ and its quadratic Taylor coefficient gives the stated second logarithmic moment.
\end{proof}
The following limiting properties describe the behaviour of the kernel at the endpoints and at the classical convolution parameter.
\begin{proposition}\label{hlimits}
The following limits hold in $L^1(\R_+)$:
\[
 \lim_{\alpha\downarrow0}\alpha h_\alpha(x)
 =-\frac{1}{x(\pi^2+\log^2 x)},\qquad
 \lim_{\alpha\to1}\frac{h_\alpha(x)}{\alpha-1}
 =\frac{1}{(1+x)^2}.
\]
Moreover, as $\alpha\uparrow2$, the measures with densities $h_\alpha$ converge against every bounded continuous function on $(0,\infty)$ to $\frac12\delta_1$, whereas $h_\alpha$ has no limit in $L^1(\R_+)$.
\end{proposition}
\begin{proof}
Writing the denominator in \eqref{h} with $v=1$ as
$(x^\alpha-1)^2+2x^\alpha(1-\cos(\pi\alpha))$, Taylor expansion at $\alpha=0$ yields the first pointwise limit. Direct substitution after dividing by $\alpha-1$ gives the second. By Lemma~\ref{hproperties}(ii) at $s=1$ and the constant sign of the kernel, the norms of the two normalized kernels tend to one. Both limiting functions have norm one (use $y=\log x$ for the first). The $L^1$ limits follow from Scheff\'e's lemma, or by dominated convergence applied to the minimum of the absolute values of the kernels and their limits.

For $1<\alpha<2$, the kernel is nonnegative and has mass $(\alpha-1)/\alpha$. By Lemma~\ref{hproperties}(iii), for every $\varepsilon>0$,
\[
 \int_{|\log x|\geq\varepsilon}h_\alpha(x)\dd x
 \leq\frac{\pi^2(\alpha-1)(2-\alpha)}{3\alpha^2\varepsilon^2}
 \longrightarrow0.
\]
Continuity at $1$ and boundedness of the test function now give the asserted measure limit. Since $h_\alpha(x)\to0$ for $x\ne1$ while its norm tends to $1/2$, convergence in $L^1$ is impossible.
\end{proof}

\section{The fractional convolution measure}\label{fractionalproduct}
We now construct the measures underlying the fractional convolution product associated with Mittag-Leffler functions. We establish their basic properties, the product formula and its moment identities, and then study their limiting behaviour, positivity and integral identities. Throughout this section, $0<\alpha\leq2$. The formulas involving $h_\alpha$ are used for $0<\alpha<2$.

\begin{definition}
Let $0<\alpha<2$ and $t,s>0$. The fractional convolution measure $\nu_{t,s}^{\alpha}\in M(\R_+)$ is defined by
\begin{equation}\label{K}
 \nu_{t,s}^{\alpha}=\frac{1}{\alpha}\delta_{t+s}+k_{t,s}^{\alpha}\dd m,
\end{equation}
where the density $k_{t,s}^{\alpha}$ with respect to Lebesgue measure is given by
\[
 k_{t,s}^{\alpha}(r)=\chi_{(0,t)}(r)h_\alpha(t-r,s)
 +\chi_{(0,s)}(r)h_\alpha(s-r,t),
\]
with each summand understood to be zero outside its indicated interval. In particular, $\nu_{t,s}^{1}=\delta_{t+s}$ since $h_1=0$. At order two, put
\[
 \nu_{t,s}^2=\frac12(\delta_{t+s}+\delta_{|t-s|}),\qquad t,s\geq0.
\]
For every $0<\alpha\leq2$, set $\nu_{t,0}^{\alpha}=\nu_{0,t}^{\alpha}=\delta_t$ for $t\geq0$.
\end{definition}

\begin{theorem}\label{scalar}
Let $0<\alpha\leq2$. The following assertions hold.
\begin{enumerate}
\item[(i)] The fractional convolution measure $\nu_{t,s}^{\alpha}$ is a signed measure of mass one supported in $[0,t+s]$. For $t,s>0$, its total variation norm is
\[
 \|\nu_{t,s}^{\alpha}\|=\frac1\alpha+\left|1-\frac1\alpha\right|=:C_\alpha
 =\begin{cases}2/\alpha-1,&0<\alpha<1,\\1,&1\leq\alpha\leq2.\end{cases}
\]
If $ts=0$, then $\|\nu_{t,s}^{\alpha}\|=1$. For $t,s>0$, the measure is positive if and only if $1\leq\alpha\leq2$. The map $(t,s)\mapsto\nu_{t,s}^{\alpha}$ is continuous in the topology of convergence against bounded continuous functions.

\item[(ii)] For a bounded continuous function $\varphi$ on $\R_+$, write
\[
 U_\varphi(t,s):=\int_{[0,t+s]}\varphi(r)\dd\nu_{t,s}^\alpha(r).
\]
For $\lambda,\mu>0$, $\lambda\ne\mu$, its double Laplace transform is
\begin{equation}\label{laptest}
 \mathcal L(U_\varphi)(\lambda,\mu)
 =\frac{\mu^{\alpha-1}\mathcal L(\varphi)(\lambda)-\lambda^{\alpha-1}\mathcal L(\varphi)(\mu)}
 {\mu^\alpha-\lambda^\alpha}.
\end{equation}

\item[(iii)] For $t,s\geq0$ and $z\in\C$, the Mittag-Leffler product formula holds:
\begin{equation}\label{MLproduct}
 E_\alpha(zt^\alpha)E_\alpha(zs^\alpha)
 =\int_{[0,t+s]} E_\alpha(zr^\alpha)\dd\nu_{t,s}^{\alpha}(r).
\end{equation}
At $\alpha=1$ and $\alpha=2$, this is the usual exponential and cosine product formula, respectively.
\end{enumerate}
\end{theorem}
\begin{proof}
(i) For $0<\alpha<2$ and $t,s>0$, the support and sign assertions follow from \eqref{K}. By Proposition~\ref{hsymmetries}, the substitution $x=1/y$ gives
\[
 \int_0^{t/s}h_\alpha(x)\dd x+\int_0^{s/t}h_\alpha(x)\dd x=\int_0^\infty h_\alpha(x)\dd x=1-\frac1\alpha.
\]
Thus the absolutely continuous part has mass $1-1/\alpha$ and constant sign. Since it is mutually singular with the atom at $t+s$, the measure has mass one and the stated total variation norm. The boundary cases and $\alpha=2$ follow directly from the definition.

For a bounded continuous test function $\varphi$, the contribution of the absolutely continuous part when $0<\alpha<2$ and $t,s>0$ is
\[
 \int_0^{t/s}h_\alpha(x)\varphi(t-sx)\dd x
 +\int_0^{s/t}h_\alpha(x)\varphi(s-tx)\dd x.
\]
Dominated convergence gives continuity on the open quadrant. It also gives continuity at $(t,0)$ for $t>0$: the first integral tends to $(1-1/\alpha)\varphi(t)$ by \eqref{hmass}, and the second tends to zero, so that including the atomic part gives $\varphi(t)$. Symmetry gives continuity on the other axis. At $(0,0)$, unit mass, the uniform variation bound and the support in $[0,t+s]$ give weak continuity. At $\alpha=2$, weak continuity follows directly from the explicit measure.

(ii) For $0<\alpha<2$, Fubini's theorem and \eqref{K} give
\begin{align*}
 \mathcal L(U_\varphi)(\lambda,\mu)
 &=\frac{\mathcal L(\varphi)(\lambda)-\mathcal L(\varphi)(\mu)}{\alpha(\mu-\lambda)}\\
 &\quad+\mathcal L(h_\alpha)(\lambda,\mu)\mathcal L(\varphi)(\lambda)
 +\mathcal L(h_\alpha)(\mu,\lambda)\mathcal L(\varphi)(\mu).
\end{align*}
Absolute convergence follows from (i) and \eqref{hmass}. Substitution of \eqref{H} proves \eqref{laptest}. For $\alpha=2$, the two terms in its explicit measure give
\[
 \frac{\mathcal L(\varphi)(\lambda)-\mathcal L(\varphi)(\mu)}{2(\mu-\lambda)}
 +\frac{\mathcal L(\varphi)(\lambda)+\mathcal L(\varphi)(\mu)}{2(\lambda+\mu)},
\]
by splitting the quadrant at $t=s$ in the second integral. Their sum gives \eqref{laptest} also at order two, proving (ii).

(iii) Take $a\geq0$ and put $\varphi(r)=E_\alpha(-ar^\alpha)$, which is bounded on $\R_+$ by the classical Mittag-Leffler asymptotics (see \cite{GKMR}) and the exponential and cosine formulas at the endpoints. Integrating the defining series for sufficiently large $\lambda$ gives
\[
 \mathcal L(\varphi)(\lambda)=\frac{\lambda^{\alpha-1}}{\lambda^\alpha+a}.
\]
Using this formula in \eqref{laptest}, we obtain
\[
 \mathcal L(U_\varphi)(\lambda,\mu)
 =\mathcal L(\varphi)(\lambda)\mathcal L(\varphi)(\mu).
\]
Uniqueness of the double Laplace transform and continuity prove that $U_\varphi(t,s)=\varphi(t)\varphi(s)$, hence \eqref{MLproduct} for $z=-a$, including the boundary by definition. For fixed $t,s$, both sides are entire in $z$ by compact support. The identity theorem proves (iii).
\end{proof}
\begin{remark}
For $a\geq b\geq0$, let
\[
 \binom{a}{b}:=\frac{\Gamma(a+1)}{\Gamma(b+1)\Gamma(a-b+1)}.
\]
Comparison of coefficients in \eqref{MLproduct} yields, for $t,s>0$ and every integer $n\geq0$,
\begin{equation}\label{moments}
 \int_{[0,t+s]}r^{\alpha n}\dd\nu_{t,s}^{\alpha}(r)
 =\sum_{j=0}^n\binom{\alpha n}{\alpha j}t^{\alpha j}s^{\alpha(n-j)}.
\end{equation}
These moments uniquely determine $\nu_{t,s}^\alpha$ among compactly supported finite complex measures on $\R_+$, since polynomials in $r^\alpha$ are dense in $C([0,T])$ for each $T>0$. In particular, the product formula \eqref{prod} uniquely determines the compactly supported measure.
\end{remark}

For $0<\alpha<2$ and $n\geq1$, the identity \eqref{moments} is exactly \cite[Theorem 1.3]{HH} by symmetry, taking $\lambda=t/s\leq1$, multiplying by $s^{\alpha n}$ and substituting $r=s(1-u)$ and $r=t(1-u)$ in its two integrals. Summing the moments gives an alternative proof of \eqref{prod}; the case $n=0$ follows from the mass formula.

The following identity, valid for arbitrary continuous Banach-space-valued functions, will be used to characterize $\alpha$-resolvent families later in the paper. For $\beta>0$ and $t>0$, set $g_\beta(t)=t^{\beta-1}/\Gamma(\beta)$. We write $J_t^\alpha$ and $J_s^\alpha$ for convolution with $g_\alpha$ in the first and second variables, respectively.

\begin{lemma}\label{fractionalbalance}
Let $0<\alpha\leq2$, $X$ be a Banach space and $\varphi:\R_+\to X$ be continuous. Set
\[
 U_\varphi(t,s)=\int_{[0,t+s]}\varphi(r)\dd\nu_{t,s}^\alpha(r),\qquad t,s\geq0.
\]
Then
\begin{equation}
 (J_t^\alpha-J_s^\alpha)U_\varphi(t,s)
 =(g_\alpha\ast\varphi)(t)-(g_\alpha\ast\varphi)(s).
\label{balanceidentity}
\end{equation}
\end{lemma}
\begin{proof}[Proof using Laplace transforms]
By duality it is enough to consider scalar-valued functions. Fix $T>0$ and extend $\varphi|_{[0,T]}$ to a bounded continuous function $\varphi_T$ on $\R_+$, constant on $[T,\infty)$. By Theorem~\ref{scalar}(ii), for $\lambda,\mu>0$, $\lambda\ne\mu$,
\[
 \mathcal L(U_{\varphi_T})(\lambda,\mu)
 =\frac{\mu^{\alpha-1}\mathcal L(\varphi_T)(\lambda)
 -\lambda^{\alpha-1}\mathcal L(\varphi_T)(\mu)}
 {\mu^\alpha-\lambda^\alpha}.
\]
Since $\mathcal L(g_\alpha)(\lambda)=\lambda^{-\alpha}$, multiplication by $\lambda^{-\alpha}-\mu^{-\alpha}$ gives
\[
 \mathcal L\big((J_t^\alpha-J_s^\alpha)U_{\varphi_T}\big)(\lambda,\mu)
 =\frac{\lambda^{-\alpha}\mathcal L(\varphi_T)(\lambda)}{\mu}
 -\frac{\mu^{-\alpha}\mathcal L(\varphi_T)(\mu)}{\lambda}.
\]
This is the double Laplace transform of $(g_\alpha\ast\varphi_T)(t)-(g_\alpha\ast\varphi_T)(s)$. All transforms converge because of the boundedness of $\varphi_T$ and the uniform variation bound. Uniqueness of the Laplace transform and continuity give \eqref{balanceidentity} for $\varphi_T$. On $t+s\leq T$, the support of $\nu_{t,s}^\alpha$ ensures that all integrals depend only on $\varphi|_{[0,T]}$. Thus the identity holds there for $\varphi$, and $T$ is arbitrary.
\end{proof}
\begin{proof}[Proof using moments]
For $n\geq0$, take $\varphi_n=g_{\alpha n+1}$, with $\varphi_0=1$. The moment identity \eqref{moments} gives
\[
 U_{\varphi_n}(t,s)=\sum_{j=0}^n g_{\alpha j+1}(t)g_{\alpha(n-j)+1}(s).
\]
For $0<\alpha<2$ and $n\geq1$, these moments follow directly from \cite[Theorem 1.3]{HH}; for $n=0$, use the unit-mass identity proved in Theorem~\ref{scalar}(i) without Laplace transforms. At $\alpha=2$, the explicit measure and the even part of the binomial formula give the moments. Using $g_\alpha\ast g_\beta=g_{\alpha+\beta}$, the difference $(J_t^\alpha-J_s^\alpha)U_{\varphi_n}$ telescopes to $g_{\alpha(n+1)+1}(t)-g_{\alpha(n+1)+1}(s)$. This proves \eqref{balanceidentity} for every polynomial in $r^\alpha$. Such polynomials are dense in $C([0,T])$ for each $T>0$, and their finite linear combinations with vector coefficients are dense for continuous vector-valued functions. The uniform variation bound and local integrability of $g_\alpha$ allow passage to the limit on $t+s\leq T$. Since $T$ is arbitrary, \eqref{balanceidentity} holds in general.
\end{proof}

Another integral relation for the product measures is motivated by the characterization of fractional cosine functions in \cite[Theorem 2.1 and Definition 3.1]{MPJ}; see also \cite[Theorem 6.8 and Example 6.9]{ALM} for its extension to the setting of $(a,k)$-regularized resolvent families. Let $0<\alpha<2$, $\beta=2-\alpha$, and $\varphi:\R_+\to X$ be continuous. With $U_\varphi$ as in Lemma~\ref{fractionalbalance}, put $H=g_1\ast\varphi$. Then, for $t,s\geq0$,
\begin{align}\label{MPJbalance}
 &\int_{\max\{t,s\}}^{t+s}g_\beta(t+s-r)H(r)\dd r
 -\int_0^{\min\{t,s\}}g_\beta(t+s-r)H(r)\dd r\notag\\
 &\qquad=\int_0^t\!\int_0^s
 \big[g_\beta(t-u)+g_\beta(s-v)-g_\beta(t+s-u-v)\big]
 U_\varphi(u,v)\dd v\dd u.
\end{align}
To see this, by duality and the truncation argument in Lemma~\ref{fractionalbalance}, it suffices to take $\varphi$ bounded and scalar-valued. Write $F=\mathcal L(\varphi)$ and note that
\[
 \mathcal L\big(g_\beta(t+s)\big)(\lambda,\mu)
 =\frac{\lambda^{-\beta}-\mu^{-\beta}}{\mu-\lambda},
 \qquad \lambda,\mu>0,\quad\lambda\ne\mu.
\]
The left-hand side of \eqref{MPJbalance} is the difference of $(g_\beta\ast H)(t+s)$ and the two integrals of $g_\beta(t+s-r)H(r)$ over $[0,t]$ and $[0,s]$, respectively. Its double Laplace transform is
\[
 \frac{\mu^{-\beta}\lambda^{-1}F(\lambda)
 -\lambda^{-\beta}\mu^{-1}F(\mu)}{\mu-\lambda}.
\]
The transform of the right-hand side is
\[
 \frac{\mu^\alpha-\lambda^\alpha}{\lambda\mu(\mu-\lambda)}
 \mathcal L(U_\varphi)(\lambda,\mu),
\]
which coincides with the preceding expression by Theorem~\ref{scalar}(ii). Both sides are continuous on the quadrant: the right-hand side is a two-variable convolution with a locally integrable kernel (extend by zero outside the quadrant), and the terms on the left are continuous by local integrability of $g_\beta$ and continuity of $H$, by translating the integration variables. Uniqueness of the Laplace transform proves \eqref{MPJbalance} for bounded scalar functions. The support bound in Theorem~\ref{scalar}(i) then localizes the identity to each compact time interval, and duality gives the asserted vector-valued identity. In particular, testing with $\varphi(r)=E_\alpha(zr^\alpha)$ recovers \cite[equation (2.4)]{MPJ} for $1<\alpha<2$ (after multiplication by $\Gamma(2-\alpha)$), and extends the corresponding scalar identity to complex $z$ and all $0<\alpha<2$.

The following identity integrates the product measure along the line of constant sum. It will yield the one-parameter functional equation for resolvent families in \cite{MCL}.

\begin{proposition}\label{averagedproduct}
For $0<\alpha\leq2$ and $t\geq0$, the following identity holds in the weak sense of measures:
\begin{equation}\label{averagedmeasure}
 \alpha\int_0^t\nu_{s,t-s}^\alpha\dd s
 =t\delta_t+(\alpha-1)\chi_{[0,t]}\dd m.
\end{equation}
Equivalently, for a Banach space $X$ and $\varphi\in C([0,t];X)$,
\[
 \alpha\int_0^t\int_{[0,t]}\varphi(r)\dd\nu_{s,t-s}^\alpha(r)\dd s
 =t\varphi(t)+(\alpha-1)\int_0^t\varphi(r)\dd r.
\]
\end{proposition}
\begin{proof}
The assertion is trivial if $t=0$. Let $t>0$ and $0<\alpha<2$. The atom in \eqref{K} gives $t\delta_t/\alpha$. The integrated absolutely continuous part is supported in $[0,t]$, and, for $0<r<t$, its density is
\begin{align*}
 \int_0^t k_{s,t-s}^\alpha(r)\dd s
 &=2\int_0^{t-r}h_\alpha(t-r-v,v)\dd v\\
 &=2\int_0^\infty\frac{h_\alpha(x)}{1+x}\dd x
 =1-\frac1\alpha.
\end{align*}
Here we use the homogeneity of $h_\alpha$ and the substitution $x=(t-r-v)/v$. The last equality follows from the symmetry $h_\alpha(1/x)=x^2h_\alpha(x)$ in Proposition~\ref{hsymmetries}, which implies $2\int_0^\infty h_\alpha(x)/(1+x)\dd x=\int_0^\infty h_\alpha(x)\dd x$, and \eqref{hmass}. The uniform variation estimate justifies integration of the densities and testing the resulting measure identity against continuous vector-valued functions. For $\alpha=2$, the change of variables $r=|t-2s|$ gives $\int_0^t\delta_{|t-2s|}\dd s=\chi_{[0,t]}\dd m$, so the cosine product formula gives the same conclusion.
\end{proof}
In particular, applying \eqref{averagedmeasure} to $\varphi(r)=E_\alpha(zr^\alpha)$ and using \eqref{MLproduct}, we obtain the following scalar convolution identity
\[
 \alpha\int_0^t E_\alpha(zs^\alpha)E_\alpha(z(t-s)^\alpha)\dd s
 =tE_\alpha(zt^\alpha)+(\alpha-1)\int_0^t E_\alpha(zr^\alpha)\dd r,
 \qquad z\in\C.
\]

We next consider the behaviour of the product measures near the classical orders.

\begin{proposition}
For fixed $t,s\geq0$, $\nu_{t,s}^{\alpha}$ converges weakly to $\delta_{t+s}$ as $\alpha\to1$, and to $(\delta_{t+s}+\delta_{|t-s|})/2$ as $\alpha\uparrow2$.
\end{proposition}
\begin{proof}
If $ts=0$, the assertion follows from the boundary definition. Otherwise, the measures have uniformly bounded variation near either limit and are supported on the same compact interval. By weak-star compactness on $[0,t+s]$, along any weakly convergent subnet, the moment formula \eqref{moments} passes to the limit because $r^{\alpha n}$ converges uniformly on that interval. The limiting moments at order one are those of $\delta_{t+s}$ by the binomial theorem; at order two they are those of the stated average by the even part of the binomial formula. Uniqueness follows by polynomial approximation in $r$ or $r^2$, respectively, so the full families converge.
\end{proof}
The corresponding total variation estimates are established in Theorem~\ref{ordercontinuity}(ii).
 
The real fractional convolution for $1<\alpha<2$ is not a hypergroup, despite its positive product measures. Indeed, \eqref{K} gives $\operatorname{supp}\nu_{t,s}^\alpha=[0,\max\{t,s\}]\cup\{t+s\}$ for $t,s>0$, so $0$ belongs to the support for every $s>0$. This violates the involution axiom for hypergroups (see \cite{BH}), and the supports do not converge to $\{t\}$ in the Hausdorff topology as $s\downarrow0$, although the measures converge weakly to $\delta_t$.

The following theorem gives an independent obstruction to positivity for subdiffusive orders.

\begin{theorem}\label{optimal}
Let $0<\alpha\leq2$. A family of compactly supported probability measures on $\R_+$ satisfying \eqref{prod} for every $t,s\geq0$ and $z\in\C$ exists if and only if $1\leq\alpha\leq2$.
\end{theorem}
\begin{proof}
Existence for $1\leq\alpha\leq2$ follows from Theorem~\ref{scalar}. If $0<\alpha<1$, comparison of the first two moments of $r^\alpha$ gives the variance
\[
 \left(\frac{\Gamma(2\alpha+1)}{\Gamma(\alpha+1)^2}-2\right)t^\alpha s^\alpha<0
\]
for positive $t,s$. Indeed, the gamma ratio is strictly increasing by monotonicity of the digamma function, and equals two at order one.

\end{proof}

The Laplace transform of the product measures $\nu_{t,s}^\alpha$ will be useful in the study of the convolution algebras.

\begin{corollary}\label{lapmeasure}
Let $0<\alpha\leq2$ and $t,s\geq0$. The Laplace transform $\mathcal L(\nu_{t,s}^\alpha)$ is entire. For $0<\alpha<2$ and $t,s>0$,
\[
 \mathcal L(\nu_{t,s}^\alpha)(z)=\frac{e^{-z(t+s)}}{\alpha}
 +e^{-zt}\int_0^t e^{zu}h_\alpha(u,s)\dd u
 +e^{-zs}\int_0^s e^{zv}h_\alpha(v,t)\dd v.
\]
At the boundary $\mathcal L(\nu_{t,0}^\alpha)(z)=e^{-zt}$, and at the endpoints
\[
 \mathcal L(\nu_{t,s}^1)(z)=e^{-z(t+s)},\qquad
 \mathcal L(\nu_{t,s}^2)(z)=\tfrac12(e^{-z(t+s)}+e^{-z|t-s|}).
\]
In particular, for $\lambda,\mu>0$, $\lambda\ne\mu$, and $\operatorname{Re}z\geq0$,
\begin{equation}\label{triplelap}
 \int_0^\infty\!\int_0^\infty e^{-\lambda t-\mu s}\mathcal L(\nu_{t,s}^\alpha)(z)\dd t\dd s
 =\frac{1}{\mu^\alpha-\lambda^\alpha}\left(\frac{\mu^{\alpha-1}}{z+\lambda}-\frac{\lambda^{\alpha-1}}{z+\mu}\right).
\end{equation}
For $\mu=\lambda>0$, the right-hand side has the removable value
$\alpha^{-1}((z+\lambda)^{-2}+(\alpha-1)/(\lambda(z+\lambda)))$.
\end{corollary}
\begin{proof}
Compact support gives analyticity, and the explicit formula follows from \eqref{K} by changes of variables. The endpoint formulas follow directly from the endpoint measures. Taking $\varphi(r)=e^{-zr}$ in Theorem~\ref{scalar}(ii) yields \eqref{triplelap}. The diagonal value follows by continuity and differentiation.
\end{proof}

The following measure identity provides a direct connection between the fractional convolution product and the integral product identity for Mittag-Leffler functions established in \cite[Theorem 1]{PL}; its operator-valued counterpart for $(g_\alpha,1)$-regularized resolvent families is also discussed in \cite[Example 6.4, equation (6.5)]{ALM}.
\begin{lemma}\label{penglimeasure}
Let $0<\alpha<1$ and $t,s>0$. Then, in $M(\R_+)$,
\[
 \alpha\int_0^t\!\int_0^s\frac{\nu_{u,v}^\alpha}{(t+s-u-v)^{1+\alpha}}\dd v\dd u
 =\frac{\chi_{(\max\{t,s\},t+s)}-\chi_{(0,\min\{t,s\})}}{(t+s-\cdot)^\alpha}\dd m,
\]
where the density is zero outside $(0,t+s)$ and the measure integral is understood in the weak sense against continuous test functions.
\end{lemma}
\begin{proof}
Fix a bounded continuous function $\varphi$ on $\R_+$ and set $U_\varphi(t,s)=\int\varphi\dd\nu_{t,s}^\alpha$. By the uniform variation bound in Theorem~\ref{scalar}(i), the weak integral defines a bounded linear functional on $C([0,t+s])$, since $(u,v)\mapsto(t+s-u-v)^{-1-\alpha}$ is integrable on $[0,t]\times[0,s]$ for $0<\alpha<1$. The Riesz representation theorem therefore yields a finite measure. By Theorem~\ref{scalar}(ii), the double Laplace transform of $U_\varphi$ is given by \eqref{laptest}. Integrating along lines of constant sum gives
\[
 \int_0^\infty\!\int_0^\infty\frac{e^{-\lambda t-\mu s}}{(t+s)^{1+\alpha}}\dd s\dd t
 =\frac{\Gamma(1-\alpha)}{\alpha}\frac{\mu^\alpha-\lambda^\alpha}{\mu-\lambda},
\]
where the last equality follows by integration by parts. Hence the double Laplace transform of the left-hand side tested against $\varphi$ is
\[
 \Gamma(1-\alpha)\frac{\mu^{\alpha-1}\mathcal L(\varphi)(\lambda)-\lambda^{\alpha-1}\mathcal L(\varphi)(\mu)}{\mu-\lambda}.
\]
Testing the right-hand side against $\varphi$ gives
\[
 \int_0^{t+s}\frac{\varphi(r)}{(t+s-r)^\alpha}\dd r
 -\int_0^t\frac{\varphi(r)}{(t+s-r)^\alpha}\dd r
 -\int_0^s\frac{\varphi(r)}{(t+s-r)^\alpha}\dd r.
\]
Its double transform is the same: the first term is a function of $t+s$ with one-variable transform $\Gamma(1-\alpha)\lambda^{\alpha-1}\mathcal L(\varphi)(\lambda)$, while the two subtracted terms have transforms $\mathcal L(\varphi)(\lambda)$ and $\mathcal L(\varphi)(\mu)$ times the double transform of $(t+s)^{-\alpha}$, namely $\Gamma(1-\alpha)(\lambda^{\alpha-1}-\mu^{\alpha-1})/(\mu-\lambda)$. All exchanges are justified by boundedness of $\varphi$, the variation bound and local integrability of the kernels. Both expressions obtained by testing are continuous in the open quadrant: for the left-hand side use local integrability of the convolution kernel and local boundedness of $U_\varphi$ (extend by zero outside the quadrant); for the right-hand side use dominated convergence after translating the integration variable. Uniqueness of the double Laplace transform therefore gives equality everywhere. Since bounded continuous functions separate finite measures, the assertion follows.
\end{proof}

\begin{corollary}[{\cite[Theorem 1]{PL}}]\label{pengli}
Let $0<\alpha<1$. Then, for $t,s>0$ and $z\in\C$,
\begin{align*}
 &\alpha\int_0^t\int_0^s\frac{E_\alpha(zu^\alpha)E_\alpha(zv^\alpha)}{(t+s-u-v)^{1+\alpha}}\dd v\dd u\\
 &=\int_0^{t+s}\!\frac{E_\alpha(zr^\alpha)}{(t+s-r)^\alpha}\dd r
 -\int_0^t\!\frac{E_\alpha(zr^\alpha)}{(t+s-r)^\alpha}\dd r
 -\int_0^s\!\frac{E_\alpha(zr^\alpha)}{(t+s-r)^\alpha}\dd r.
\end{align*}
\end{corollary}
\begin{proof}
Apply Lemma~\ref{penglimeasure} to $r\mapsto E_\alpha(zr^\alpha)$ on $[0,t+s]$, using a bounded continuous extension, and use \eqref{MLproduct}.
\end{proof}

We conclude with a consequence of the sign, support and unit mass of the product measures. A comparison principle for nondecreasing test functions yields, by choosing Mittag-Leffler functions and powers as test functions, two-sided estimates and a common proof of the neo-classical inequality and its converse.
\begin{theorem}\label{monotonecomparison}
Let $0<\alpha\leq2$ and $t,s>0$.

\noindent (i) Let $\varphi:[0,\infty)\to\R$ be continuous and nondecreasing. Then
\[
 \int_{[0,t+s]}\varphi(r)\dd\nu_{t,s}^\alpha(r)
 \begin{cases}
 \geq\varphi(t+s),&0<\alpha<1,\\
 =\varphi(t+s),&\alpha=1,\\
 \leq\varphi(t+s),&1<\alpha\leq2.
 \end{cases}
\]
For strictly increasing $\varphi$, the inequalities for $\alpha\ne1$ are strict.

\noindent (ii) For $x>0$,
\begin{align*}
 \alpha E_\alpha(xt^\alpha)E_\alpha(xs^\alpha)&<E_\alpha(x(t+s)^\alpha)<E_\alpha(xt^\alpha)E_\alpha(xs^\alpha), &\qquad 0<\alpha<1,\\
 E_\alpha(xt^\alpha)E_\alpha(xs^\alpha)&<E_\alpha(x(t+s)^\alpha)<\alpha E_\alpha(xt^\alpha)E_\alpha(xs^\alpha), &\qquad 1<\alpha\leq2.
\end{align*}
\noindent (iii) For every integer $n\geq1$,
\begin{align*}
 \alpha\sum_{j=0}^n\binom{\alpha n}{\alpha j}t^{\alpha j}s^{\alpha(n-j)}
 &<(t+s)^{\alpha n}<\sum_{j=0}^n\binom{\alpha n}{\alpha j}t^{\alpha j}s^{\alpha(n-j)},\\[-2pt]
 &\hfill 0<\alpha<1,\\
 \sum_{j=0}^n\binom{\alpha n}{\alpha j}t^{\alpha j}s^{\alpha(n-j)}
 &<(t+s)^{\alpha n}\leq\alpha\sum_{j=0}^n\binom{\alpha n}{\alpha j}t^{\alpha j}s^{\alpha(n-j)},\\[-2pt]
 &\hfill 1<\alpha\leq2.
\end{align*}
For $\alpha=1$, all three quantities in each case coincide. In (iii), for $1<\alpha\leq2$, equality in the upper bound holds if and only if $\alpha=2$ and $t=s$.
\end{theorem}
\begin{proof}
For $0<\alpha<2$, $\alpha\ne1$, the unit-mass identity gives
\begin{align*}
 \int_{[0,t+s]}\varphi(r)\dd\nu_{t,s}^\alpha(r)-\varphi(t+s)
 &=\int_0^t h_\alpha(t-r,s)[\varphi(r)-\varphi(t+s)]\dd r\\
 &\quad+\int_0^s h_\alpha(s-r,t)[\varphi(r)-\varphi(t+s)]\dd r.
\end{align*}
Both differences in brackets are nonpositive and the kernel has the sign of $\alpha-1$. Strictness follows from strict monotonicity and the nonvanishing of the kernel on the open intervals. The endpoint formulas for the measures prove the assertions at $\alpha=1,2$, since $|t-s|<t+s$. This proves (i).

The series shows that $r\mapsto E_\alpha(xr^\alpha)$ is positive and strictly increasing. Apply (i) and the product formula \eqref{MLproduct}. The other inequality follows from the sign of the continuous remainder after subtracting $E_\alpha(x(t+s)^\alpha)/\alpha$ from the product. At order two the remainder is $E_\alpha(x|t-s|^\alpha)/2>0$. For the binomial inequalities apply \eqref{moments} and the same argument to $\varphi(r)=r^{\alpha n}$; at order two the remainder is $|t-s|^{2n}/2$.
\end{proof}
These inequalities recover the neo-classical inequality and its reverse form \cite[Theorems 1.2 and 1.3]{HH}, as well as the Mittag-Leffler and converse binomial inequalities \cite[Theorems 1.1 and 1.3]{HN}, in the range $0<\alpha\leq2$. The results in \cite[Theorems 1.1 and 1.3]{HN} also cover orders above two; the present measure comparison does not address that range. Furthermore, \cite[Theorem 2.2]{HN} establishes log-concavity of $E_\alpha(t^\alpha)$ for $0<\alpha<1$ and log-convexity for $1<\alpha<2$, using the exponential representation in Lemma~\ref{stieltjes}. Our contribution is the common measure-theoretic comparison for arbitrary nondecreasing test functions.

\section{Mittag-Leffler convolution algebras}\label{sec:algebras}
\begin{figure}[H]
\centering
\begin{tikzpicture}[x=0.68cm,y=0.68cm,>=stealth,font=\small]
\begin{scope}[xshift=0.0cm]
\def\boundarycoords{(3.64005,-3.50000) (3.55600,-3.41250) (3.47212,-3.32500) (3.38842,-3.23750) (3.30492,-3.15000) (3.22163,-3.06250) (3.13857,-2.97500) (3.05576,-2.88750) (2.97321,-2.80000) (2.89096,-2.71250) (2.80903,-2.62500) (2.72744,-2.53750) (2.64622,-2.45000) (2.56543,-2.36250) (2.48508,-2.27500) (2.40524,-2.18750) (2.32594,-2.10000) (2.24726,-2.01250) (2.16925,-1.92500) (2.09199,-1.83750) (2.01556,-1.75000) (1.94008,-1.66250) (1.86564,-1.57500) (1.79239,-1.48750) (1.72047,-1.40000) (1.65005,-1.31250) (1.58134,-1.22500) (1.51456,-1.13750) (1.45000,-1.05000) (1.38795,-0.96250) (1.32877,-0.87500) (1.27285,-0.78750) (1.22066,-0.70000) (1.17267,-0.61250) (1.12944,-0.52500) (1.09152,-0.43750) (1.05948,-0.35000) (1.03388,-0.26250) (1.01520,-0.17500) (1.00382,-0.08750) (1.00000,0.00000) (1.00382,0.08750) (1.01520,0.17500) (1.03388,0.26250) (1.05948,0.35000) (1.09152,0.43750) (1.12944,0.52500) (1.17267,0.61250) (1.22066,0.70000) (1.27285,0.78750) (1.32877,0.87500) (1.38795,0.96250) (1.45000,1.05000) (1.51456,1.13750) (1.58134,1.22500) (1.65005,1.31250) (1.72047,1.40000) (1.79239,1.48750) (1.86564,1.57500) (1.94008,1.66250) (2.01556,1.75000) (2.09199,1.83750) (2.16925,1.92500) (2.24726,2.01250) (2.32594,2.10000) (2.40524,2.18750) (2.48508,2.27500) (2.56543,2.36250) (2.64622,2.45000) (2.72744,2.53750) (2.80903,2.62500) (2.89096,2.71250) (2.97321,2.80000) (3.05576,2.88750) (3.13857,2.97500) (3.22163,3.06250) (3.30492,3.15000) (3.38842,3.23750) (3.47212,3.32500) (3.55600,3.41250) (3.64005,3.50000)}

\fill[blue!12] (-4,-3.5) -- plot coordinates {\boundarycoords} -- (-4,3.5) -- cycle;
\draw[blue!65!black,thick] plot coordinates {\boundarycoords};
\draw[gray!65] (-4,-3.5) rectangle (4,3.5);
\draw[->] (-4.15,0) -- (4.3,0) node[right] {$\operatorname{Re}z$};
\draw[->] (0,-3.65) -- (0,3.72) node[above] {$\operatorname{Im}z$};
\foreach \x in {-3,-2,-1,1,2,3} {\draw (\x,0.07)--(\x,-0.07) node[below,font=\scriptsize] {$\x$};}
\foreach \y in {-3,-2,-1,1,2,3} {\draw (0.07,\y)--(-0.07,\y) node[left,font=\scriptsize] {$\y$};}
\node[below left,font=\scriptsize] at (0,0) {$0$};
\node[font=\normalsize] at (0,-4.17) {$\Sigma_{\frac12,1}$};
\end{scope}
\begin{scope}[xshift=7.7cm]
\def\boundarycoords{(-0.40625,-3.50000) (-0.35140,-3.41250) (-0.29708,-3.32500) (-0.24331,-3.23750) (-0.19013,-3.15000) (-0.13754,-3.06250) (-0.08558,-2.97500) (-0.03426,-2.88750) (0.01638,-2.80000) (0.06631,-2.71250) (0.11551,-2.62500) (0.16394,-2.53750) (0.21158,-2.45000) (0.25837,-2.36250) (0.30430,-2.27500) (0.34931,-2.18750) (0.39336,-2.10000) (0.43640,-2.01250) (0.47840,-1.92500) (0.51929,-1.83750) (0.55902,-1.75000) (0.59753,-1.66250) (0.63476,-1.57500) (0.67065,-1.48750) (0.70513,-1.40000) (0.73811,-1.31250) (0.76954,-1.22500) (0.79933,-1.13750) (0.82739,-1.05000) (0.85365,-0.96250) (0.87802,-0.87500) (0.90041,-0.78750) (0.92073,-0.70000) (0.93890,-0.61250) (0.95485,-0.52500) (0.96848,-0.43750) (0.97974,-0.35000) (0.98857,-0.26250) (0.99491,-0.17500) (0.99872,-0.08750) (1.00000,0.00000) (0.99872,0.08750) (0.99491,0.17500) (0.98857,0.26250) (0.97974,0.35000) (0.96848,0.43750) (0.95485,0.52500) (0.93890,0.61250) (0.92073,0.70000) (0.90041,0.78750) (0.87802,0.87500) (0.85365,0.96250) (0.82739,1.05000) (0.79933,1.13750) (0.76954,1.22500) (0.73811,1.31250) (0.70513,1.40000) (0.67065,1.48750) (0.63476,1.57500) (0.59753,1.66250) (0.55902,1.75000) (0.51929,1.83750) (0.47840,1.92500) (0.43640,2.01250) (0.39336,2.10000) (0.34931,2.18750) (0.30430,2.27500) (0.25837,2.36250) (0.21158,2.45000) (0.16394,2.53750) (0.11551,2.62500) (0.06631,2.71250) (0.01638,2.80000) (-0.03426,2.88750) (-0.08558,2.97500) (-0.13754,3.06250) (-0.19013,3.15000) (-0.24331,3.23750) (-0.29708,3.32500) (-0.35140,3.41250) (-0.40625,3.50000)}

\fill[blue!12] (-4,-3.5) -- plot coordinates {\boundarycoords} -- (-4,3.5) -- cycle;
\draw[blue!65!black,thick] plot coordinates {\boundarycoords};
\draw[gray!65] (-4,-3.5) rectangle (4,3.5);
\draw[->] (-4.15,0) -- (4.3,0) node[right] {$\operatorname{Re}z$};
\draw[->] (0,-3.65) -- (0,3.72) node[above] {$\operatorname{Im}z$};
\foreach \x in {-3,-2,-1,1,2,3} {\draw (\x,0.07)--(\x,-0.07) node[below,font=\scriptsize] {$\x$};}
\foreach \y in {-3,-2,-1,1,2,3} {\draw (0.07,\y)--(-0.07,\y) node[left,font=\scriptsize] {$\y$};}
\node[below left,font=\scriptsize] at (0,0) {$0$};
\node[font=\normalsize] at (0,-4.17) {$\Sigma_{\frac32,1}$};
\end{scope}
\end{tikzpicture}
\caption{The regions $\Sigma_{\frac12,1}$ and $\Sigma_{\frac32,1}$ (shaded), with boundary $z=(1+iy)^\alpha$, $y\in\R$.}
\label{fig:spectral-regions}
\end{figure}
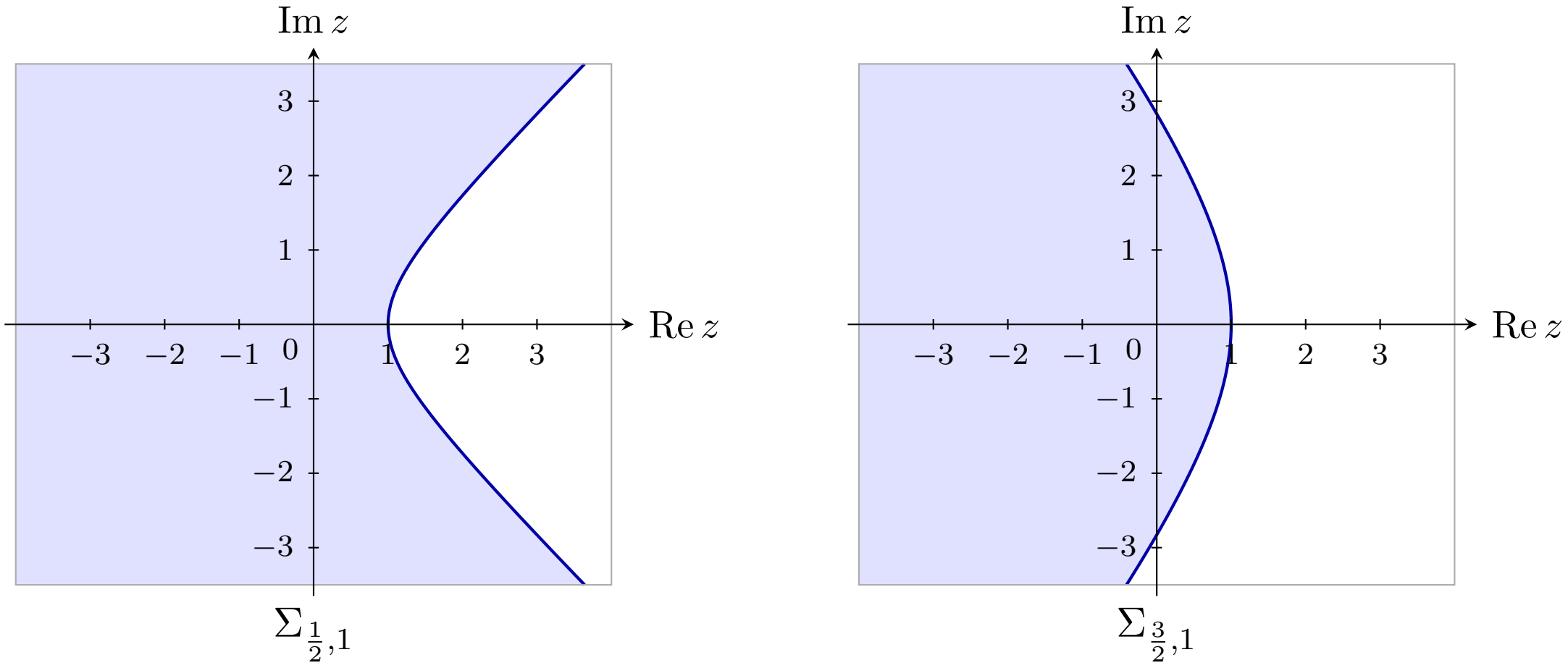

We now use the fractional convolution measures constructed in Section~\ref{fractionalproduct} to define a product on $M_\omega(\R_+)$, including $M(\R_+)$ when $\omega=0$. Throughout this section, $0<\alpha\leq2$ and $C_\alpha$ is the constant in Theorem~\ref{scalar}.
\begin{definition}\label{defmeasureproduct}
Let $\mu,\nu\in M_\omega(\R_+)$. Their fractional convolution product is the measure defined, for every Borel set $B\subseteq\R_+$, by
\[
 (\mu\sa\nu)(B):=\int_{\R_+}\!\int_{\R_+}\nu_{t,s}^{\alpha}(B)\dd\mu(t)\dd\nu(s).
\]
In particular, $\delta_t\sa\delta_s=\nu_{t,s}^\alpha$ for $t,s\geq0$.
\end{definition}
The explicit measures at the classical orders $\alpha=1$ and $\alpha=2$ give the usual and cosine convolutions, respectively. In particular, identifying functions with their absolutely continuous measures, the restrictions to $L^1_\omega(\R_+)$ recover exactly the products introduced in Section~\ref{sec:introduction}:
\[
 \ast_1=\ast,\qquad \ast_2=\ast_c.
\]
For $0<\alpha\leq2$, put
\[
 \Sigma_\alpha:=\{0\}\cup\{z\in\C\setminus\{0\}: |\arg z|\geq\alpha\pi/2\}.
\]
For $\omega\geq0$ define
\[
 \Sigma_{\alpha,\omega}:=\Sigma_\alpha\cup
 \{z\ne0:|\arg z|<\alpha\pi/2,\ \operatorname{Re}(z^{1/\alpha})\leq\omega\}.
\]
In particular, $\Sigma_{\alpha,0}=\Sigma_\alpha$. The classical Mittag-Leffler asymptotics (see \cite{GKMR}) and the exponential and cosine formulas at the endpoints show that $r\mapsto E_\alpha(zr^\alpha)$ is bounded on $\R_+$ if and only if $z\in\Sigma_\alpha$; more generally $e^{-\omega r}E_\alpha(zr^\alpha)$ is bounded if and only if $z\in\Sigma_{\alpha,\omega}$. Figure~\ref{fig:spectral-regions} illustrates the cases $\alpha=1/2$ and $\alpha=3/2$ for $\omega=1$.

More precisely, the scalar Wright subordination formula with respect to the cosine function (see \cite[Theorem 3.1]{Baz} and \cite[Theorem 12]{AM}) yields $|E_\alpha(-x)|\leq1$ for $x\geq0$ and $0<\alpha<2$, since the subordination kernel is a probability density. The estimate also holds for $\alpha=2$, as $E_2(-x)=\cos(\sqrt{x})$. Consequently,
\[
 \sup_{a\geq0}|\mathcal E_\alpha(\mu)(-a)|\leq\|\mu\|,
 \qquad \mu\in M(\R_+).
\]

\begin{theorem}\label{measure}
The fractional convolution product is a commutative and associative bilinear product on $M_\omega(\R_+)$ with unit $\delta_0$. Moreover,
\[
 \|\mu\sa\nu\|_\omega\leq C_\alpha\|\mu\|_\omega\|\nu\|_\omega,
 \qquad
 (\mu\sa\nu)(\R_+)=\mu(\R_+)\nu(\R_+).
\]
The constant $C_\alpha$ is optimal, and the product preserves positivity if and only if $1\leq\alpha\leq2$. Moreover, for $\mu,\nu\in M_\omega(\R_+)$,
\[
 \mathcal E_\alpha(\mu\sa\nu)(z)
 =\mathcal E_\alpha(\mu)(z)\mathcal E_\alpha(\nu)(z),\qquad z\in\Sigma_{\alpha,\omega}.
\]
The Mittag-Leffler transform is injective on $M(\R_+)$: if $\mathcal E_\alpha(\mu)(-a)=0$ for all $a>0$, then $\mu=0$. In particular, for every $t,s\geq0$, $\nu_{t,s}^\alpha$ is the unique finite complex measure on $\R_+$ satisfying the product formula \eqref{MLproduct} for $z<0$, without any restriction on its support. Consequently, $(M_\omega(\R_+),\sa)$ is a unital semisimple Banach algebra under the equivalent submultiplicative norm $C_\alpha\|\cdot\|_\omega$.
\end{theorem}
\begin{proof}
Weak continuity from Theorem~\ref{scalar} and the monotone class theorem give Borel measurability of $(t,s)\mapsto\nu_{t,s}^{\alpha}(B)$ for every Borel set $B$. The explicit formulas for $\nu_{t,s}^{\alpha}$, including the boundary cases, also give Borel measurability of $(t,s)\mapsto|\nu_{t,s}^{\alpha}|(B)$. By Theorem~\ref{scalar}, we have $\|\nu_{t,s}^{\alpha}\|\leq C_\alpha$ uniformly in $t,s\geq0$. Thus the integral in Definition~\ref{defmeasureproduct} is well defined, and countable additivity follows from that of $\nu_{t,s}^{\alpha}$ by dominated convergence. The variation of the resulting measure is dominated by the integral of the variations of the product measures (apply the triangle inequality to each finite Borel partition). In particular, it is finite and, by the support bound,
\[
 \|\mu\sa\nu\|_\omega\leq
 \int_{\R_+}\!\int_{\R_+}\int_{\R_+} e^{\omega r}\dd|\nu_{t,s}^\alpha|(r)\dd|\mu|(t)\dd|\nu|(s)
 \leq C_\alpha\|\mu\|_\omega\|\nu\|_\omega.
\]
By approximation by simple functions and dominated convergence, for every bounded Borel function $\varphi$,
\[
 \int_{\R_+}\varphi(r)\dd(\mu\sa\nu)(r)
 =\int_{\R_+}\!\int_{\R_+}
 \left(\int_{\R_+}\varphi(r)\dd\nu_{t,s}^{\alpha}(r)\right)\dd\mu(t)\dd\nu(s).
\]

Bilinearity follows from the definition, and commutativity from $\nu_{t,s}^{\alpha}=\nu_{s,t}^{\alpha}$. Since $\nu_{t,0}^{\alpha}=\delta_t$ and $\nu_{t,s}^{\alpha}(\R_+)=1$, we obtain
\[
 (\mu\sa\delta_0)(B)=\int_{\R_+}\delta_t(B)\dd\mu(t)=\mu(B),
 \qquad
 (\mu\sa\nu)(\R_+)=\mu(\R_+)\nu(\R_+).
\]
For $t,s>0$, $\|\delta_t\sa\delta_s\|_\omega\geq\|\nu_{t,s}^{\alpha}\|=C_\alpha$, whereas $\|\delta_t\|_\omega\|\delta_s\|_\omega=e^{\omega(t+s)}\to1$ as $t,s\downarrow0$. This proves optimality. When $1\leq\alpha\leq2$, the product measures are positive, and hence so is the product of positive measures. In contrast, if $0<\alpha<1$ and $t,s>0$, the absolutely continuous part of $\nu_{t,s}^{\alpha}$ is nonpositive and has mass $1-1/\alpha<0$. Thus positivity fails even for the product of two Dirac measures.

For $z\in\Sigma_{\alpha,\omega}$, the weighted bound for $E_\alpha$ and the support estimate justify Fubini in \eqref{MLproduct} and give
\begin{align*}
 \mathcal E_\alpha(\mu\sa\nu)(z)
 &=\int_{\R_+}\!\int_{\R_+}E_\alpha(zt^\alpha)E_\alpha(zs^\alpha)\dd\mu(t)\dd\nu(s)\\
 &=\mathcal E_\alpha(\mu)(z)\mathcal E_\alpha(\nu)(z).
\end{align*}
The same identity is valid for all $z\in\C$ when both measures are compactly supported, since their product is also compactly supported.

Suppose that $\mathcal E_\alpha(\mu)(-a)=0$ for every $a>0$. Put $a=u^\alpha$ and take the Laplace transform with respect to $u$, with parameter $s>0$. Uniform boundedness of $E_\alpha$ on the negative real axis justifies Fubini's theorem. Using the Laplace transform of $E_\alpha(-t^\alpha u^\alpha)$ (initially obtained for large $s$ by termwise integration and then extended to all $s>0$ by analyticity), we obtain
\[
 0=\int_{\R_+}\frac{s^{\alpha-1}}{s^\alpha+t^\alpha}\dd\mu(t).
\]
The image measure under $t\mapsto t^\alpha$ has zero Stieltjes transform. Its uniqueness follows by writing $(v+x)^{-1}=\int_0^\infty e^{-y(v+x)}\dd y$ and applying uniqueness of the Laplace transform twice. Thus the image measure and hence $\mu$ vanish. In particular, if $\eta\in M(\R_+)$ satisfies \eqref{MLproduct} for $z<0$ with $\eta$ in place of $\nu_{t,s}^\alpha$, then $\mathcal E_\alpha(\eta-\nu_{t,s}^\alpha)(-a)=0$ for all $a>0$. Injectivity gives $\eta=\nu_{t,s}^\alpha$, even if the support of $\eta$ is not assumed to be compact.

For arbitrary $\mu,\nu,\eta\in M_\omega(\R_+)$, multiplicativity gives
\[
 \mathcal E_\alpha((\mu\sa\nu)\sa\eta)(-a)
 =\mathcal E_\alpha(\mu\sa(\nu\sa\eta))(-a),\qquad a>0.
\]
Injectivity yields associativity. The norm $C_\alpha\|\cdot\|_\omega$ is equivalent to the weighted variation norm and is submultiplicative by the norm estimate. Completeness follows by the isometry $\mu\mapsto e^{\omega\cdot}\mu$ onto $M(\R_+)$. Finally, the functions $\mu\mapsto\mathcal E_\alpha(\mu)(-a)$, $a>0$, are bounded characters (they take the value one at $\delta_0$) and separate points, proving semisimplicity.
\end{proof}

\begin{remark}\label{classicaltransforms}
At the classical orders, the Mittag-Leffler transform recovers the Laplace and cosine transforms, up to a change of spectral parameter. Indeed,
\[
 \mathcal E_1(\mu)(z)=\mathcal L(\mu)(-z),\qquad
 \mathcal E_2(\mu)(z)=\mathcal C(\mu)(\sqrt z),
\]
respectively for $z\in\Sigma_{1,\omega}$ and $z\in\Sigma_{2,\omega}$, where $\mathcal C(\mu)(\lambda)=\int_{\R_+}\cosh(\lambda t)\dd\mu(t)$, $|\operatorname{Re}\lambda|\leq\omega$, is the hyperbolic cosine transform (see \cite{Miana08} and \cite[Section 2.2]{MM22} for the cosine convolution algebra). The square-root choice is immaterial by evenness of $\cosh$. Equivalently, writing $\mathcal F_c(\mu)(\xi)=\int_{\R_+}\cos(\xi t)\dd\mu(t)$ for $|\operatorname{Im}\xi|\leq\omega$, we have
\[
 \mathcal F_c(\mu)(\xi)=\mathcal C(\mu)(i\xi)=\mathcal E_2(\mu)(-\xi^2).
\]
Thus the multiplicativity of either cosine transform with respect to $\ast_c=\ast_2$ is the same identity in different spectral parameters. When $\omega=0$, the parameter $z=-\xi^2$, $\xi\geq0$, ranges over all of $\Sigma_{2,0}=(-\infty,0]$. The same identities hold for functions identified with absolutely continuous measures.
\end{remark}

We next compute the Laplace transform of the fractional convolution product, using Corollary~\ref{lapmeasure}.
\begin{proposition}\label{lapproduct}
Let $\mu,\nu\in M_\omega(\R_+)$ and $\operatorname{Re}z\geq-\omega$. Then
\[
 \mathcal L(\mu\sa\nu)(z)=\int_{\R_+}\!\int_{\R_+}\mathcal L(\nu_{t,s}^\alpha)(z)\dd\mu(t)\dd\nu(s).
\]
For $0<\alpha<2$, we have
\begin{align*}
 \mathcal L(\mu\sa\nu)(z)
 &=\frac{\mathcal L(\mu)(z)\mathcal L(\nu)(z)}{\alpha}\\
 &\quad+\left(1-\frac1\alpha\right)\bigl[\mu(\{0\})\mathcal L(\nu)(z)
 +\nu(\{0\})\mathcal L(\mu)(z)-\mu(\{0\})\nu(\{0\})\bigr]\\
 &\quad+\int_{(0,\infty)^2}\left[e^{-zt}\int_0^t e^{zu}h_\alpha(u,s)\dd u
 +e^{-zs}\int_0^s e^{zv}h_\alpha(v,t)\dd v\right]\dd\mu(t)\dd\nu(s).
\end{align*}
For $\alpha=2$ the measure formula becomes
\[
 \mathcal L(\mu\ast_2\nu)(z)=\frac12\mathcal L(\mu)(z)\mathcal L(\nu)(z)
 +\frac12\int_{\R_+}\!\int_{\R_+}e^{-z|t-s|}\dd\mu(t)\dd\nu(s).
\]
\end{proposition}
\begin{proof}
The first identity is the defining product formula tested against $r\mapsto e^{-zr}$. For $0<\alpha<2$, insert the explicit transform in Corollary~\ref{lapmeasure} on the open quadrant and the boundary formula on the coordinate axes; the contribution of the axes yields the correction term for atoms at zero. The integrals are absolutely convergent since $|e^{-z(t-u)}|\leq e^{\omega t}$ for $0\leq u\leq t$ and $\|h_\alpha(\cdot,v)\|_1=|1-1/\alpha|$. The formula for $\alpha=2$ follows directly from the cosine product measure.
\end{proof}

We identify $f\in L^1_\omega(\R_+)$ with the measure $f\dd m$. For $s\geq0$, define the fractional translation by $\tau_\alpha(s)f=\delta_s\sa f$. In particular, $\tau_\alpha(0)f=f$. If $0<\alpha<2$ and $s>0$, then \eqref{K} gives, for almost every $r>0$,
\begin{equation}\label{tau}
 (\tau_\alpha(s)f)(r)=\frac1\alpha\chi_{(s,\infty)}(r)f(r-s)
 +(h_\alpha(\cdot,s)\circ f)(r)
 +\chi_{(0,s)}(r)\int_0^\infty h_\alpha(s-r,v)f(v)\dd v.
\end{equation}
Here the terms with characteristic functions are understood to be zero outside the indicated intervals. For $\alpha=2$ the corresponding formula is
\[
 (\tau_2(s)f)(r)=\frac12\bigl(f(|r-s|)+f(r+s)\bigr),\qquad \text{a.e. }r>0.
\]
\begin{theorem}\label{ideal}
Let $0<\alpha\leq2$. The space $L^1_\omega(\R_+)$ is a closed ideal of $(M_\omega(\R_+),\sa)$. For $f,g\in L^1_\omega(\R_+)$, $0<\alpha<2$ and almost every $r>0$,
\[
 (f\sa g)(r)=\frac1\alpha(f\ast g)(r)
 +\int_0^\infty\bigl[g(s)(h_\alpha(\cdot,s)\circ f)(r)
 +f(s)(h_\alpha(\cdot,s)\circ g)(r)\bigr]\dd s.
\]
Moreover, for $s\geq0$ and $f,g\in L^1_\omega(\R_+)$,
\[
 \|\tau_\alpha(s)f\|_{1,\omega}\leq C_\alpha e^{\omega s}\|f\|_{1,\omega},\qquad
 \|f\sa g\|_{1,\omega}\leq C_\alpha\|f\|_{1,\omega}\|g\|_{1,\omega},
\]
and the constant in the product estimate is optimal. Moreover, the operator norm of the fractional translation on $L^1_\omega(\R_+)$ is given exactly by
\begin{equation}\label{exacttranslationnorm}
 \|\tau_\alpha(s)\|=C_\alpha e^{\omega s},\qquad s>0,
\end{equation}
while $\|\tau_\alpha(0)\|=1$. The map $s\mapsto\tau_\alpha(s)f$ is norm continuous on $\R_+$ in $L^1_\omega$. The functions $b_\varepsilon=\varepsilon^{-1}\chi_{(0,\varepsilon)}$, $0<\varepsilon\leq1$, form a bounded approximate identity with $\|b_\varepsilon\|_{1,\omega}\to1$ as $\varepsilon\downarrow0$.
For $f,g\in L^1(\R_+)$,
\[
 \int_{\R_+}(f\sa g)(r)\dd r
 =\left(\int_{\R_+}f(r)\dd r\right)\left(\int_{\R_+}g(r)\dd r\right).
\]
Consequently, $(L^1_\omega(\R_+),\sa)$ is a commutative semisimple Banach algebra with respect to the equivalent norm $C_\alpha\|\cdot\|_{1,\omega}$ and has a bounded approximate identity.
\end{theorem}
\begin{proof}
We first give the unweighted proof. For $t\geq0$, $\delta_t\sa f$ is absolutely continuous by \eqref{tau} and the cosine translation formula, with density $(\tau_\alpha(t)f)(r)$. These formulas also give a jointly measurable representative of the density in $(t,r)$. For every $\mu\in M(\R_+)$ and Borel set $B$, Fubini's theorem and Definition~\ref{defmeasureproduct} give
\[
 (\mu\sa f)(B)=\int_{\R_+}(\delta_t\sa f)(B)\dd\mu(t).
\]
In particular, $\mu\sa f$ vanishes on every $m$-null Borel set. Hence $L^1(\R_+)$ is an ideal, closed in the total variation norm.

Taking $\mu=g\dd m$ in the preceding identity gives, for almost every $r>0$,
\[
 (f\sa g)(r)=\int_0^\infty g(t)(\tau_\alpha(t)f)(r)\dd t.
\]
The uniform variation bound in Theorem~\ref{measure} justifies integration of the densities. For $0<\alpha<2$, insert \eqref{tau} into this equality. The first term yields $(f\ast g)(r)/\alpha$ and the second yields $\int_0^\infty g(s)(h_\alpha(\cdot,s)\circ f)(r)\dd s$. For the third term, changing the order of integration gives
\[
 \int_r^\infty\!\int_0^\infty h_\alpha(t-r,s)f(s)g(t)\dd s\dd t
 =\int_0^\infty f(s)(h_\alpha(\cdot,s)\circ g)(r)\dd s.
\]
These exchanges are justified by Fubini's theorem, since \eqref{hmass} gives $\|h_\alpha(\cdot,s)\|_1=|1-1/\alpha|$ and $\|h_\alpha(\cdot,s)\circ f\|_1\leq|1-1/\alpha|\|f\|_1$. This proves the explicit convolution formula.

The two norm estimates follow from Theorem~\ref{measure}, applied to the products $\delta_s\sa f$ and $f\sa g$. To prove optimality when $0<\alpha<1$, choose nonnegative functions $f,g$ of integral one supported in $[1,1+\varepsilon]$, with $0<\varepsilon<1$. By \eqref{K}, the positive usual convolution term is supported in $[2,2+2\varepsilon]$ and the nonpositive remainder in $[0,1+\varepsilon]$. Their masses are $1/\alpha$ and $1-1/\alpha$, respectively, so $\|f\sa g\|_1=C_\alpha$. For $1\leq\alpha\leq2$, positivity and the mass identity give equality for all nonnegative $f,g$.

We next prove norm continuity of the translations. First suppose $0<\alpha<2$. The first term in \eqref{tau} is continuous in $s$ by continuity of ordinary translations in $L^1$. By homogeneity of $h_\alpha$, the second term becomes
\[
 \int_0^\infty h_\alpha(v)f(r+sv)\dd v.
\]
Its continuity, including at $s=0$, follows by dominated convergence in $L^1(\R_+)$, using $h_\alpha\in L^1(\R_+)$. For the third term, let $H_v$ be the extension of $h_\alpha(\cdot,v)$ by zero to the negative half-line. Then this term is the restriction to $r>0$ of $\int_0^\infty H_v(s-r)f(v)\dd v$. Continuity follows from continuity of translations in $L^1(\R)$ and dominated convergence, since $\|H_v\|_1=|1-1/\alpha|$ by \eqref{hmass}. At $s=0$ the third term is zero, while the first two have limits $f/\alpha$ and $(1-1/\alpha)f$, respectively. For $\alpha=2$, the cosine translation formula, applied to the even extension of $f$ to $\R$, gives norm continuity directly.

Since the map $s\mapsto\tau_\alpha(s)f$ is norm continuous and uniformly bounded, the measure identity proved above may now be expressed as a Bochner integral in $L^1(\R_+)$:
\[
 \mu\sa f=\int_{\R_+}\tau_\alpha(s)f\dd\mu(s),\qquad \mu\in M(\R_+).
\]
Finally, averaging over a neighbourhood of zero gives
\[
 \|b_\varepsilon\sa f-f\|_1
 \leq\frac1\varepsilon\int_0^\varepsilon\|\tau_\alpha(s)f-f\|_1\dd s
 \longrightarrow0\qquad(\varepsilon\downarrow0).
\]
Commutativity gives the two-sided approximate identity, and $\|b_\varepsilon\|_1=1$.

The mass identity in Theorem~\ref{measure}, applied to $f\dd m$ and $g\dd m$, gives the displayed integral formula. Associativity and commutativity are inherited from the measure algebra. The product estimate makes $C_\alpha\|\cdot\|_1$ submultiplicative, and completeness follows from equivalence with the usual $L^1$ norm. In this norm, the approximate identity $(b_\varepsilon)_{\varepsilon>0}$ is bounded by $C_\alpha$. By Theorem~\ref{measure}, the restrictions of the negative-axis characters to $L^1(\R_+)$ separate its points; they are nonzero since their values on $b_\varepsilon$ tend to one. Hence $(L^1(\R_+),\sa)$ is semisimple.

For general $\omega\geq0$, the weighted estimate of Theorem~\ref{measure} and the absolute continuity already proved give the closed ideal property and both norm bounds. Optimality follows by dilating the compactly supported nonnegative test functions from the unweighted proof towards zero: the product commutes with simultaneous dilations by homogeneity of $\nu_{t,s}^\alpha$, so that all weighted norms converge to the corresponding unweighted norms. For compactly supported $f$, the support bound on $\nu_{t,s}^\alpha$ makes the unweighted translation continuity imply weighted continuity on bounded intervals in $s$. Density of such functions and the weighted translation bound prove continuity for all $f\in L^1_\omega$. The Bochner identity for $\mu\sa f$ and the averaging proof for $b_\varepsilon$ thus hold in the weighted norm, since $\|b_\varepsilon\|_{1,\omega}\to1$. Completeness follows from the isometry $f\mapsto e^{\omega\cdot}f$ onto $L^1(\R_+)$, and the same negative-axis characters prove semisimplicity.

It remains to prove \eqref{exacttranslationnorm}. Fix $s>0$ and take $0<\varepsilon<\min\{s,1\}$. By the definition of the product,
\[
 \tau_\alpha(s)b_\varepsilon\dd m
 =\frac1\varepsilon\int_0^\varepsilon\nu_{s,u}^\alpha\dd u.
\]
For $1\leq\alpha\leq2$, the measures in the integral are positive. For $0<\alpha<1$, their positive parts are supported in $(s,s+\varepsilon)$ (apart from the endpoint of integration), whereas their negative parts are supported in $[0,s]$, by \eqref{K}. Thus in either case there is no cancellation between the positive and negative parts when averaging, and
\[
 \|\tau_\alpha(s)b_\varepsilon\|_{1,\omega}
 =\frac1\varepsilon\int_0^\varepsilon\int_{\R_+} e^{\omega r}\dd|\nu_{s,u}^\alpha|(r)\dd u.
\]
By Theorem~\ref{scalar}(i), $\nu_{s,u}^\alpha$ converges weakly to $\delta_s$ as $u\downarrow0$. If $\alpha\geq1$, this is also the limit of the total variation measures. If $0<\alpha<1$, then $|\nu_{s,u}^\alpha|=2\alpha^{-1}\delta_{s+u}-\nu_{s,u}^\alpha$ for $u>0$, so $|\nu_{s,u}^\alpha|$ converges weakly to $C_\alpha\delta_s$. In both cases the supports are contained in a common compact interval for $0<u\leq1$. Consequently the right-hand side converges to $C_\alpha e^{\omega s}$ as $\varepsilon\downarrow0$. Since $\|b_\varepsilon\|_{1,\omega}\to1$, this gives the lower bound in \eqref{exacttranslationnorm}; the upper bound was already proved. The case $s=0$ follows from $\tau_\alpha(0)=I$.
\end{proof}

The Laplace transform formula in Proposition~\ref{lapproduct} simplifies for integrable functions.
\begin{corollary}\label{lapfunctions}
Let $0<\alpha<2$, $f,g\in L^1_\omega(\R_+)$ and $\operatorname{Re}z\geq-\omega$. Putting
$\mathcal L_u(f)(z):=\int_u^\infty e^{-zt}f(t)\dd t$ for $u\geq0$, we have
\begin{align*}
 \mathcal L(f\sa g)(z)&=\frac{\mathcal L(f)(z)\mathcal L(g)(z)}{\alpha}\\
 &\quad+\int_0^\infty\!\int_0^\infty e^{zu}h_\alpha(u,v)
 \bigl[g(v)\mathcal L_u(f)(z)+f(v)\mathcal L_u(g)(z)\bigr]\dd u\dd v.
\end{align*}
\end{corollary}
\begin{proof}
Apply Proposition~\ref{lapproduct} to $\mu=f\dd m$ and $\nu=g\dd m$. The correction for atoms at zero vanishes. Changing the order of integration in the first kernel term and interchanging the roles of the variables in the second gives the stated formula. Fubini's theorem applies because $|e^{-z(t-u)}|\leq e^{\omega t}$ for $0\leq u\leq t$ and $\|h_\alpha(\cdot,v)\|_1=|1-1/\alpha|$ for $v>0$.
\end{proof}

The transform identity in Proposition~\ref{lapproduct} yields a particularly simple product formula for exponentials, which is the algebraic basis for the representation theorems below.
\begin{theorem}\label{expid}
For $\lambda,\mu>0$, $\lambda\ne\mu$, and $e_\lambda(t)=e^{-\lambda t}$,
\[
 e_\lambda\sa e_\mu=\frac{\mu^{\alpha-1}e_\lambda-\lambda^{\alpha-1}e_\mu}{\mu^\alpha-\lambda^\alpha}.
\]
On the diagonal,
\[
 (e_\lambda\sa e_\lambda)(t)
 =\frac1\alpha\left(t+\frac{\alpha-1}{\lambda}\right)e^{-\lambda t}.
\]
Consequently, the normalized exponentials $r_\lambda^{(\alpha)}:=\lambda^{1-\alpha}e_\lambda$ (written $r_\lambda$ when $\alpha$ is fixed) satisfy
\[
 r_\lambda-r_\mu=(\mu^\alpha-\lambda^\alpha)r_\lambda\sa r_\mu,
 \qquad \|r_\lambda\|_1=\lambda^{-\alpha}.
\]
For $\lambda,\mu>\omega$ these identities also hold in $L^1_\omega(\R_+)$, with
\[
 \|r_\lambda\|_{1,\omega}=\frac{\lambda^{1-\alpha}}{\lambda-\omega}.
\]
\end{theorem}
\begin{proof}
By the first identity in Proposition~\ref{lapproduct} and \eqref{triplelap},
\[
 \mathcal L(e_\lambda\sa e_\mu)(z)
 =\frac{1}{\mu^\alpha-\lambda^\alpha}
 \left(\frac{\mu^{\alpha-1}}{z+\lambda}-\frac{\lambda^{\alpha-1}}{z+\mu}\right),
 \qquad z>0.
\]
Since $\mathcal L(e_\lambda)(z)=(z+\lambda)^{-1}$, uniqueness of the Laplace transform proves the first formula. The diagonal follows from the continuity of $\lambda\mapsto e_\lambda$ in $L^1(\R_+)$, the product estimate and differentiation in $\mu$. Alternatively, Definition~\ref{defmeasureproduct} and the change of variables $v=t+s$ give, as an identity of measures,
\[
 (e_\lambda\sa e_\lambda)\dd m
 =\int_0^\infty e^{-\lambda v}\int_0^v\nu_{s,v-s}^\alpha\dd s\dd v.
\]
Multiplying by $\alpha$ and using \eqref{averagedmeasure} gives the density $r e^{-\lambda r}+(\alpha-1)e^{-\lambda r}/\lambda$. Thus the diagonal identity also follows directly from the integrated product measures. Rescaling the first identity gives the resolvent identity, and the norm formula follows by direct integration.
\end{proof}

The resolvent identity for the normalized exponentials allows us to identify the characters and the spectrum of the weighted Mittag-Leffler convolution algebra.
\begin{theorem}\label{characters}
The character space of $(L^1_\omega(\R_+),\sa)$ is homeomorphic to $\Sigma_{\alpha,\omega}$, with characters
\[
 \varphi_z(f)=\mathcal E_\alpha(f)(z)=\int_0^\infty f(t)E_\alpha(zt^\alpha)\dd t.
\]
For $z\in\Sigma_{\alpha,\omega}$ and $\lambda>\omega$, $\varphi_z(r_\lambda)=(\lambda^\alpha-z)^{-1}$. In the unitization,
\[
 \sigma(f)=\{0\}\cup\{\varphi_z(f):z\in\Sigma_{\alpha,\omega}\}.
\]
\end{theorem}
\begin{proof}
The exponentials $e_\lambda$, $\lambda>\omega$, span a dense subspace of $L^1_\omega$: an annihilator in its dual, represented by a function $F$ with $e^{-\omega t}F(t)$ essentially bounded, vanishes by uniqueness of the Laplace transform. For a nonzero character $\varphi$, density implies $\varphi(r_\mu)\ne0$ for some $\mu>\omega$. The resolvent identity of Theorem~\ref{expid} then implies $\varphi(r_\lambda)\ne0$ for every $\lambda>\omega$ and
\[
 \frac{1}{\varphi(r_\lambda)}-\frac{1}{\varphi(r_\mu)}=\lambda^\alpha-\mu^\alpha.
\]
Thus $\varphi(r_\lambda)=(\lambda^\alpha-z)^{-1}$ with $z:=\mu^\alpha-1/\varphi(r_\mu)$. Representing the dual functional $\varphi$ by a measurable function and using uniqueness of the Laplace transform for sufficiently large $\lambda$ identifies that function almost everywhere with $E_\alpha(zt^\alpha)$. Continuity of this function then gives the required weighted boundedness condition, equivalent to $z\in\Sigma_{\alpha,\omega}$. Conversely, Theorem~\ref{measure} gives the multiplicative functional $\varphi_z$, nonzero since $\varphi_z(b_\varepsilon)\to1$. Since $C_\alpha\|\cdot\|_{1,\omega}$ is submultiplicative, the characters satisfy $\|\varphi_z\|\leq C_\alpha$ in the original weighted norm. This uniform bound, density of the exponentials, and the inverse formula $z=\lambda^\alpha-1/\varphi_z(r_\lambda)$ prove the homeomorphism. The spectral formula follows from the character formula for the unitization.
\end{proof}
For example, $\Sigma_{1,\omega}=\{z:\operatorname{Re}z\leq\omega\}$, while for $\omega>0$, $\Sigma_{2,\omega}=\{z:\operatorname{Re}z\leq\omega^2-(\operatorname{Im}z)^2/(4\omega^2)\}$. At $\omega=0$, $\Sigma_{2,0}=(-\infty,0]$. The characters $\varphi_z$ extend to $M_\omega$ by the measure transform. These are precisely the characters whose restriction to $L^1_\omega$ is nonzero, by the ideal property; the remaining characters factor through $M_\omega/L^1_\omega$.

\begin{proposition}\label{measurequotient}
Write $\mathcal Q_{\alpha,\omega}=(M_\omega(\R_+),\sa)/L^1_\omega(\R_+)$. For $0<\alpha<2$, the map
\[
 [\mu]\longmapsto[\mu(\{0\})\delta_0+\alpha^{-1}(\mu-\mu(\{0\})\delta_0)]
\]
is a unital Banach algebra isomorphism from $\mathcal Q_{\alpha,\omega}$ onto the usual convolution quotient $\mathcal Q_{1,\omega}$. The latter is isometrically isomorphic (in the original quotient norms) to $\mathcal Q_{1,0}$ via multiplication by $e^{\omega t}$. For $\alpha=2$, $\mathcal Q_{2,\omega}$ is isomorphic to the quotient of the even weighted measure algebra on $\R$ by its even weighted $L^1$ ideal, with weight $e^{\omega|t|}$.
Consequently, for every $0<\alpha\leq2$ and $\mu\in M_\omega(\R_+)$,
\[
 \sigma_{M_\omega,\alpha}(\mu)
 =\{\mathcal E_\alpha(\mu)(z):z\in\Sigma_{\alpha,\omega}\}
 \cup\sigma_{\mathcal Q_{\alpha,\omega}}([\mu]).
\]
\end{proposition}
\begin{proof}
For $0<\alpha<2$, write $\mu=c\delta_0+\mu_0$ and $\nu=d\delta_0+\nu_0$ with $\mu_0(\{0\})=\nu_0(\{0\})=0$. Formula \eqref{K} and weighted Fubini give
\[
 [\mu\sa\nu]=[cd\delta_0+c\nu_0+d\mu_0+\alpha^{-1}\mu_0\ast\nu_0].
\]
Indeed, the difference between $\mu_0\sa\nu_0$ and $\alpha^{-1}\mu_0\ast\nu_0$ is absolutely continuous, with finite weighted variation. Scaling the part with no atom at zero by $\alpha^{-1}$ therefore gives the stated multiplicative map, with bounded inverse obtained by scaling by $\alpha$. Multiplication by $e^{\omega t}$ intertwines usual convolution on the half-line with the unweighted product and maps the weighted $L^1$ ideal isometrically onto the unweighted one. For $\alpha=2$, the map
\[
 \mu\longmapsto\frac12\int_{\R_+}(\delta_t+\delta_{-t})\dd\mu(t)
\]
identifies the weighted cosine measure algebra isometrically with the even weighted convolution algebra on $\R$ and identifies their absolutely continuous ideals. Finally, each character on $M_\omega$ either restricts to a nonzero character of $L^1_\omega$ (with unique extension by the ideal property) or factors through the quotient. The spectral formula follows by taking their ranges.
\end{proof}
For $0<\alpha<2$, the quotient description gives, in particular, the character $\mu\mapsto\mu(\{0\})$, and the characters
\[
 \mu\longmapsto\mu(\{0\})+\alpha^{-1}\sum_{t>0} e^{zt}\mu(\{t\}),
 \qquad \operatorname{Re}z\leq\omega,
\]
all vanishing on $L^1_\omega$. The latter arise from the multiplicativity of the atomic-part projection for usual convolution. We do not claim that these exhaust the quotient characters; an explicit parametrization of the usual-convolution quotient character space remains a separate question. For $f\in L^1_\omega$ the quotient contributes only zero, so the spectrum in the measure algebra agrees with the spectrum in the unitization of $L^1_\omega$.

For example, for $0<\alpha<2$ and $t>0$, the quotient spectrum of $[\delta_t]$ is the closed disk of radius $\alpha^{-1}e^{\omega t}$. Indeed, the corresponding usual-convolution quotient element is $\alpha^{-1}[\delta_t]$, with norm at most $\alpha^{-1}e^{\omega t}$ in the usual-convolution quotient, while the atomic characters displayed above attain every nonzero point of this disk and the character given by the atom at zero attains zero. Consequently,
\[
 \sigma_{M_\omega,\alpha}(\delta_t)=
 \{E_\alpha(zt^\alpha):z\in\Sigma_{\alpha,\omega}\}
 \cup\{u\in\C:|u|\leq\alpha^{-1}e^{\omega t}\}.
\]
For $\alpha=2$, the even-measure identification gives the spectrum of $\delta_t$ as the image of the annulus $e^{-\omega t}\leq|u|\leq e^{\omega t}$ under $u\mapsto(u+u^{-1})/2$. Indeed, in the full weighted measure algebra on $\R$, $\delta_t$ and its inverse $\delta_{-t}$ have norm $e^{\omega t}$, and the exponential characters attain the whole annulus. Invertibility of an even element in the full algebra implies that its inverse is even, giving equality of spectra in the even subalgebra. At $\omega=0$ the resulting spectrum is $[-1,1]$.

By Theorem~\ref{ideal}, convolution with a measure in $M_\omega(\R_+)$ defines a bounded multiplier on $L^1_\omega(\R_+)$.
\begin{theorem}\label{multipliers}
The multiplier algebra of $(L^1_\omega(\R_+),\sa)$ is isomorphic to $(M_\omega(\R_+),\sa)$ via $\mu\mapsto T_\mu$, where $T_\mu f=\mu\sa f$. In the original weighted norms, $\|\mu\|_\omega\leq\|T_\mu\|\leq C_\alpha\|\mu\|_\omega$, with isometry for $1\leq\alpha\leq2$.
\end{theorem}
\begin{proof}
The upper bound and multiplicativity follow from the product estimate and associativity; we prove surjectivity and injectivity below. For any bounded multiplier $T$, the measures $e^{\omega\cdot}(Tb_\varepsilon)\dd m$ are uniformly bounded as $\varepsilon\downarrow0$ and have a weak-star convergent subnet, with limit $e^{\omega\cdot}\mu$ for some $\mu\in M_\omega$. For $f\in L^1_\omega$ and $\phi\in C_c(\R_+)$ the function
\[
 s\mapsto e^{-\omega s}\int_{\R_+}\phi(r)(\tau_\alpha(s)f)(r)\dd r
\]
is continuous and vanishes at infinity. For $\omega>0$ this follows from the unweighted translation bound; for $\omega=0$ it follows by approximation by compactly supported $f$ and \eqref{tau} (the mass of $h_\alpha(u,s)$ on bounded $u$-intervals tends to zero, and $h_\alpha(s-r,v)$ tends uniformly to zero for bounded $r,v$ as $s\to\infty$). The cosine case follows from its translation formula. Hence $(Tb_\varepsilon)\sa f\to\mu\sa f$ against compactly supported continuous tests along the subnet. But $(Tb_\varepsilon)\sa f=T(b_\varepsilon\sa f)\to Tf$ in weighted norm, so $T=T_\mu$. By weak continuity of the product measures, $\mu\sa b_\varepsilon\to\mu$ against compactly supported continuous tests. The weighted variation norm is lower semicontinuous for this convergence, giving $\|\mu\|_\omega\leq\|T_\mu\|$ since $\|b_\varepsilon\|_{1,\omega}\to1$. This gives uniqueness and the lower bound. If $0<\alpha<1$, the upper constant is sharp, by the sharp bilinear product estimate in Theorem~\ref{ideal}.
\end{proof}

\section[Norm continuity and subordination in Mittag-Leffler convolution algebras]{Norm continuity and subordination in\\ Mittag-Leffler convolution algebras}\label{sec:subordination}
Having established the Banach algebra structure for each fixed order, we now examine the dependence of the fractional convolution product on the order itself. The following result distinguishes continuity for each fixed pair of functions from continuity in bilinear operator norm, and gives the exact distances to the two classical products. We then relate the algebras of different orders by subordination homomorphisms.

\begin{theorem}\label{ordercontinuity}
For $0<\alpha\leq2$, let $\mathfrak B_\alpha(f,g)=f\sa g$ denote the bounded bilinear map from $L^1_\omega(\R_+)\times L^1_\omega(\R_+)$ to $L^1_\omega(\R_+)$. Then:
\begin{enumerate}
\item[(i)] For every $f,g\in L^1_\omega(\R_+)$, the map $\alpha\mapsto \mathfrak B_\alpha(f,g)$ is continuous in the weighted norm on $(0,2]$.
\item[(ii)] In the original weighted bilinear operator norm,
\[
 \|\mathfrak B_\alpha-\mathfrak B_1\|=2|1-1/\alpha|,\quad 0<\alpha\leq2,\qquad
 \|\mathfrak B_\alpha-\mathfrak B_2\|=C_\alpha,\quad 0<\alpha<2.
\]
\end{enumerate}
In particular, $\mathfrak B_\alpha\to \mathfrak B_1$ in bilinear operator norm as $\alpha\to1$, whereas $\mathfrak B_\alpha\to \mathfrak B_2$ as $\alpha\uparrow2$ for each fixed pair of functions but not in bilinear operator norm.
\end{theorem}
\begin{proof}
(i) For $0<\alpha<2$, set
\[
 B(f,g)(r,x):=\int_0^\infty [f(r+xv)g(v)+g(r+xv)f(v)]\dd v.
\]
Scaling gives $(f\sa g)(r)=\alpha^{-1}(f\ast g)(r)+\int_0^\infty h_\alpha(x)B(f,g)(r,x)\dd x$. The map $x\mapsto B(f,g)(\cdot,x)$ is norm continuous in $L^1_\omega$ by continuity of left translations and dominated convergence, and is bounded by $2\|f\|_{1,\omega}\|g\|_{1,\omega}$ since the weight is increasing. On compact subintervals of $(0,2)$ the functions $|h_\alpha|$ are dominated by an integrable function, as follows from the powers at zero and infinity and the local lower bound for the denominator. This proves continuity on the open interval. As $\alpha\uparrow2$, Proposition~\ref{hlimits} gives concentration of the positive measures $h_\alpha(x)\dd x$ at $1$ with mass tending to $1/2$. Norm continuity and boundedness of $B(f,g)(\cdot,x)$ give convergence of the Bochner integral to $B(f,g)(\cdot,1)/2$, yielding the cosine convolution.

(ii) For $t,s>0$, the explicit measures give
\[
 \|\nu_{t,s}^\alpha-\nu_{t,s}^1\|=2|1-1/\alpha|,\quad 0<\alpha\leq2,
 \qquad
 \|\nu_{t,s}^\alpha-\nu_{t,s}^2\|=C_\alpha,\quad 0<\alpha<2.
\]
Indeed, for the first identity the coefficient of the atom at $t+s$ differs by $1/\alpha-1$ and the remaining part has variation $|1-1/\alpha|$. For the second, the coefficient of the atom at $t+s$ differs by $1/\alpha-1/2$, the continuous remainder has variation $|1-1/\alpha|$, and the atom at $|t-s|$ in the cosine product has coefficient $-1/2$. The endpoint formulas give the first identity also at $\alpha=2$.

Integrating the variation estimates against $|f(t)g(s)|$ and using the support in $[0,t+s]$ gives the upper bounds in weighted norm. For the lower bounds, take nonnegative, compactly supported functions of unit mass concentrating at distinct positive $t,s$. By weak continuity of the product measures, their convolution differences converge weakly to the corresponding differences of point-mass convolutions. Lower semicontinuity of the total variation norm gives the unweighted lower bounds. Dilating each fixed pair of these test functions simultaneously towards zero, as in Theorem~\ref{ideal}, makes the weighted norm ratios converge to the unweighted ones. Thus both constants are sharp for every $\omega\geq0$. The last assertion follows since $C_\alpha=1$ for $1\leq\alpha\leq2$.
\end{proof}

Let $0<\alpha<\gamma\leq2$ and $\theta=\alpha/\gamma$. The scalar subordination formula uses the Wright kernel (see \cite[Theorem 3 and Theorem 8]{AM}), which is nonnegative:
\[
 p_\theta(t,s)=t^{-\theta}W_{-\theta,1-\theta}(-st^{-\theta}),\qquad
 W_{a,b}(z)=\sum_{n=0}^\infty\frac{z^n}{n!\Gamma(an+b)},\quad a>-1.
\]
For $t>0$, $p_\theta(t,\cdot)$ has integral one on $\R_+$, and
\begin{equation}\label{subLap}
 \int_0^\infty e^{-\lambda t}p_\theta(t,s)\dd t
 =\lambda^{\theta-1}e^{-s\lambda^\theta},\qquad s,\lambda>0.
\end{equation}
The normalization also follows from Tonelli's theorem, uniqueness of the Laplace transform and the scaling $p_\theta(t,s)=t^{-\theta}p_\theta(1,st^{-\theta})$.
Put $P_\theta(t,\dd s)=p_\theta(t,s)\dd s$ for $t>0$ and $P_\theta(0,\cdot)=\delta_0$.

\begin{theorem}\label{subAlg}
Let $0<\alpha<\gamma\leq2$ and $\theta=\alpha/\gamma$. The scalar subordination formula holds for all $t\geq0$ and $z\in\C$:
\begin{equation}\label{subScalar}
 E_\alpha(zt^\alpha)=\int_{\R_+} E_\gamma(zs^\gamma)P_\theta(t,\dd s).
\end{equation}
The integral converges absolutely. The map
\[
 P_{\alpha}^{\gamma}:(M(\R_+),\sa)\longrightarrow(M(\R_+),\ast_\gamma),
 \qquad (P_{\alpha}^{\gamma}\mu)(B)=\int_{\R_+}P_\theta(t,B)\dd\mu(t),
\]
where $B$ is a Borel subset of $\R_+$, is a positive, unital, mass-preserving, contractive and injective algebra homomorphism. In particular,
\[
 P_{\alpha}^{\gamma}(\mu\sa\nu)
 =(P_{\alpha}^{\gamma}\mu)\ast_\gamma(P_{\alpha}^{\gamma}\nu),
 \qquad \mu,\nu\in M(\R_+).
\]
Its restriction
\[
 P_{\alpha}^{\gamma}:(L^1(\R_+),\sa)\longrightarrow(L^1(\R_+),\ast_\gamma),
 \qquad (P_{\alpha}^{\gamma}f)(s)=\int_0^\infty p_\theta(t,s)f(t)\dd t
\]
is a positive, mass-preserving, injective algebra homomorphism of norm one in the original $L^1$ norms, with dense, proper range. Moreover, for $z\in\Sigma_\gamma$,
\begin{equation}\label{subchar}
 \mathcal E_\gamma(P_{\alpha}^{\gamma}\mu)(z)
 =\mathcal E_\alpha(\mu)(z),\qquad \mu\in M(\R_+).
\end{equation}
\end{theorem}
\begin{proof}
For $q\geq0$ and $\lambda>0$, the scaling of $p_\theta$ and Tonelli's theorem applied to \eqref{subLap} yield
\begin{align*}
 \int_0^\infty e^{-\lambda t}\int_0^\infty s^q p_\theta(t,s)\dd s\dd t
 &=\frac{\Gamma(\theta q+1)}{\lambda^{\theta q+1}}
   \int_0^\infty u^q p_\theta(1,u)\dd u\\
 &=\lambda^{\theta-1}\int_0^\infty s^q e^{-s\lambda^\theta}\dd s
 =\frac{\Gamma(q+1)}{\lambda^{\theta q+1}}.
\end{align*}
Consequently, for $t>0$,
\[
 \int_0^\infty s^q p_\theta(t,s)\dd s
 =\frac{\Gamma(q+1)}{\Gamma(\theta q+1)}t^{\theta q}.
\]
In particular, for $q=\gamma n$, $n\geq0$, we have $\theta q=\alpha n$. The Mittag-Leffler series has an integrable majorant, since
\[
 \int_0^\infty\sum_{n=0}^\infty
 \frac{|z|^n s^{\gamma n}}{\Gamma(\gamma n+1)}p_\theta(t,s)\dd s
 =\sum_{n=0}^\infty\frac{|z|^n t^{\alpha n}}{\Gamma(\alpha n+1)}
 =E_\alpha(|z|t^\alpha).
\]
Termwise integration therefore gives \eqref{subScalar} for all $z\in\C$ when $t>0$. At zero the formula follows from $P_\theta(0,\cdot)=\delta_0$.

Since $P_\theta$ is a probability kernel, we obtain positivity, mass preservation and contractivity of $P_{\alpha}^{\gamma}$ on measures, and $P_{\alpha}^{\gamma}\delta_0=\delta_0$. For $z\in\Sigma_\gamma\subset\Sigma_\alpha$, the corresponding Mittag-Leffler functions are bounded, so Fubini's theorem and \eqref{subScalar} give \eqref{subchar}. In particular, by Theorem~\ref{measure}, for $a>0$,
\begin{align*}
 \mathcal E_\gamma(P_{\alpha}^{\gamma}(\mu\sa\nu))(-a)
 &=\mathcal E_\alpha(\mu)(-a)\mathcal E_\alpha(\nu)(-a)\\
 &=\mathcal E_\gamma((P_{\alpha}^{\gamma}\mu)\ast_\gamma
 (P_{\alpha}^{\gamma}\nu))(-a).
\end{align*}
Injectivity of the Mittag-Leffler transform on the negative real axis proves multiplicativity; applying injectivity at order $\alpha$ to \eqref{subchar} proves that $P_{\alpha}^{\gamma}$ is injective.

For $f\in L^1(\R_+)$, the measure $P_{\alpha}^{\gamma}(f\dd m)$ is absolutely continuous, with the density in the statement, by Fubini's theorem. Its restriction to $L^1(\R_+)$ has norm one by contractivity and mass preservation on nonnegative functions. By \eqref{subLap},
\[
 P_{\alpha}^{\gamma}e_\lambda=\lambda^{\theta-1}e_{\lambda^\theta},
 \qquad
 P_{\alpha}^{\gamma}r_\lambda^{(\alpha)}=r_{\lambda^\theta}^{(\gamma)},
 \qquad \lambda>0,
\]
Thus the image contains all exponentials and is dense in $L^1(\R_+)$. On the character spaces of Theorem~\ref{characters}, identity \eqref{subchar} reads
\[
 \varphi_z^{(\gamma)}(P_{\alpha}^{\gamma}f)=\varphi_z^{(\alpha)}(f),
 \qquad z\in\Sigma_\gamma.
\]
If the homomorphism were surjective, it would be an algebra isomorphism by the open mapping theorem and would induce a bijection between the character spaces. However, the displayed identity identifies the induced map with the proper inclusion $\Sigma_\gamma\subsetneq\Sigma_\alpha$. Thus the range is proper and, being dense, is not closed.
\end{proof}

In particular, applying the homomorphism $P_\alpha^\gamma$ to the product of two point masses gives
\[
 P_\alpha^\gamma\nu_{t,s}^\alpha
 =P_\theta(t,\cdot)\ast_\gamma P_\theta(s,\cdot),\qquad t,s\geq0.
\]
For $0<\alpha<1$, taking $\gamma=1$ gives the following identity in $L^1(\R_+)$ for $t,s>0$:
\[
 (p_\alpha(t,\cdot)\ast p_\alpha(s,\cdot))(u)
 =\int_{(0,t+s]}p_\alpha(r,u)\dd\nu_{t,s}^\alpha(r),
 \qquad \text{a.e. }u>0.
\]
This is an explicit product formula for the Wright densities in their usual convolution variable. Moreover, applying $P_\alpha^1$ to the measure identity of Lemma~\ref{penglimeasure}, using Fubini's theorem and the preceding formula, and dividing by $\Gamma(1-\alpha)$, recovers the $L^1(\R_+)$ formulation of the integral identity of \cite[Proposition 7(i), with $\beta=1$]{AM}.
 
\begin{theorem}\label{weightedsubordination}
Let $0<\alpha<\gamma\leq2$, $\theta=\alpha/\gamma$, and $\omega,\kappa\geq0$. The kernel in Theorem~\ref{subAlg} defines bounded maps
\[
 P_\alpha^\gamma:M_\omega(\R_+)\longrightarrow M_\kappa(\R_+),\qquad
 P_\alpha^\gamma:L^1_\omega(\R_+)\longrightarrow L^1_\kappa(\R_+)
\]
if and only if $\kappa^{1/\theta}\leq\omega$. In this case they are positive, mass-preserving and injective algebra homomorphisms of the corresponding orders, the first is unital, and the second has dense proper range. Their common norm in the original weighted norms is
\[
 N_\theta(\omega,\kappa):=\sup_{t\geq0}e^{-\omega t}E_\theta(\kappa t^\theta)\leq\theta^{-1}.
\]
If $\kappa=0$, this norm is one. If $\kappa=\omega^\theta>0$, it is $\theta^{-1}$. Moreover, for $z\in\Sigma_{\gamma,\kappa}$,
\[
 \mathcal E_\gamma(P_\alpha^\gamma\mu)(z)=\mathcal E_\alpha(\mu)(z),
 \qquad \mu\in M_\omega(\R_+).
\]
\end{theorem}
\begin{proof}
The moment formula in the proof of Theorem~\ref{subAlg} gives, by monotone convergence,
\[
 \int_{\R_+} e^{\kappa s}P_\theta(t,\dd s)=E_\theta(\kappa t^\theta).
\]
For $\kappa>0$, Lemma~\ref{stieltjes} and $h_\theta<0$ show that this quantity is bounded by $\theta^{-1}e^{\kappa^{1/\theta}t}$ and is asymptotic to it as $t\to\infty$. For $\kappa=0$ it equals one. Positivity and Tonelli's theorem give the upper norm bound $N_\theta(\omega,\kappa)$, and equality follows by testing weighted Dirac masses for the measure map and nonnegative functions concentrating at a prescribed $t$ for the function map. In particular, if $\kappa^{1/\theta}>\omega$, these tests rule out boundedness. The two stated endpoint norm values follow from the same estimates and the asymptotics.

Under the stated weight condition, the algebraic properties are inherited from Theorem~\ref{subAlg}. To verify the character formula, note that $\Sigma_{\gamma,\kappa}\subseteq\Sigma_{\alpha,\omega}$: if $|\arg z|<\alpha\pi/2$, then $z^{1/\gamma}=(z^{1/\alpha})^\theta$, and for $w$ in the right half-plane, $\operatorname{Re}(w^\theta)\geq(\operatorname{Re}w)^\theta$. The latter follows from $\cos(\theta\eta)\geq(\cos\eta)^\theta$ for $|\eta|<\pi/2$, by concavity of $\log\cos$. Thus the weighted character bounds and the exponential moment formula justify Fubini in \eqref{subScalar}. The images of $e_\lambda$ for $\lambda>\omega$ contain, up to scalar multiples, all exponentials with parameter greater than $\omega^\theta$, which are dense in $L^1_\kappa$ by uniqueness of the Laplace transform. The inclusion of the character spaces is strict, as can be seen by taking large $z$ with $\alpha\pi/2<|\arg z|<\gamma\pi/2$. Therefore the bounded injective homomorphism on functions cannot be surjective, by the open mapping theorem and the induced map on character spaces.
\end{proof}
Since $P_\theta(t,\cdot)$ is absolutely continuous for $t>0$, $P_\alpha^\gamma\mu-\mu(\{0\})\delta_0$ belongs to $L^1_\kappa$. Proposition~\ref{measurequotient} thus gives the spectral formula
\[
 \sigma_{M_\kappa,\gamma}(P_\alpha^\gamma\mu)
 =\{\mu(\{0\})\}\cup\{\mathcal E_\alpha(\mu)(z):z\in\Sigma_{\gamma,\kappa}\}.
\]
The quotient contributes exactly the first singleton to the spectrum, even though the full quotient spectrum is not explicitly parametrized.

For $0<\alpha<\gamma<\eta\leq2$, the composition law
\[
 P_{\gamma}^{\eta}P_{\alpha}^{\gamma}=P_{\alpha}^{\eta}
\]
holds on the exponentials and hence, by density, on the full spaces; on measures it follows from \eqref{subchar} and Theorem~\ref{measure}. Thus subordination gives a compatible family of algebra embeddings with dense range on the weighted function spaces, using the successive weights $\omega$, $\omega^{\alpha/\gamma}$ and $\omega^{\alpha/\eta}$. In particular, the spectrum of $P_{\alpha}^{\gamma}f$ in the unitization is contained in that of $f$.

\section{Algebra homomorphisms defined by \texorpdfstring{$\alpha$}{alpha}-resolvent families}\label{sec:representations}
An $\alpha$-resolvent family generated by a closed densely defined operator $A$ (see \cite[Definition 2.3 and equation (2.3)]{Baz}) is a strongly continuous family $S_\alpha$ with $S_\alpha(0)=I$, such that $S_\alpha(t)$ commutes with $A$ on $D(A)$ and satisfies
\[
 S_\alpha(t)x=x+(g_\alpha\ast S_\alpha)(t)Ax,\qquad x\in D(A),\quad t\geq0.
\]

The following theorem establishes a product formula for $\alpha$-resolvent families in terms of the measures $\nu_{t,s}^\alpha$ constructed in Section~\ref{fractionalproduct}. It also identifies the functional equation in \cite[equation (3.32)]{LP} as an equivalent condition.

\begin{theorem}\label{operator}
Let $0<\alpha\leq2$, let $X$ be a Banach space and let $S_\alpha:\R_+\to\B(X)$ be strongly continuous with $S_\alpha(0)=I$. The following assertions are equivalent:
\begin{enumerate}
\item[(i)] $S_\alpha$ is an $\alpha$-resolvent family generated by a closed densely defined operator.
\item[(ii)] For all $t,s\geq0$, $S_\alpha$ satisfies the functional equation
\begin{equation}\label{LPidentity}
 S_\alpha(s)(g_\alpha\ast S_\alpha)(t)-(g_\alpha\ast S_\alpha)(s)S_\alpha(t)=(g_\alpha\ast S_\alpha)(t)-(g_\alpha\ast S_\alpha)(s).
\end{equation}
\item[(iii)] For all $t,s\geq0$,
\begin{equation}\label{functional}
 S_\alpha(t)S_\alpha(s)=\int_{[0,t+s]} S_\alpha(r)\dd \nu_{t,s}^{\alpha}(r).
\end{equation}
\end{enumerate}
\end{theorem}

\begin{proof}
Put $B(t)=(g_\alpha\ast S_\alpha)(t)$.

(i)$\Rightarrow$(ii): For $x\in D(A)$, closedness of $A$ and the commutation on $D(A)$ give $B(t)x\in D(A)$ and $AB(t)x=B(t)Ax$, by integration in the graph norm. Applying the resolvent equation first to $B(t)x$ and then to $x$ gives
\[
 S_\alpha(s)B(t)x-B(t)x=B(s)B(t)Ax=B(s)(S_\alpha(t)-I)x.
\]
Density of $D(A)$ gives \eqref{LPidentity} on $X$.

(ii)$\Rightarrow$(iii): Put $D(t,s)=S_\alpha(s)S_\alpha(t)-U_{S_\alpha}(t,s)$, with the integral defining $U_{S_\alpha}$ understood on vectors. By local uniform boundedness of $S_\alpha$, the operator product is jointly strongly continuous. The integral term is strongly continuous by Theorem~\ref{scalar}(i), approximating $S_\alpha(\cdot)x$ uniformly on compact intervals by finite sums of scalar functions times fixed vectors. By \eqref{LPidentity} and Lemma~\ref{fractionalbalance},
\[
 (J_t^\alpha-J_s^\alpha)D(t,s)=0.
\]
Fix $x\in X$ and, for $m\geq0$, set
\[
 d_m(v)=\int_0^v t^m D(t,v-t)x\dd t,\qquad v\geq0.
\]
Multiply the preceding identity by $t^m$ and integrate along $t+s=v$. In the $J_t^\alpha$ term, set $a=t-u$ and expand $t^m=(u+a)^m$, where $u$ is the integration variable of $J_t^\alpha$. In the $J_s^\alpha$ term, set $a=v-t-u$, with $u$ the integration variable of $J_s^\alpha$, to obtain $(g_\alpha\ast d_m)(v)$. Fubini's theorem and the binomial formula yield
\[
 \sum_{j=0}^{m-1}\binom mj
 \big((\cdot)^{m-j}g_\alpha\big)\ast d_j=0,\qquad m\geq1,
\]
since the terms with $j=m$ cancel. Inductively, $d_0=\cdots=d_{m-2}=0$ gives $m\alpha g_{\alpha+1}\ast d_{m-1}=0$, hence $d_{m-1}=0$ by injectivity of fractional integration (convolve with $g_{N-\alpha-1}$ and differentiate $N$ times, for an integer $N>\alpha+1$). The case $m=1$ starts the induction. For fixed $v>0$, apply arbitrary functionals in $X'$ to the continuous function $t\mapsto D(t,v-t)x$. Since all polynomial moments vanish and polynomials are dense in $C([0,v])$, this function is identically zero. The case $v=0$ follows by continuity. Thus $D=0$, and symmetry of the measures gives \eqref{functional}.

(iii)$\Rightarrow$(i): By symmetry, the operators $S_\alpha(t)$ commute. Applying \eqref{balanceidentity} to \eqref{functional} yields
\[
 (S_\alpha(s)-I)B(t)=(S_\alpha(t)-I)B(s),\qquad t,s\geq0.
\]
Define an operator $A$ by its graph
\[
 \operatorname{Graph}(A)=\{(x,y)\in X\times X:S_\alpha(t)x-x=B(t)y\text{ for all }t\geq0\}.
\]
Since $B(h)x/g_{\alpha+1}(h)\to x$ as $h\downarrow0$, this closed linear subspace is the graph of a single-valued operator. The preceding identity gives $B(t)x\in D(A)$ and $AB(t)x=(S_\alpha(t)-I)x$ for every $x\in X$. Since $B(h)x/g_{\alpha+1}(h)\to x$ and $B(h)x\in D(A)$, the domain is dense. If $(x,y)$ lies in the graph, commutativity of the family and of $S_\alpha(s)$ with $B(t)$ implies that $(S_\alpha(s)x,S_\alpha(s)y)$ also lies in the graph. Hence $S_\alpha(s)$ commutes with $A$ on $D(A)$. The defining graph identity is precisely the resolvent equation, proving (i). Using the moment proof of Lemma~\ref{fractionalbalance}, the proof does not require Laplace transforms.
\end{proof}

\begin{remark}\label{intrinsicgenerator}
Theorem~\ref{operator}(iii) provides an intrinsic characterization of $\alpha$-resolvent families, without prescribing a generator in advance, in analogy with the semigroup and cosine functional equations. The generator is uniquely determined by the family itself and can be recovered at the origin:
\[
 D(A)=\left\{x\in X:\lim_{t\downarrow0}\frac{S_\alpha(t)x-x}{t^\alpha}
 \text{ exists in }X\right\},
\]
\[
 Ax=\Gamma(\alpha+1)\lim_{t\downarrow0}\frac{S_\alpha(t)x-x}{t^\alpha},
 \qquad x\in D(A).
\]
As in the proof, $B(t)x/g_{\alpha+1}(t)\to x$ for every $x\in X$ by strong continuity. For any generator in (i), the Volterra equation, density of its domain and closedness give $B(t)x\in D(A)$ and $AB(t)x=S_\alpha(t)x-x$ for every $x\in X$. For $x\in D(A)$, the Volterra equation yields $(S_\alpha(t)x-x)/g_{\alpha+1}(t)=B(t)Ax/g_{\alpha+1}(t)\to Ax$. Conversely, existence of this limit and closedness of $A$ imply $x\in D(A)$ with $Ax$ equal to the limit. Since $g_{\alpha+1}(t)=t^\alpha/\Gamma(\alpha+1)$, the stated formulas follow. They agree with the general generator formula for $(a,k)$-regularized resolvent families in \cite{LP}, and recover the usual infinitesimal generators of semigroups and cosine families at $\alpha=1$ and $\alpha=2$, respectively.

Commutativity of the family follows from Theorem~\ref{operator}(iii) and the symmetry of $\nu_{t,s}^\alpha$. Thus it need not be imposed as a separate hypothesis in that theorem. The functional equation \eqref{LPidentity} is the specialization $a=g_\alpha$, $k=1$ of the equation studied in \cite{LP}; the measure product formula provides an equivalent and explicit expression for the operator product.
\end{remark}

For $1<\alpha<2$, the product formula \eqref{functional} also yields the fractional cosine equation \cite[equation (3.1)]{MPJ}: apply \eqref{MPJbalance} on each vector with $\varphi(r)=S_\alpha(r)x$, so that $H(r)=(g_1\ast S_\alpha)(r)x$ and $U_\varphi(u,v)=S_\alpha(u)S_\alpha(v)x$. Multiplication by $\Gamma(2-\alpha)$ gives that equation. Conversely, by \cite[Proposition 4.2]{MPJ}, a strongly continuous family with $S_\alpha(0)=I$ satisfying the fractional cosine equation is an $\alpha$-resolvent family, and hence satisfies \eqref{functional} by Theorem~\ref{operator}. Thus the two-variable integral equation of \cite{MPJ}, the regularized-resolvent functional equation \eqref{LPidentity}, and the measure product formula \eqref{functional} are equivalent for $1<\alpha<2$, without any a priori growth or commutativity assumption. The fractional cosine equation also arises as a special case of the general integral functional equation in \cite[Theorem 6.8 and Example 6.9]{ALM}. Unlike the integral equation with kernel $g_{2-\alpha}$, the measure product formula is also defined at $\alpha=2$, where it becomes the classical cosine equation.

The following corollary answers affirmatively the question raised in the concluding paragraph of \cite{MCL} and in \cite[Section 3.4]{Lizama19} concerning exponential boundedness of $(\alpha,\beta)$-resolvent families in the case $\beta=1$ and $0<\alpha\leq2$. It also recovers the characterization in \cite[Theorem 3.3]{MCL} without an a priori commutativity assumption.

\begin{corollary}\label{expboundedfamily}
Let $0<\alpha\leq2$ and let $X\ne\{0\}$ be a Banach space.
\begin{enumerate}
\item[(i)] Every $\alpha$-resolvent family $S_\alpha$ is exponentially bounded. More precisely,
\[
 \|S_\alpha(t)\|\leq M e^{\omega t},\qquad t\geq0,
\]
where $M=\sup_{0\leq t\leq1}\|S_\alpha(t)\|$ and $\omega=\log(\alpha M+|\alpha-1|)$. If $A$ is its generator, then
\begin{equation}\label{lap}
 \mathcal L(S_\alpha)(\lambda)=\int_0^\infty e^{-\lambda t}S_\alpha(t)\dd t
 =\lambda^{\alpha-1}(\lambda^\alpha-A)^{-1},\quad\lambda>\omega.
\end{equation}
The formula is valid for any nonnegative exponential growth bound $\omega$. In the bounded case one may take $\omega=0$ and $M=\sup_{t\geq0}\|S_\alpha(t)\|$.
\item[(ii)] Let $S_\alpha:\R_+\to\B(X)$ be strongly continuous and exponentially bounded, with $S_\alpha(0)=I$. The assertions of Theorem~\ref{operator} are equivalent to the following identity for all sufficiently large distinct positive $\lambda,\mu$:
\[
 \mathcal L(S_\alpha)(\lambda)\mathcal L(S_\alpha)(\mu)=\frac{\mu^{\alpha-1}\mathcal L(S_\alpha)(\lambda)-\lambda^{\alpha-1}\mathcal L(S_\alpha)(\mu)}{\mu^\alpha-\lambda^\alpha}.
\]
\item[(iii)] Every $\alpha$-resolvent family satisfies the one-parameter functional equation
\begin{equation}\label{MCLidentity}
 \alpha(S_\alpha\ast S_\alpha)(t)
 =tS_\alpha(t)+(\alpha-1)(g_1\ast S_\alpha)(t),
 \qquad t\geq0,
\end{equation}
in the strong sense, where $\ast$ denotes usual convolution of operator-valued functions. Conversely, every strongly continuous, exponentially bounded family $S_\alpha$ with $S_\alpha(0)=I$ satisfying \eqref{MCLidentity} is an $\alpha$-resolvent family. No commutativity assumption is needed.
\end{enumerate}
\end{corollary}
\begin{proof}
(i) For $t,s>0$, the measure $\alpha\nu_{t,s}^\alpha-\delta_{t+s}$ is supported in $[0,\max\{t,s\}]$ and has total variation $|\alpha-1|$, by \eqref{K}, Theorem~\ref{scalar}(i) and the endpoint formula at $\alpha=2$. Hence \eqref{functional} gives
\[
 \|S_\alpha(t+s)\|\leq\alpha\|S_\alpha(t)\|\|S_\alpha(s)\|
 +|\alpha-1|\sup_{0\leq r\leq\max\{t,s\}}\|S_\alpha(r)\|.
\]
Put $M_n=\sup_{0\leq r\leq n}\|S_\alpha(r)\|$, $n\geq1$. Since $M=M_1\geq1$, we have $\alpha M+|\alpha-1|\geq1$. Taking $t=n$ and $0<s\leq1$ in the preceding inequality and retaining the bound on $[0,n]$ gives $M_{n+1}\leq(\alpha M+|\alpha-1|)M_n$. Thus $M_n\leq M(\alpha M+|\alpha-1|)^{n-1}$. Choosing $n=\lceil t\rceil$ for $t>0$ proves the asserted estimate.

For $\lambda>\omega$, taking the Laplace transform of the resolvent equation on $D(A)$ gives
\[
 \mathcal L(S_\alpha)(\lambda)(\lambda^\alpha-A)x=\lambda^{\alpha-1}x,\qquad x\in D(A).
\]
For $x\in D(A)$ the integral defining $\mathcal L(S_\alpha)(\lambda)x$ also converges in the graph norm, by commutation with $A$ and the exponential estimate. Hence $(\lambda^\alpha-A)\mathcal L(S_\alpha)(\lambda)x=\lambda^{\alpha-1}x$. Approximating an arbitrary $x\in X$ by vectors in $D(A)$ and using closedness of $A$, we extend this identity to $X$. Together, these identities show that $\lambda^\alpha-A$ is bijective with bounded inverse, proving \eqref{lap}.

(ii) The double Laplace transform of \eqref{LPidentity}, with $\lambda$ corresponding to $t$ and $\mu$ to $s$, is
\[
 (\lambda^{-\alpha}-\mu^{-\alpha})\mathcal L(S_\alpha)(\mu)\mathcal L(S_\alpha)(\lambda)
 =\frac{\lambda^{-\alpha}\mathcal L(S_\alpha)(\lambda)}{\mu}
 -\frac{\mu^{-\alpha}\mathcal L(S_\alpha)(\mu)}{\lambda}.
\]
Multiplying by $\lambda^\alpha\mu^\alpha$ and interchanging $\lambda$ and $\mu$ gives the asserted identity. Conversely, the asserted identity gives the same double Laplace transforms. Uniqueness and strong continuity yield \eqref{LPidentity}.

(iii) Integrating \eqref{functional} along the line $s+r=t$ and applying Proposition~\ref{averagedproduct} to the vector-valued continuous function $r\mapsto S_\alpha(r)x$, $x\in X$, proves \eqref{MCLidentity}, without any growth assumption.

Conversely, suppose $S_\alpha$ is exponentially bounded and satisfies \eqref{MCLidentity}. Write $F(\lambda)=\mathcal L(S_\alpha)(\lambda)$ for real $\lambda>\omega$, with $\omega\geq0$ an exponential bound. Taking Laplace transforms gives
\[
 \alpha F(\lambda)^2=-F'(\lambda)+\frac{\alpha-1}{\lambda}F(\lambda).
\]
The derivative is in operator norm: the difference quotients of $e^{-\lambda t}$ converge to $-te^{-\lambda t}$ in $L^1_\omega$, and the strong integral against $S_\alpha$ is a bounded map from that space into $\B(X)$. Hence $P(\lambda):=\lambda^{1-\alpha}F(\lambda)$ satisfies
\[
 P'(\lambda)=-\alpha\lambda^{\alpha-1}P(\lambda)^2.
\]
Fix $\mu>\omega$ and set
\[
 D(\lambda)=P(\lambda)-P(\mu)-(\mu^\alpha-\lambda^\alpha)P(\lambda)P(\mu).
\]
Direct differentiation, without assuming that the operators commute, gives
\[
 D'(\lambda)=-\alpha\lambda^{\alpha-1}P(\lambda)D(\lambda),
 \qquad D(\mu)=0.
\]
Uniqueness for this linear differential equation in $\B(X)$ on $(\omega,\infty)$ shows that $D=0$. Thus $P(\lambda)-P(\mu)=(\mu^\alpha-\lambda^\alpha)P(\lambda)P(\mu)$, and rescaling yields the identity in part (ii). Theorem~\ref{operator} now gives the assertion, including commutativity.
\end{proof}

Equation \eqref{MCLidentity} is the functional equation of \cite[equation (3.2)]{MCL}. The preceding argument also shows that the Taylor-series proof of the pseudoresolvent identity in \cite[Proposition 3.2]{MCL} can be replaced by uniqueness for a linear differential equation. Whether exponential boundedness can be omitted from this converse for the one-parameter equation alone is not settled by the preceding argument.

The following estimates refine the exponential bound of Corollary~\ref{expboundedfamily} by using the fractional product formula and the sign of its kernel.

\begin{theorem}\label{optimalgrowth}
Let $0<\alpha\leq2$, and let $S_\alpha$ be an $\alpha$-resolvent family on a nonzero complex Banach space. Put $M=\sup_{0\leq t\leq1}\|S_\alpha(t)\|$. For $t\geq0$, the following estimates hold.
\begin{enumerate}
\item[(i)] If $0<\alpha\leq1$, let $r\geq0$ be the unique solution of $E_\alpha(r^\alpha)=M$. Then
\[
 \|S_\alpha(t)\|\leq M E_\alpha(r^\alpha t^\alpha)\leq \frac{M}{\alpha}e^{rt}.
\]
\item[(ii)] If $1<\alpha<2$, let $r=r_\alpha(M)>0$ be the unique solution of
\[
 \frac{2}{\alpha}e^r-E_\alpha(r^\alpha)=M.
\]
Then
\begin{equation}\label{growthcomparisonintermediate}
 \|S_\alpha(t)\|\leq 2M e^{rt},\qquad
 \log(\alpha M)<r<\log(\alpha M+\alpha-1).
\end{equation}
Moreover, $r_\alpha(M)\to\log M$ as $\alpha\downarrow1$ and $r_\alpha(M)\to\log(M+\sqrt{M^2+1})$ as $\alpha\uparrow2$.
\item[(iii)] If $\alpha=2$, then
\[
 \|S_2(t)\|\leq 2M e^{rt},\qquad r=\log(M+\sqrt{M^2+1}).
\]
\end{enumerate}
The exponential rates in (i) and (iii) are optimal uniformly over all $\alpha$-resolvent families with the prescribed local bound $M$: for each $M\geq1$, no smaller exponential rate is valid for all such families, even allowing a family-dependent multiplicative constant. In particular, if $0<\alpha\leq1$ and $\|S_\alpha(t)\|\leq1$ for $0\leq t\leq1$, then $\|S_\alpha(t)\|\leq1$ for every $t\geq0$.
\end{theorem}

\begin{proof}
Put $F(t)=\|S_\alpha(t)\|$. For $0<\alpha<2$, the product formula \eqref{functional} and \eqref{K} give
\begin{align*}
 F(t+1)&\leq\alpha MF(t)
 +\alpha\int_0^t |h_\alpha(u)|F(t-u)\dd u\\
 &\quad+\alpha\int_0^1 |h_\alpha(u,t)|F(1-u)\dd u,\qquad t>0.
\end{align*}

(i) Since $M\geq1$ and $E_\alpha$ is strictly increasing on $[0,\infty)$, the specified $r$ exists and is unique. For $0<\alpha\leq1$ the kernel is nonpositive. By the scalar product formula \eqref{MLproduct}, $G(t)=M E_\alpha(r^\alpha t^\alpha)$ satisfies the preceding relation with equality and with $F$ replaced by $G$. On $[0,1]$ one has $F\leq M\leq G$, so induction on unit intervals gives $F\leq G$ on $\R_+$. Lemma~\ref{stieltjes} gives the second inequality. The scalar family $E_\alpha(r^\alpha t^\alpha)$ has local bound $M$ and exponential growth rate $r$, proving optimality (also for $r=0$).

(ii) Since $h_\alpha>0$, Lemma~\ref{stieltjes} shows that the equation for $r$ is equivalent to
\[
 e^r=\alpha M+\alpha\int_0^\infty e^{-ru}h_\alpha(u)\dd u.
\]
The left side is strictly increasing and the right side is strictly decreasing; at zero the right side exceeds one. Thus $r>0$ exists uniquely, and \eqref{hmass} yields the strict bounds in \eqref{growthcomparisonintermediate}. By the same mass formula, the last integral in the estimate for $F(t+1)$, including its factor $\alpha$, is bounded by $(\alpha-1)M$. Setting $d=(\alpha-1)M/(\alpha M-1)$ and $G(t)=F(t)+d$, we obtain
\[
 G(t+1)\leq\alpha MG(t)+\alpha\int_0^t h_\alpha(u)G(t-u)\dd u.
\]
The defining equation of $r$ implies that $V(t)=(M+d)e^{rt}$ satisfies the reverse inequality. Since $G\leq V$ on $[0,1]$, induction gives $F(t)\leq(M+d)e^{rt}-d\leq 2Me^{rt}$.

The limit at $\alpha=1$ follows from the strict bounds for $r$. At $\alpha=2$, Proposition~\ref{hlimits} gives weak convergence of $h_\alpha(u)\dd u$ to $\frac12\delta_1$. The bounds for $r$ ensure that all its subsequential limits $r_*$ are positive and finite; along a convergent subsequence $e^{-r u}\to e^{-r_*u}$ uniformly in $u\geq0$. The defining equation therefore gives $e^{r_*}=2M+e^{-r_*}$, with the unique positive solution stated in (ii).

(iii) Set $q=M+\sqrt{M^2+1}$. The cosine equation gives $F(t+1)\leq 2MF(t)+F(|t-1|)$. In particular, $F\leq2M^2+M\leq 2Mq$ on $[1,2]$, and $F\leq M$ on $[0,1]$. Since $q^2=2Mq+1$, comparison with $2Mq^t$ on consecutive unit intervals proves the bound. For optimality, consider the scalar cosine family $C(t)=\cosh((r+i\pi/2)t)$, with $\sinh r=M$. For $0\leq t\leq1$, convexity of $\sinh$ and concavity of $\sin$ give
\[
 |C(t)|^2=\sinh^2(rt)+\cos^2(\pi t/2)
 \leq t^2M^2+1-t^2\leq M^2 .
\]
Equality holds at $t=1$, and the exponential growth rate of $C$ is $r$.
\end{proof}

The following theorem establishes the correspondence between $\alpha$-resolvent families and bounded nondegenerate homomorphisms of the weighted Mittag-Leffler convolution algebras.

\begin{theorem}\label{rep}
Let $X$ be a Banach space, $0<\alpha\leq2$ and $\omega\geq0$.
\begin{enumerate}
\item[(i)] Let $S_\alpha$ be an $\alpha$-resolvent family such that $\sup_{t\geq0}e^{-\omega t}\|S_\alpha(t)\|<\infty$. Then
\[
 \widetilde\Phi(\mu)x=\int_{\R_+}S_\alpha(t)x\dd\mu(t),\qquad
 \mu\in M_\omega(\R_+),\quad x\in X,
\]
defines a bounded unital homomorphism $\widetilde\Phi:(M_\omega(\R_+),\sa)\to\B(X)$ whose restriction $\Phi$ to $L^1_\omega(\R_+)$ is a bounded nondegenerate homomorphism. Moreover, $S_\alpha(t)=\widetilde\Phi(\delta_t)$ for $t\geq0$.
\item[(ii)] Every bounded nondegenerate homomorphism $\Phi:(L^1_\omega(\R_+),\sa)\to\B(X)$ extends uniquely to a bounded unital homomorphism $\widetilde\Phi$ on $(M_\omega(\R_+),\sa)$. There exists a unique $\alpha$-resolvent family $S_\alpha$ with $\sup_{t\geq0}e^{-\omega t}\|S_\alpha(t)\|<\infty$ such that
\[
 \widetilde\Phi(\mu)x=\int_{\R_+}S_\alpha(t)x\dd\mu(t),\qquad
 S_\alpha(t)=\widetilde\Phi(\delta_t).
\]
\end{enumerate}
In both cases, the original weighted norms satisfy
\[
 \|\Phi\|=\|\widetilde\Phi\|=\sup_{t\geq0}e^{-\omega t}\|S_\alpha(t)\|.
\]
\end{theorem}
\begin{proof}
(i) The weighted bound gives $\|\widetilde\Phi\|\leq\sup_{t\geq0}e^{-\omega t}\|S_\alpha(t)\|$, with equality by testing on weighted Dirac measures. Weighted Fubini and \eqref{functional} give multiplicativity, and $\widetilde\Phi(\delta_0)=I$. The restriction $\Phi$ is nondegenerate since $\Phi(b_\varepsilon)x\to x$ by strong continuity. For $t\geq0$, averaging $S_\alpha$ over $[t,t+\varepsilon]$ and using
\[
 \varepsilon^{-1}\int_t^{t+\varepsilon}e^{\omega r}\dd r\to e^{\omega t}
\]
gives $e^{-\omega t}\|S_\alpha(t)\|\leq\|\Phi\|$. Together with $\|\Phi\|\leq\|\widetilde\Phi\|$ this proves the norm equalities.

(ii) Nondegeneracy means that the span of $\Phi(f)x$ is dense in $X$. Set
\[
 \widetilde\Phi(\mu)x=\lim_{\varepsilon\downarrow0}\Phi(\mu\sa b_\varepsilon)x.
\]
The operators in this limit are uniformly bounded by $C_\alpha\|\Phi\|\|\mu\|_\omega\|b_\varepsilon\|_{1,\omega}$. On vectors $\Phi(f)y$ the limit exists and equals $\Phi(\mu\sa f)y$, by Theorem~\ref{ideal}. Density gives existence of the limit on all of $X$ and
\begin{equation}\label{module}
 \widetilde\Phi(\mu)\Phi(f)=\Phi(\mu\sa f).
\end{equation}
This identity and density show that $\widetilde\Phi$ is a unique unital homomorphism extending $\Phi$; also $\|\widetilde\Phi\|\leq C_\alpha\|\Phi\|$.

Set $S_\alpha(t)=\widetilde\Phi(\delta_t)$. This family has $S_\alpha(0)=I$, satisfies an exponential bound by $\|\delta_t\|_\omega=e^{\omega t}$, and is strongly continuous by \eqref{module} and weighted translation continuity, first on the dense span and then on $X$. The weighted Bochner identity $\mu\sa f=\int\tau_\alpha(t)f\dd\mu(t)$ gives the integral representation on the dense span and hence on all vectors. Multiplicativity gives \eqref{functional}, so Theorem~\ref{operator} directly yields an $\alpha$-resolvent family. Uniqueness follows from $S_\alpha(t)=\widetilde\Phi(\delta_t)$, and (i) gives the norm equalities.
\end{proof}
\begin{remark}
By Corollary~\ref{expboundedfamily}, every $\alpha$-resolvent family is represented by Theorem~\ref{rep} for some $\omega\geq0$. For each fixed weight, Theorem~\ref{rep} gives a bijective correspondence, and $\omega=0$ corresponds precisely to bounded families.

At the endpoints, $\alpha=1$ gives $C_0$-semigroups $T$ and usual convolution, whereas $\alpha=2$ gives strongly continuous cosine operator functions $C$ and cosine convolution. Indeed, \eqref{functional} reduces, respectively, to
\[
 T(t)T(s)=T(t+s),\qquad
 C(t)C(s)=\tfrac12\big(C(t+s)+C(|t-s|)\big),\qquad t,s\geq0.
\]
Theorem~\ref{rep} recovers precisely the classical semigroup and cosine-family homomorphisms by integration against these families.
\end{remark}

Applying $\Phi$ in Theorem~\ref{rep} to the diagonal multiplication rule of Theorem~\ref{expid} gives
\[
 \alpha\Phi(e_\lambda)^2=-\frac{\dd}{\dd\lambda}\Phi(e_\lambda)
 +\frac{\alpha-1}{\lambda}\Phi(e_\lambda),\qquad \lambda>\omega.
\]
Since $\Phi(e_\lambda)=\mathcal L(S_\alpha)(\lambda)$, this is the Laplace-transform form of \eqref{MCLidentity}, as in the proof of Corollary~\ref{expboundedfamily}(iii).

Let $0<\alpha<\gamma\leq2$ and $\theta=\alpha/\gamma$. We now consider arbitrary $\gamma$-resolvent families and apply the weighted subordination homomorphism of Theorem~\ref{weightedsubordination}.

\begin{proposition}\label{subOperator}
If $A$ generates a $\gamma$-resolvent family $S_\gamma$ satisfying $\|S_\gamma(t)\|\leq M e^{\kappa t}$, where $\kappa\geq0$, then it generates an $\alpha$-resolvent family given by
\begin{equation}\label{subFamily}
 S_\alpha(t)x=\int_{\R_+}S_\gamma(s)x P_\theta(t,\dd s),\qquad t\geq0.
\end{equation}
In particular, $\|S_\alpha(t)\|\leq M E_\theta(\kappa t^\theta)$, so for $\kappa>0$,
\[
 \|S_\alpha(t)\|\leq M\theta^{-1}e^{\kappa^{1/\theta}t},
\]
whereas for $\kappa=0$ the bound is $M$. For $\omega\geq\kappa^{1/\theta}$, the associated representations in Theorem~\ref{rep} satisfy
\[
 \widetilde\Phi_\alpha=\widetilde\Phi_\gamma P_\alpha^\gamma\quad\text{on }M_\omega,
 \qquad
 \Phi_\alpha=\Phi_\gamma P_\alpha^\gamma\quad\text{on }L^1_\omega,
\]
where the target weight of $P_\alpha^\gamma$ is $\kappa$.
\end{proposition}
\begin{proof}
The exponential moment formula in Theorem~\ref{weightedsubordination} gives absolute convergence on vectors and the norm estimates. Scaling expresses the integral as $\int_0^\infty p_\theta(1,u)S_\gamma(t^\theta u)x\dd u$, giving strong continuity and the initial value by dominated convergence on each bounded time interval, using the same moment formula. For $\lambda>\kappa^{1/\theta}$, weighted Fubini, \eqref{subLap} and \eqref{lap} give the Laplace transform
\[
 \lambda^{\theta-1}(\lambda^\theta)^{\gamma-1}
 (\lambda^{\theta\gamma}-A)^{-1}
 =\lambda^{\alpha-1}(\lambda^\alpha-A)^{-1}.
\]
The representation identities follow from Fubini's theorem with the indicated weights. The weighted measure homomorphism transfers \eqref{functional}, so Theorem~\ref{operator} gives an $\alpha$-resolvent family; its generator is $A$ by the displayed Laplace formula and uniqueness of the resolvent of a closed operator. Corollary~\ref{expboundedfamily} ensures that some $\kappa\geq0$ exists for every $S_\gamma$.
\end{proof}

\paragraph{Gaussian subordination.} For $\alpha=1$, $\gamma=2$, the kernel is
\[
 p_{1/2}(t,s)=(\pi t)^{-1/2}\exp(-s^2/(4t)).
\]
The subordination map intertwines usual convolution with cosine convolution. Formula \eqref{subFamily} recovers the classical Gaussian subordination of a bounded cosine family to a bounded semigroup with the same generator. For $\gamma=1$ and $0<\alpha<1$, the same construction obtains fractional resolvent families by subordination from bounded semigroups, even though the source convolution is signed.

The one-parameter equation also has a direct consequence for exponential stability, as established in \cite[Proposition 4.1]{MCL}. We include a proof using the preceding convolution identities.

\begin{corollary}[{\cite[Proposition 4.1]{MCL}}]\label{nostability}
Let $X\ne\{0\}$ and let $S_\alpha$ be an $\alpha$-resolvent family on $X$ for $0<\alpha\leq2$, $\alpha\ne1$. Then $S_\alpha$ cannot be exponentially stable.
\end{corollary}
\begin{proof}
Suppose $\|S_\alpha(t)\|\leq M e^{-\varepsilon t}$ for some $M,\varepsilon>0$. For $0<\alpha<2$, $\alpha\ne1$, let $V(t)=(g_1\ast S_\alpha)(t)$. By \eqref{MCLidentity},
\[
 \|V(t)\|\leq\frac{\alpha M^2+M}{|\alpha-1|}t e^{-\varepsilon t},
 \qquad t\geq0.
\]
In particular, the norm of $V$ is integrable, that is, $\int_0^\infty\|V(t)\|\dd t<\infty$. Since $S_\alpha$ is bounded, \eqref{lap} gives
\[
 (\lambda^\alpha-A)^{-1}
 =\lambda^{2-\alpha}\mathcal L(V)(\lambda)\longrightarrow0
 \quad\text{in operator norm as }\lambda\downarrow0.
\]
For $x\in D(A)$, the resolvent identity
\[
 (\lambda^\alpha-A)^{-1}Ax
 =\lambda^\alpha(\lambda^\alpha-A)^{-1}x-x
\]
then implies $x=0$, a contradiction to density of $D(A)$ in $X\ne\{0\}$. If $\alpha=2$, the cosine identity gives $2S_2(t)^2=I+S_2(2t)$. Letting $t\to\infty$ would give $I=0$, again a contradiction.
\end{proof}

\section{Examples, extensions and further research}\label{sec:examples}
We illustrate the representation theorem of Section~\ref{sec:representations} by studying the regular representation of the Mittag-Leffler convolution algebras and the spectral properties of its generator. We also exhibit fractional resolvent families that cannot be obtained by subordination from higher orders. We then extend the algebraic and representation results to more general weights and conclude with several open problems concerning the structure of the convolution algebras and their operator representations.

\subsection{The regular representation and its spectral properties}\label{sec:regular}
As an example of Theorem~\ref{rep}, consider the regular homomorphism $\Phi(f)g=f\sa g$ on $X=L^1_\omega(\R_+)$, where $0<\alpha\leq2$ and $\omega\geq0$. It is nondegenerate by the bounded approximate identity. Its extension is $\widetilde\Phi(\mu)g=\mu\sa g$, so the corresponding $\alpha$-resolvent family consists of the fractional translations
\[
 T_\alpha(t)f:=\delta_t\sa f=\tau_\alpha(t)f,\qquad t\geq0,\quad f\in X.
\]
By Theorems~\ref{ideal} and \ref{rep}, $T_\alpha$ is strongly continuous, satisfies the product formula \eqref{functional}, and, by \eqref{exacttranslationnorm},
\[
 \|T_\alpha(t)\|=C_\alpha e^{\omega t},\qquad t>0.
\]
In particular, for $0<\alpha<1$ the family is strongly continuous but its operator norm is discontinuous at the origin: $\lim_{t\downarrow0}\|T_\alpha(t)\|=C_\alpha>1=\|T_\alpha(0)\|$. We now describe its generator using the normalized exponentials $r_\lambda(t):=\lambda^{1-\alpha}e^{-\lambda t}$, $t\geq0$, $\lambda>\omega$, from Theorem~\ref{expid}.

\begin{theorem}\label{regulargenerator}
The family $T_\alpha$ is an $\alpha$-resolvent family with a closed densely defined generator $A_\alpha$. For every $\lambda>\omega$ and $f\in X$,
\begin{align*}
 D(A_\alpha)&=r_\lambda\sa X,\\
 A_\alpha(r_\lambda\sa f)&=\lambda^\alpha r_\lambda\sa f-f,\\
 (\lambda^\alpha-A_\alpha)^{-1}f&=r_\lambda\sa f.
\end{align*}
In particular,
\begin{equation}\label{regularlap}
 \mathcal L(T_\alpha)(\lambda)f=\lambda^{\alpha-1}(\lambda^\alpha-A_\alpha)^{-1}f,\qquad \lambda>\omega.
\end{equation}
\end{theorem}
\begin{proof}
Theorem~\ref{rep}(ii) gives the $\alpha$-resolvent family $T_\alpha$ with closed densely defined generator $A_\alpha$. Corollary~\ref{expboundedfamily}(i) and the exponential bound yield \eqref{regularlap} for $\lambda>\omega$. By Theorem~\ref{ideal},
\[
 (\lambda^\alpha-A_\alpha)^{-1}f
 =\lambda^{1-\alpha}\int_0^\infty e^{-\lambda t}T_\alpha(t)f\dd t
 =r_\lambda\sa f.
\]
The range of this resolvent is $D(A_\alpha)$, and applying $\lambda^\alpha-A_\alpha$ to it gives the stated action of the generator.
\end{proof}

The spectrum of the regular generator reflects the character space of the corresponding Mittag-Leffler convolution algebra. We write $A_\alpha'$ for the Banach-space adjoint on $X'$, and use $\sigma$, $\sigma_p$ and $\sigma_{ap}$ for the spectrum, point spectrum and approximate point spectrum, respectively.

\begin{theorem}\label{regularspectrum}
The generator $A_\alpha$ satisfies
\[
 \sigma(A_\alpha)=\sigma_p(A_\alpha')=\Sigma_{\alpha,\omega},\qquad
 \sigma_p(A_\alpha)=\varnothing,
\]
\[
 \partial\Sigma_{\alpha,\omega}\subseteq\sigma_{ap}(A_\alpha)\subseteq\Sigma_{\alpha,\omega}.
\]
Moreover, for every $z\in\Sigma_{\alpha,\omega}$,
\begin{equation}\label{regulardual}
 \ker(z-A_\alpha')=\C\varphi_z,\qquad
 \overline{(z-A_\alpha)D(A_\alpha)}=\ker\varphi_z.
\end{equation}
In particular, the closure of the range of $z-A_\alpha$ has codimension one.
\end{theorem}
\begin{proof}
Fix $\lambda>\omega$, writing $L_{r_\lambda}f=r_\lambda\sa f$. By Theorem~\ref{regulargenerator},
\[
 (z-A_\alpha)(\lambda^\alpha-A_\alpha)^{-1}
 = I+(z-\lambda^\alpha)L_{r_\lambda}.
\]
Since $(\lambda^\alpha-A_\alpha)^{-1}$ is an isomorphism from $X$ onto the domain with its graph norm, invertibility of $z-A_\alpha$ is equivalent to invertibility of the bounded operator on the right. For $z\notin\Sigma_{\alpha,\omega}$, the element $1+(z-\lambda^\alpha)r_\lambda$ is invertible in the unitization by Theorem~\ref{characters}; hence the corresponding multiplication operator is invertible. Conversely, for $z\in\Sigma_{\alpha,\omega}$,
\[
 \varphi_z((z-A_\alpha)(r_\lambda\sa f))=0,\qquad f\in X,
\]
so the range of $z-A_\alpha$ is not dense. This proves the spectrum formula and $A_\alpha'\varphi_z=z\varphi_z$.

If $A_\alpha f=zf$, then $(u-z)\varphi_u(f)=0$ for every $u\in\Sigma_{\alpha,\omega}$. Since $\Sigma_{\alpha,\omega}$ has no isolated points, continuity of the Gelfand transform and semisimplicity give $f=0$. The inclusion of the spectral boundary in the approximate point spectrum follows from the standard boundary theorem for closed operators (see \cite{EN}).

To prove \eqref{regulardual}, let $\ell\in\ker(z-A_\alpha')$. Then $\ell(r_\lambda\sa f)=(\lambda^\alpha-z)^{-1}\ell(f)$ for all $\lambda>\omega$. By the resolvent identity, for $\lambda,\mu>\omega$,
\[
 (\lambda^\alpha-z)\ell(r_\lambda)=(\mu^\alpha-z)\ell(r_\mu).
\]
The span of the normalized exponentials is dense in $X$, as shown in the proof of Theorem~\ref{characters}. Therefore $\ell$ is a scalar multiple of $\varphi_z$. The equality concerning the closure of the range in \eqref{regulardual} follows by Hahn--Banach, since the annihilator of the range of $z-A_\alpha$ is precisely $\ker(z-A_\alpha')$. Outside $\Sigma_{\alpha,\omega}$ the adjoint resolvent exists, proving the remaining equality.
\end{proof}

At the classical orders, the convolution formulas give a differential description of the regular generators. Write $W^{k,1}_\omega(\R_+)$ for the functions whose weak derivatives up to order $k$ lie in $L^1_\omega(\R_+)$. At $\alpha=1$ the ordinary translation semigroup has generator
\[
 A_1f=-f',\qquad D(A_1)=\{f\in W^{1,1}_\omega(\R_+):f(0)=0\}.
\]
For $\alpha=2$, the cosine family is the restriction of the cosine translations of even functions on $\R$, and
\[
 A_2f=f'',\qquad D(A_2)=\{f\in W^{2,1}_\omega(\R_+):f'(0)=0\}.
\]
Indeed, the respective resolvent formulas in Theorem~\ref{regulargenerator} are the Volterra integral with kernel $e^{-\lambda t}$ and the Neumann Green operator with kernel
\[
 \frac{e^{-\lambda|t-s|}+e^{-\lambda(t+s)}}{2\lambda},\qquad t,s\geq0.
\]
Differentiation and the boundary conditions give the stated differential realizations. The corresponding questions for intermediate orders are discussed in Section~\ref{sec:questions}.

The subordination homomorphisms in Section~\ref{sec:subordination} also relate the regular generators of different orders. We write $A_{\alpha,\omega}$ when the weight needs to be indicated explicitly.

\begin{corollary}\label{regularsubordination}
Let $0<\alpha<\gamma\leq2$, $\theta=\alpha/\gamma$, and $\kappa^{1/\theta}\leq\omega$. Let $P_\alpha^\gamma:L^1_\omega(\R_+)\to L^1_\kappa(\R_+)$ be the homomorphism of Theorem~\ref{weightedsubordination}. Then for $\lambda>\omega$,
\[
 P_\alpha^\gamma(\lambda^\alpha-A_{\alpha,\omega})^{-1}
 =(\lambda^\alpha-A_{\gamma,\kappa})^{-1}P_\alpha^\gamma.
\]
In particular, $P_\alpha^\gamma D(A_{\alpha,\omega})\subseteq D(A_{\gamma,\kappa})$ and
\[
 A_{\gamma,\kappa}P_\alpha^\gamma f=P_\alpha^\gamma A_{\alpha,\omega}f,
 \qquad f\in D(A_{\alpha,\omega}).
\]
Moreover, $P_\alpha^\gamma D(A_{\alpha,\omega})$ is dense in $D(A_{\gamma,\kappa})$ for the graph norm.
\end{corollary}
\begin{proof}
Since $\lambda^\theta>\kappa$ and $(\lambda^\theta)^\gamma=\lambda^\alpha$, the identity $P_\alpha^\gamma r_\lambda^{(\alpha)}=r_{\lambda^\theta}^{(\gamma)}$ and multiplicativity give the resolvent identity. The domain and generator relations follow immediately. Since $P_\alpha^\gamma$ has dense range, the graph-norm density follows from the fact that $(\lambda^\alpha-A_{\gamma,\kappa})^{-1}$ is an isomorphism onto $D(A_{\gamma,\kappa})$ with its graph norm.
\end{proof}

Finally, by Theorem~\ref{ordercontinuity}(i) and continuity of $r_\lambda^{(\alpha)}$ in $L^1_\omega$, for fixed $\lambda>\omega$ the resolvents $(\lambda^\alpha-A_\alpha)^{-1}$ depend strongly continuously on $\alpha\in(0,2]$. At $\alpha=1$ the convergence is even in operator norm, by Theorem~\ref{ordercontinuity}(ii). The same conclusions hold for $(\eta-A_\alpha)^{-1}$ for fixed $\eta>0$ such that $\eta^{1/\alpha}>\omega$ for the orders under consideration, using $r_{\eta^{1/\alpha}}^{(\alpha)}$.
\subsection{Fractional resolvent families beyond subordination}\label{sec:beyondsubordination}
The representation theorem of Section~\ref{sec:representations} applies to families which cannot be obtained by the classical subordination principle (see \cite{Baz00} and Proposition~\ref{subOperator}). We illustrate this fact using the rotated Dirichlet Laplacian in \cite[Example 2.20]{Baz}, and describe the corresponding homomorphisms of the Mittag-Leffler convolution algebras.

Let $X=L^2(0,1)$, fix $0<\alpha<2$, and define the closed densely defined operator
\[
 B_\alpha f=e^{i(1-\alpha/2)\pi}f'',\qquad
 D(B_\alpha)=H^2(0,1)\cap H_0^1(0,1).
\]
The functions $e_n(x)=\sqrt{2}\sin(n\pi x)$, $n\geq1$, form an orthonormal basis of $X$, and
\[
 B_\alpha e_n=z_ne_n,\qquad z_n=e^{-i\alpha\pi/2}(n\pi)^2.
\]
In particular, $z_n\in\partial\Sigma_\alpha$, where $\Sigma_\alpha$ is the sector defined in Section~\ref{sec:algebras}. Define
\begin{equation}\label{rotatedfamily}
 S_\alpha(t)f=\sum_{n=1}^\infty
 E_\alpha(z_nt^\alpha)\langle f,e_n\rangle e_n,\qquad t\geq0,\quad f\in X.
\end{equation}
The classical asymptotic formula (see \cite[equation (1.27)]{Baz} and \cite{GKMR}) gives
\[
 E_\alpha(re^{-i\alpha\pi/2})
 =\alpha^{-1}e^{-ir^{1/\alpha}}+O(r^{-1}),\qquad r\to\infty.
\]
Consequently, $M_\alpha:=\sup_{r\geq0}|E_\alpha(re^{-i\alpha\pi/2})|<\infty$. By Parseval's identity, the series \eqref{rotatedfamily} converges in $X$, $\|S_\alpha(t)\|\leq M_\alpha$, and dominated convergence gives strong continuity and $S_\alpha(0)=I$. Moreover, $S_\alpha(t)$ preserves $D(B_\alpha)$ and commutes with $B_\alpha$ there. The scalar identities
\[
 E_\alpha(z_nt^\alpha)=1+z_n
 \int_0^t g_\alpha(t-r)E_\alpha(z_nr^\alpha)\dd r
\]
imply the resolvent equation for every $f\in D(B_\alpha)$, first on finite sine expansions and then by convergence in the graph norm. Thus $S_\alpha$ is a bounded $\alpha$-resolvent family generated by $B_\alpha$. In the terminology of the introduction, $u(t)=S_\alpha(t)f$ solves the fractional Dirichlet problem
\[
 {}^C D_t^\alpha u(t,x)=e^{i(1-\alpha/2)\pi}\partial_x^2u(t,x),\qquad
 0<x<1,\quad t>0,
\]
with $u(t,0)=u(t,1)=0$, $u(0,x)=f(x)$ and, if $1<\alpha<2$, $\partial_tu(0,x)=0$, for $f\in D(B_\alpha)$.

Alternatively, applying Theorem~\ref{scalar} to the coefficients of \eqref{rotatedfamily} gives directly
\[
 S_\alpha(t)S_\alpha(s)f
 =\int_{\R_+}S_\alpha(r)f\dd\nu_{t,s}^\alpha(r),\qquad t,s\geq0.
\]
The equality extends from finite sine expansions to $X$ by the uniform operator bound and the finite variation of the product measures, so Theorem~\ref{operator} also yields the resolvent-family characterization.

For comparison, suppose that $B_\alpha$ generates a $\gamma$-resolvent family $R_\gamma$, where $\alpha<\gamma\leq2$. Commutation with $B_\alpha$ and the simplicity of its eigenvalues imply that $R_\gamma(t)e_n=E_\gamma(z_nt^\gamma)e_n$, by uniqueness of the scalar Volterra equation. Since $|\arg z_n|=\alpha\pi/2<\gamma\pi/2$, for every fixed $t>0$ the Mittag-Leffler asymptotics imply
\[
 |E_\gamma(z_nt^\gamma)|
 \sim\frac1\gamma
 \exp\left(t(n\pi)^{2/\gamma}\cos\frac{\alpha\pi}{2\gamma}\right)
 \longrightarrow\infty,\qquad n\to\infty.
\]
At $\gamma=2$ the same assertion follows from the hyperbolic cosine formula. This contradicts boundedness of the operator $R_\gamma(t)$ for each $t>0$. Hence $B_\alpha$ generates no resolvent family of order $\gamma\in(\alpha,2]$, and \eqref{rotatedfamily} cannot be obtained by the subordination in Proposition~\ref{subOperator} from any such family.

By Theorem~\ref{rep}, the associated bounded unital homomorphism from $(M(\R_+),\sa)$ to $\B(X)$ is given explicitly by
\[
 \widetilde\Phi_\alpha(\mu)f
 =\sum_{n=1}^\infty \mathcal E_\alpha(\mu)(z_n)
  \langle f,e_n\rangle e_n,\qquad \mu\in M(\R_+),\quad f\in X.
\]
Its restriction $\Phi_\alpha$ to $L^1(\R_+)$ is nondegenerate. In fact,
\[
 \|\widetilde\Phi_\alpha(\mu)\|=\sup_{n\geq1}|\mathcal E_\alpha(\mu)(z_n)|,
 \qquad
 \|\Phi_\alpha\|=\|\widetilde\Phi_\alpha\|=M_\alpha,
\]
where the last equality follows from Theorem~\ref{rep} and $\sup_{t\geq0}\|S_\alpha(t)\|=M_\alpha$. For $r_\lambda(t)=\lambda^{1-\alpha}e^{-\lambda t}$, $\lambda>0$, the normalized exponentials of Theorem~\ref{expid}, we have
\[
 \Phi_\alpha(r_\lambda)e_n
 =(\lambda^\alpha-z_n)^{-1}e_n
 =(\lambda^\alpha-B_\alpha)^{-1}e_n.
\]
Thus the spectrum of the differential generator on the boundary of $\Sigma_\alpha$ gives rise to a concrete diagonal representation of the algebra. If $\Phi_\alpha$ were to factor as $\Phi_\gamma P_\alpha^\gamma$ through a bounded nondegenerate representation of order $\gamma>\alpha$ in the range of Proposition~\ref{subOperator}, the associated resolvent families would have the same generator, which is impossible by the preceding argument.

In particular, for $\alpha=1/2$ the generator is $e^{3\pi i/4}D_x^2$ with Dirichlet boundary conditions and generates neither a $C_0$-semigroup nor a cosine family. For $\alpha=3/2$, the generator is $e^{\pi i/4}D_x^2$ with the same boundary conditions and generates no cosine family. These examples show that the algebraic representation theorem applies even when the passage from a classical or higher-order family by Wright subordination is unavailable.

\subsection{General weighted algebras}\label{sec:weights}
The results on exponentially weighted Mittag-Leffler convolution algebras extend to more general weights. Let $w:\R_+\to[1,\infty)$ be continuous, increasing and submultiplicative, with $w(0)=1$. Set
\[
 M(w):=\left\{\mu\in M(\R_+):\|\mu\|_w:=\int_{\R_+}w(t)\dd|\mu|(t)<\infty\right\},
\]
\[
 L^1(w):=L^1(\R_+,w(t)\dd t),\qquad
 \|f\|_{1,w}:=\int_{\R_+}w(t)|f(t)|\dd t.
\]
The following theorem extends the algebra and representation results of Sections~\ref{sec:algebras} and \ref{sec:representations} to these weighted spaces.

\begin{theorem}\label{generalweighted}
Let $0<\alpha\leq2$ and let $w$ be as above.
\begin{enumerate}
\item[(i)] The spaces $(M(w),\sa)$ and $(L^1(w),\sa)$ are commutative semisimple Banach algebras with the equivalent norms $C_\alpha\|\cdot\|_w$ and $C_\alpha\|\cdot\|_{1,w}$, respectively. The former has unit $\delta_0$ and the latter is a closed ideal with a bounded approximate identity.
\item[(ii)] On a Banach space $X$, the $\alpha$-resolvent families $S_\alpha$ satisfying $\sup_{t\geq0}\|S_\alpha(t)\|/w(t)<\infty$ correspond bijectively to bounded nondegenerate homomorphisms $\Phi:(L^1(w),\sa)\to\B(X)$. Each such homomorphism has a unique bounded unital extension $\widetilde\Phi$ to $M(w)$ given by
\[
 \widetilde\Phi(\mu)x=\int_{\R_+}S_\alpha(t)x\dd\mu(t),\qquad
 S_\alpha(t)=\widetilde\Phi(\delta_t),
\]
for $\mu\in M(w)$, $x\in X$ and $t\geq0$. With respect to the original weighted norms,
\[
 \|\Phi\|=\|\widetilde\Phi\|=\sup_{t\geq0}\frac{\|S_\alpha(t)\|}{w(t)}.
\]
\end{enumerate}
\end{theorem}
\begin{proof}
(i) The support and variation estimates in Theorem~\ref{scalar}(i) give
\[
 \int_{\R_+}w(r)\dd|\nu_{t,s}^\alpha|(r)\leq C_\alpha w(t+s)\leq C_\alpha w(t)w(s).
\]
Consequently $\|\mu\sa\nu\|_w\leq C_\alpha\|\mu\|_w\|\nu\|_w$. Associativity, commutativity, the unit property and the ideal property follow from their unweighted counterparts; completeness follows from that of the weighted measure and function spaces.

Write $\tau_\alpha(t)f=\delta_t\sa f$. For compactly supported integrable functions, unweighted translation continuity implies continuity in the weighted norm because the output supports lie in a fixed compact interval when $t$ varies on a bounded interval. Density and $\|\tau_\alpha(t)\|\leq C_\alpha w(t)$ extend this continuity to every $f\in L^1(w)$. Hence $b_\varepsilon=\varepsilon^{-1}\chi_{(0,\varepsilon)}$ forms a bounded approximate identity, with $\|b_\varepsilon\|_{1,w}\to1$ as $\varepsilon\downarrow0$. Since $w\geq1$, the negative-axis characters of Theorem~\ref{measure} restrict to bounded characters on $M(w)$ and $L^1(w)$, and they separate points of both spaces by injectivity of the Mittag-Leffler transform. Their restrictions to $L^1(w)$ are nonzero, as their values on $b_\varepsilon$ tend to one. Hence both algebras are semisimple.

(ii) The proof of Theorem~\ref{rep} applies: part (i) provides the required weighted product estimate, bounded approximate identity and translation continuity, and $\|\delta_t\|_w=w(t)$. In particular, the strong limits of $\Phi(\mu\sa b_\varepsilon)$ define the extension on $M(w)$; the module identity and \eqref{functional} give the corresponding resolvent family by Theorem~\ref{operator}. For the norm equalities, continuity of $w$ gives
\[
 \frac1\varepsilon\int_t^{t+\varepsilon}w(r)\dd r\longrightarrow w(t).
\]
Averaging $S_\alpha$ over the same interval gives $\|S_\alpha(t)\|/w(t)\leq\|\Phi\|$, and integration and restriction give the reverse inequalities.
\end{proof}

Examples are the exponential weights $w(t)=e^{\omega t}$ and the polynomial weights $w(t)=(1+t)^\beta$, where $\omega,\beta\geq0$.

The character space for a general weight is determined by its exponential growth rate.

\begin{proposition}\label{weightedcharacters}
Let $0<\alpha\leq2$ and let $w$ be as in Theorem~\ref{generalweighted}. Set
\[
 \omega_w=\inf_{t>0}\frac{\log w(t)}{t}.
\]
The character space of $(L^1(w),\sa)$ is homeomorphic to $\Sigma_{\alpha,\omega_w}$, with characters
\[
 \varphi_z(f)=\mathcal E_\alpha(f)(z),\qquad z\in\Sigma_{\alpha,\omega_w}.
\]
In particular, polynomial weights have the same character space $\Sigma_\alpha$ as the unweighted algebra.
\end{proposition}
\begin{proof}
We have $e^{\omega_w t}\leq w(t)\leq C_\varepsilon e^{(\omega_w+\varepsilon)t}$ for every $\varepsilon>0$ and $t\geq0$, with a constant $C_\varepsilon$: the upper bound follows by choosing $a>0$ with $\log w(a)/a<\omega_w+\varepsilon$ and writing $t=na+r$, $0\leq r<a$, using submultiplicativity. Consequently, the exponentials $e_\lambda$ with $\lambda>\omega_w$ belong to $L^1(w)$ and span a dense subspace by uniqueness of the Laplace transform, applied to any annihilator represented by a measurable function bounded in modulus by a constant times $w$. The resolvent identity of Theorem~\ref{expid} and the proof of Theorem~\ref{characters} identify the characters with those $z\in\C$ for which $\sup_{t\geq0}|E_\alpha(zt^\alpha)|/w(t)<\infty$. The lower bound for $w$ implies this condition for every $z\in\Sigma_{\alpha,\omega_w}$. Conversely, if $z\notin\Sigma_{\alpha,\omega_w}$, then the Mittag-Leffler asymptotics give exponential growth at a rate $\operatorname{Re}(z^{1/\alpha})>\omega_w$; choosing $\varepsilon$ smaller than the difference of these rates rules out the weighted boundedness condition by the upper bound for $w$. The homeomorphism follows by the same uniform character bound and resolvent-coordinate argument as in Theorem~\ref{characters}. Finally, for polynomial weights $\omega_w=0$.
\end{proof}

\subsection{Further research and open problems}\label{sec:questions}
These results suggest several directions for further research concerning the structure of the Mittag-Leffler convolution algebras on the positive half-line.

Proposition~\ref{measurequotient} reduces the study of the characters of $M_\omega(\R_+)$ that vanish on $L^1_\omega(\R_+)$ to the corresponding quotients of the measure algebra for usual convolution and the even measure algebra. A more explicit description of these characters would complement the Mittag-Leffler character space of Theorem~\ref{characters} and give further information on the spectra of individual measures.

Theorem~\ref{regulargenerator} gives an abstract description of the regular generator $A_{\alpha,\omega}$ in terms of its resolvent. For the nonclassical orders $0<\alpha<2$, $\alpha\ne1$, a concrete description of its domain and action in terms of fractional differential or integro-differential operators would clarify its relation to the classical first- and second-order realizations. Another question is to characterize the part of the approximate point spectrum lying in the interior of $\Sigma_{\alpha,\omega}$, complementing Theorem~\ref{regularspectrum}.

A related Tauberian problem is to characterize the functions $f\in L^1_\omega(\R_+)$ for which
\[
 \overline{f\sa L^1_\omega(\R_+)}=L^1_\omega(\R_+).
\]
Nonvanishing of $\mathcal E_\alpha(f)$ on $\Sigma_{\alpha,\omega}$ is necessary, but at the classical order $\alpha=1$ it is not sufficient. Indeed, for $a>0$ and $b>\omega$, the function $f(t)=\chi_{[a,\infty)}(t)e^{-b(t-a)}$ has transform $e^{az}/(b-z)$, which does not vanish on $\operatorname{Re}z\leq\omega$, whereas its principal ideal consists of functions vanishing on $(0,a)$. It would be desirable to identify the additional conditions, if any, required for density at the nonclassical orders.

Theorem~\ref{optimalgrowth} provides refined exponential estimates for $\alpha$-resolvent families. For $1<\alpha<2$, a further direction is to study optimal uniform exponential estimates in terms of the local norm, in particular whether the infimum of universally admissible exponential rates is itself admissible.

\section*{Declaration of generative AI and AI-assisted technologies in the manuscript preparation process}
Authors used OpenAI Codex in the review of the literature, in the preparation of the manuscript, including language editing and typesetting, and in the final verification of the correctness of some arguments. All arguments have been checked by the authors, who take full responsibility for the content of this article.

\bigskip
\noindent\begin{minipage}{\textwidth}
\noindent\textbf{Authors' affiliations}\par\smallskip
\noindent Luciano Abadias and Pedro J. Miana\\
Departamento de Matemáticas and Instituto Universitario de Investigación de Matemáticas y Aplicaciones (IUMA),\\
Universidad de Zaragoza, 50009 Zaragoza, Spain.

\smallskip
\noindent Luciano Abadias: \href{mailto:labadias@unizar.es}{\texttt{labadias@unizar.es}}\\
ORCID: \href{https://orcid.org/0000-0003-2453-7841}{0000-0003-2453-7841}.

\smallskip
\noindent Pedro J. Miana (corresponding author): \href{mailto:pjmiana@unizar.es}{\texttt{pjmiana@unizar.es}}\\
ORCID: \href{https://orcid.org/0000-0001-9430-343X}{0000-0001-9430-343X}.
\end{minipage}
\end{document}